\documentclass{article}

\usepackage[english]{babel}

\usepackage[letterpaper,top=2cm,bottom=2cm,left=3cm,right=3cm,marginparwidth=1.75cm]{geometry}

\usepackage{amsmath}
\usepackage{amssymb}
\usepackage{amsthm}
\usepackage{graphicx}
\usepackage[colorlinks=true, allcolors=blue]{hyperref}
\usepackage{color}
\usepackage{ragged2e}
\usepackage{algorithm}
\usepackage{algorithmic}
\usepackage{caption}
\usepackage{xcolor}
\usepackage{subcaption}
\usepackage{todonotes}
\usepackage{multirow}
\usepackage{comment}
\definecolor{myblue}{rgb}{0,0,0.6}

\makeatletter
\newtheoremstyle{colored}
  {3pt}{3pt}{\itshape}{}
  {\color{myblue}\bfseries}{.}{.5em}{}
\makeatother

\theoremstyle{colored}
\newtheorem{theorem}{Theorem}
\newtheorem{remark}{Remark}

\newtheorem{proposition}{Proposition}
\newtheorem{corollary}{Corollary}

\usepackage{inconsolata}
\usepackage{listings}

\lstdefinelanguage{Matlab}{
    morekeywords={
        break,case,catch,classdef,continue,else,elseif,end,for,
        function,global,if,otherwise,persistent,return,switch,try,
        while,parfor,spmd,methods,properties,true,false
    },
    sensitive=true,
    morecomment=[l]\%,            % comment style
    morestring=[b]'               % string style
}

\lstdefinestyle{mystyle}{
  backgroundcolor=\color{gray!10},   
  commentstyle=\color{green!50!black},
  keywordstyle=\color{blue},
  numberstyle=\tiny\color{gray},
  stringstyle=\color{orange},
  basicstyle=\ttfamily\footnotesize, 
  breaklines=true,
  numbers=left,
  numbersep=5pt,
  frame=single,
  rulecolor=\color{gray!50},
  tabsize=2,
  showstringspaces=false,
  captionpos=b,
  language=Matlab
}

\newtheorem{lemma}{Lemma}
\newcommand{\algref}[2]{\hyperref[#1]{Algorithm #2}}

\newcommand{\Te}{{\Theta}} 
\newcommand{\Tes}{{\Theta}^{\star}}  
\newcommand{\te}{{\theta}} 
\newcommand{\tes}{{\theta}^{\star}}

\newcommand{\Nv}{N_{v}}
\newcommand{\Nt}{N_{t}}

\newcommand{\Nd}{N_{d}}
\newcommand{\Np}{N_{p}}

\newcommand{\Ld}{\mathcal{L}_\text{data}}
\newcommand{\Lp}{\mathcal{L}_\text{pde}}

\title{On the Local Convergence Analysis of Two-Phase PINNs for Inferring Reaction-Rate Functions in \\
Elliptic Schr\"odinger Inverse Problems}

\author{
  Stefania Bellavia$^{1}$\thanks{\texttt{stefania.bellavia@unifi.it}}, \quad
  Elisa Riccietti$^{2}$\thanks{\texttt{elisa.riccietti@ens-lyon.fr}}, \quad
  Mahsa Yousefi$^{1,}$\thanks{Corresponding author: \texttt{mahsa.yousefi@unifi.it}} \\[0.8em]
  \small $^1$Department of Industrial Engineering, University of Florence, \\
  \small Viale G. B. Morgagni 40, 50134 Florence, FI, Italy \\[0.4em]
  \small $^2$Laboratory of Parallel Computing, ENS de Lyon, CNRS, Inria, UCBL, \\
  \small 46 All\'ee d'Italie, 69364 Lyon, France
}
\date{}
\begin{document}
%++++++++++++++++++++++++++++++++++++++++++++++++++++++++++++++++++++++++++++++++++++++++++++
\maketitle
%++++++++++++++++++++++++++++++++++++++++++++++++++++++++++++++++++++++++++++++++++++++++++++
\begin{abstract}
In this paper, we investigate the local convergence and stability of a two-phase physics-informed neural network (PINN) framework, termed \texttt{PINN2Inv}, for inferring unknown spatially varying reaction-rate functions in elliptic Schr\"odinger inverse problems. While existing data-guided PINN (\texttt{DG-PINN}) strategies primarily focus on estimating constant scalar parameters, we extend the two-phase paradigm which combines data-driven pre-training (Phase~1) with physics-informed fine-tuning (Phase~2) along with a trace-balanced loss weighting transition phase to approximate both the state field and the unknown coefficient function via two independent neural networks.  On the theoretical side, we analyze the block-structured residual Jacobian and Neural Tangent Kernel, establishing sufficient spectral conditions under which the Phase~2 composite loss satisfies the $\mu\text{-PL}^*$ condition and guarantees local convergence for the elliptic Schr\"odinger equation. %we introduce a reduced Jacobian via the Schur complement to characterize local identifiability and 
%derive a stability bound against residual perturbations. 
Finally, we examine the asymptotic scaling of the loss weights with respect to the frequency scaling parameter in sinusoidal representation networks (SIRENs), and validate our framework on one- and two-dimensional numerical benchmarks, demonstrating the reliability of the proposed algorithm.
\end{abstract}
%++++++++++++++++++++++++++++++++++++++++++++++++++++++++++++++++++++++++++++++++++++++++++++
%\newpage \tableofcontents
%++++++++++++++++++++++++++++++++++++++++++++++++++++++++++++++++++++++++++++++++++++++++++++

%%%%%%%%%%%%%%%%%%%%%%%%%%%%%%%%%%%%%%%%%%%%%%%%%%%%%%%%%%%%%%%%%%%%%%%%%%%%%%%%%%%%%%%%%%%%%%
%\\\\\\\\\\\\\\\\\\\\\\\\\\\\\\\\\\\\\\\\\\\\\\\//////////////////////////////////////////////
%*********************************************************************************************
%%%%%%%%%%%%%%%%%%%%%%%%%%%%%%%%%%%%%%%%%%%%%%%%%%%%%%%%%%%%%%%%%%%%%%%%%%%%%%%%%%%%%%%%%%%%%%
%\clearpage
% \newpage\section*{Part~I}
% \addcontentsline{toc}{section}{Part~I}
%%%%%%%%%%%%%%%%%%%%%%%%%%%%%%%%%%%%%%%%%%%%%%%%%%%%%%%%%%%%%%%%%%%%%%%%%%%%%%%%%%%%%%%%%%%%%%
%\\\\\\\\\\\\\\\\\\\\\\\\\\\\\\\\\\\\\\\\\\\\\\\//////////////////////////////////////////////
%*********************************************************************************************
%%%%%%%%%%%%%%%%%%%%%%%%%%%%%%%%%%%%%%%%%%%%%%%%%%%%%%%%%%%%%%%%%%%%%%%%%%%%%%%%%%%%%%%%%%%%%%

\section{Introduction} %<=================|||==================

Partial differential equations (PDEs) provide the mathematical foundation for modeling a wide range of physical phenomena. In many practical settings, however, certain physical coefficients in the governing equations are unknown and must be inferred from limited, noisy observations of the state variable. We consider the inverse problem associated with the time-independent 1-dimensional (1D) PDE
\begin{equation}\label{e.InvPDE}
    \mathcal{P}\left[u(x),c(x)\right] = \varphi(x), 
    \qquad x\in\Omega\subseteq \mathbb{R},
\end{equation}
where $\mathcal{P}[\cdot]$ denotes the differential operator of the governing
physics, $\varphi(x)$ is a known forcing term, while $u(x)$ represents the \emph{unknown exact solution} of the PDE, which is only partially observable through a limited number of
measurements collected at selected spatial locations, and 
$c(x)$ denotes the \emph{unknown spatially varying coefficient} to be identified
alongside the solution field $u(x)$ as part of the inverse problem. For clarity of exposition and notational simplicity in the theoretical analysis, we formulate the problem in one spatial dimension ($\Omega \subseteq \mathbb{R}$), though the methodology naturally extends to higher-dimensional domains.

In this work, as a representative inverse PDE, we concentrate on the 1D steady-state elliptic Schr\"odinger (reaction--diffusion) problem
\begin{equation}\label{e.elliptic_example}
         \mathcal{P}\left[u(x),c(x)\right] - \varphi(x) := a u_{xx}(x) + b c(x) u(x) - \varphi(x) = 0, \qquad x \in \Omega \subseteq \mathbb{R},
\end{equation}
where $u_{xx}(x)$ is the second derivative of $u(x)$, and $a, b \in \mathbb{R} \setminus \{0\}$ are known constants. The objective is to simultaneously estimate both the solution field and the coefficient function from noisy observations. Such inverse problems are typically ill-posed. %Indeed, the governing 
%equation highlights an intrinsic source of instability in recovering 
%$c(x)$, since, wherever $u(x)\neq 0$, one formally has
%$c(x) = \frac{\varphi(x) - a %u_{xx}(x)}{b u(x)}$$
%Recovering the coefficient therefore requires the evaluation of second-order spatial derivatives from potentially noisy and incomplete measurements, a notoriously ill-posed operation [1]. 
Consequently, even small high-frequency perturbations in the observed state can lead to substantial errors in the reconstructed coefficient. This instability is further exacerbated in regions where the magnitude of the solution is small, making the recovery of $c(x)$ particularly challenging.

Classical numerical approaches typically address these difficulties 
by resorting to regularization techniques 
\cite{engl1996regularization}. Among these, 
{Tikhonov regularization} consists in formulating the inverse 
problem as a PDE-constrained optimization problem, in which a 
data-fidelity term is combined with a penalty term incorporating 
prior information on the unknown coefficient, such as smoothness 
or sparsity \cite{engl1989convergence}. 
Alternatively, {iterative regularization} methods, such as 
Landweber iterations and regularizing Gauss--Newton methods, 
exploit the regularizing properties of the iterative process itself. 
In particular, an appropriate stopping criterion, often based on 
the noise level, prevents the amplification of measurement noise 
associated with excessive iterations, with the iteration index 
playing the role of a regularization parameter 
\cite{kaltenbacher2008iterative}. However, classical approaches typically rely on spatial discretizations and meshes, require explicit numerical differentiation, and depend critically on the careful tuning of regularization parameters or stopping criteria.

Physics-informed neural networks (PINNs) \cite{QGR25,RAISSI2019} are a modern computational framework
for solving problems governed by PDEs, providing an alternative to classical discretization-based methods. They offer a mesh-free approach by representing the unknown state field $u(x)$ with a smooth deep neural network and minimizing a composite loss that penalizes both data misfit and the PDE residual, in addition to initial and boundary
conditions when relevant, evaluated via automatic differentiation. The network may consist of fully connected layers and smooth nonlinear
activation functions (such as $\tanh$, $\sin$, or $\cosh$), ensuring that the
output is sufficiently differentiable. As a result, the governing differential operators
can be evaluated directly inside the computational graph, without explicit
meshes or numerical differentiation. 

Beyond direct modeling, this methodology can be naturally leveraged to address parameter identification problems, where the state variable $u(x)$ and an unknown reaction coefficient are simultaneously inferred from noisy observations. In the simplest setting where the reaction rate is assumed to be a constant scalar $c$ (i.e., $c(x) = c$ for all $x$), it can be treated as a single learnable parameter and jointly optimized alongside the trainable parameters of the neural network approximating $u(x)$. A growing body of research has successfully applied PINNs to {this} inverse PDE setting,
%. A growing body of research has successfully applied PINNs to inverse PDE settings involving constant unknown parameters; 
see e,g, \cite{Haghighat2021,Mao2020,zhou2024dgpinn}. In all of these works, the unknowns are limited to one or a few constant scalar parameters.

% For instance, \textcolor{magenta}{in \cite{Haghighat2021} the authors consider linear elasticity problems with two scalar parameters. In \cite{Mao2020}  PINNs have been employed to learn the value of the parameter in the equation of state for the parameterized two-dimensional oblique wave problem with measurements of the density, pressure and velocity fields. The review \cite{QGR25} employs PINN for the solution of the inverse problem of electrocardiography. In  \cite{zhou2024dgpinn} a two-phase approach has been applied to the solution of inverse problems related to several classical PDEs. Since neural networks tend to output flat functions in the early stages—causing the derivative-based PDE loss to drop prematurely while the data loss remains high—the proposed method first prioritizes minimizing the data loss (a pre-training phase) to capture the physical profile, before incorporating the PDE residual to accurately estimate the unknown parameters (a fine-tuning phase). The paper \cite{DiFonzo2025} deals with PINN for   solving the inverse problem of computing the perydinamic kernel in the nonlocal formulation of classical wave equation. In these papers the unknown coefficient is a \emph{single learnable parameter}}. 

However, when the unknown physical parameter is itself a spatially varying function $c(x)$ rather than a constant scalar, a natural extension is to approximate it using a second neural network trained jointly with the state network. This dual-network strategy has been explored in several inverse PDE settings, including nano-optics \cite{chen2020physics}, inverse design \cite{lu2021physics}, spatially varying reaction rates \cite{yu2022gradient}, and nonlocal peridynamic models for learning an unknown kernel function \cite{DiFonzo2025}.

 Despite their flexibility, PINNs remain challenging to train efficiently because the different loss terms often exhibit imbalanced gradient magnitudes \cite{wang2021understanding,bischof2025multiobjective} and converge at very different rates \cite{wang2022and,bischof2025multiobjective}. Moreover, even when the underlying forward PDE is well-posed, enforcing its differential operators inside the loss function, which, as noted earlier, amplifies high-frequency modes through higher-order derivatives, can lead to a severely ill-conditioned optimization problem \cite{rathore2024challenges}. In inverse PDE problems, an additional difficulty arises during joint optimization: since the unknown coefficient is not directly observed and enters only through the PDE residual, inaccuracies in the estimated coefficient can be compensated by small adjustments in the approximated state and its derivatives, while automatic differentiation can amplify observation noise. Consequently, achieving a small training loss does not, by itself, guarantee an accurate reconstruction of the unknown coefficient. Beyond these issues, initializing the joint optimization of the data and PDE losses from random weights introduces a fundamental early-stage imbalance. Because neural network outputs tend to be nearly flat at initialization, the PDE residual can decrease rapidly while the data loss remains large \cite{zhou2024dgpinn}. To address this latter issue, a targeted pre-training strategy was introduced prior to joint optimization in the two-phase data-guided framework (\texttt{DG-PINNs}) \cite{zhou2024dgpinn}: in the pre-training phase, only the derivative-free data loss is minimized to obtain a reliable initial state approximation; then, in the fine-tuning phase, the full composite loss is minimized starting from this warm-started network, with loss weights computed once via an NTK-based adaptive weighting strategy to equalize the convergence rates of the individual loss terms \cite{wang2022and}. However, \texttt{DG-PINNs} focus exclusively on constant scalar parameters and do not provide a theoretical analysis of convergence or parameter identifiability.

In this paper, we extend the two-phase data-guided paradigm to the identification of spatially varying reaction-rate functions by introducing \texttt{PINN2Inv}. In Phase~1, the state network is trained solely on the noisy observational data. In an intermediate transition phase, the loss weights are computed once based on the trace of the NTK blocks \cite{wang2022and} to balance the convergence rates of the data and PDE terms. In Phase~2, the state network (warm-started from Phase~1) and an independently initialized coefficient network are jointly fine-tuned on the composite loss. 

On the theoretical side, we analyze the Phase~2 optimization problem. % from both convergence and identifiability perspectives. First, 
Using the block structure of the PDE residual Jacobian and the slightly modified variant of Polyak-\L{}ojasiewicz condition called as $\mu$-PL$^{*}$ \cite{liu2022loss}, we derive sufficient spectral conditions for the local convergence of stochastic gradient descent (SGD) \cite{zou2020gradient} and the deterministic variant (GD). Specifically, in over-parameterized regimes, where the number of trainable network parameters exceeds the number of PDE residual constraints, convexity fails even locally, yet the $\mu$-PL$^{*}$ condition holds on most of the parameter space, ensuring fast convergence of gradient-based methods \cite{liu2022loss}. %Second, through a Schur complement argument, we identify which changes in the coefficient parameters cannot be masked by adjustments in the state network and establish a first-order stability bound for them under small residual perturbations.

Although our theoretical analysis is focused to the  one-dimensional problems, we demonstrate numerically on both 1D and 2D elliptic inverse problems that data-driven pre-training consistently improves both state and coefficient reconstruction accuracy compared to training without Phase~1. In these experiments, both the state and coefficient networks are parameterized by sinusoidal representation networks (SIRENs)~\cite{sitzmann2020implicit}. Phase~1 is trained using Adam~\cite{KingBa15}, while Phase~2 employs a hybrid optimization strategy consisting of Adam followed by L-BFGS~\cite{nocedal1999numerical}, which is a standard training approach in the PINN literature~\cite{rathore2024challenges}. Furthermore, we investigate the relationship between the NTK traces and the frequency scaling  parameter in SIRENs, observing how frequency scaling affects the training dynamics through the NTK-based loss-weighting hyperparameters.

The remainder of this paper is organized as follows. Section~\ref{s.method} presents the proposed two-phase \texttt{PINN2Inv} framework. Section~\ref{s.Analysis} develops the local properties of the loss function. % and stability analysis. 
Section~\ref{s.numerical} reports the numerical experiments. Finally, Section~\ref{s.conclusion} concludes the paper.

\paragraph{Notations.}
Throughout this paper, $\mathbb{R}$ denotes the set of real numbers, and $\mathbb{R}^n$ and $\mathbb{R}^{m\times n}$ denote the spaces of $n$-dimensional real column vectors and $m\times n$ real matrices, respectively. For a vector $v\in\mathbb{R}^n$, $\|v\|_2$ denotes its Euclidean norm, $\|v\|_\infty:=\max_i|v_i|$, and $\operatorname{diag}(v)\in\mathbb{R}^{n\times n}$ is the diagonal matrix whose diagonal entries are the components of $v$; $\odot$ denotes the entrywise (Hadamard) product. The identity matrix of size $m\times m$ is denoted by $I_m$. For a matrix $A\in\mathbb{R}^{m\times n}$, $A^{\top}$ is its transpose, $A_{i,:}$ its $i$-th row, $[A]_{k,j}$ its $(k,j)$-th entry, $\|A\|_2$ its spectral (operator) norm, $\|A\|_F$ its Frobenius norm, $\operatorname{rank}(A)$ its rank, $\sigma_{\min}(A)$ its smallest singular value, $A^{\dagger}$ its Moore--Penrose pseudoinverse, $\ker(A):=\{v\in\mathbb{R}^n: Av=0\}$ its null space, and $\operatorname{range}(A):=\{Av: v\in\mathbb{R}^n\}$ its range. For a subspace $V\subseteq\mathbb{R}^m$, $V^{\perp}:=\{w\in\mathbb{R}^m: w^{\top}v=0 \text{ for all } v\in V\}$ is its orthogonal complement. For a square symmetric matrix $A$, $\operatorname{tr}(A)$ is its trace and $\lambda_{\min}(A)$, $\lambda_{\max}(A)$ are its smallest and largest eigenvalues. For two symmetric matrices $A$ and $B$ of the same size, $A\succeq B$ ($A\succ B$) indicates that $A-B$ is positive semidefinite (positive definite). For $v_0\in\mathbb{R}^n$ and $R>0$, $B(v_0,R):=\{v\in\mathbb{R}^n:\|v-v_0\|_2<R\}$ and $\bar B(v_0,R):=\{v\in\mathbb{R}^n:\|v-v_0\|_2\le R\}$ denote the open and closed Euclidean balls of radius $R$ centered at $v_0$, respectively. For a differentiable vector-valued map $f:\mathbb{R}^n\to\mathbb{R}^m$, $\partial f/\partial\Theta\in\mathbb{R}^{m\times n}$ denotes its Jacobian matrix, and for a scalar-valued function $\mathcal{L}$, $\nabla\mathcal{L}$ denotes its gradient with respect to the parameter vector. We write $\mathcal{N}(0,\sigma^2)$ and $\mathcal{U}(a,b)$ for the normal and the uniform distributions, and $\mathbb{E}[\cdot]$ for the expectation with respect to the random choice of the mini-batches. Finally, $f=\mathcal{O}(g)$ means $|f|\le C\,g$ for a constant $C>0$ independent of the parameter appearing in $g$.

%%%%%%%%%%%%%%%%%%%%%%%%%%%%%%%%%%%%%%%%%%%%%%%%%%%%%%%%%%%%%%%%%%%%%%%%%%%%%%%%%%%%%%%%%%%%%%%%
%%%%%%%%%%%%%%%%%%%%%%%%%%%%%%%%%%%%%%%%%%%%%%%%%%%%%%%%%%%%%%%%%%%%%%%%%%%%%%%%%%%%%%%%%%%%%%%%
%%%%%%%%%%%%%%%%%%%%%%%%%%%%%%%%%%%%%%%%%%%%%%%%%%%%%%%%%%%%%%%%%%%%%%%%%%%%%%%%%%%%%%%%%%%%%%%% METHOD
%%%%%%%%%%%%%%%%%%%%%%%%%%%%%%%%%%%%%%%%%%%%%%%%%%%%%%%%%%%%%%%%%%%%%%%%%%%%%%%%%%%%%%%%%%%%%%%%

\section{A New Two-Phase PINN-Based Method}\label{s.method}%<================|||=====================
We consider two training datasets, $X_{\text{data}} = \{x_d^k\}_{k=1}^{\Nd}$ and $X_{\text{pde}}  = \{x_p^k\}_{k=1}^{\Np}$, where  $X_{\text{data}}$ represents $\Nd$ observational points corresponding to noisy measurements and $X_{\text{pde}}$ denotes the set of $\Np$ collocation points employed to enforce the governing PDE residual. Moreover, $x_d^k\in \Omega$ for $k=1, \ldots, \Nd$ and $x_p^k \in \Omega$ for $k=1, \ldots,\Np$, where $\Omega \subset \mathbb{R}$ is the spatial domain in the 1D inverse PDE problem \eqref{e.InvPDE}.\footnote{Note that no separate boundary point set is introduced, as boundary conditions are not explicitly enforced in the loss function \eqref{e.loss} and are instead implicitly captured by the observational data in $X_{\text{data}}$.} The total training set is given by the union $X_{\text{train}} = X_{\text{data}} \cup X_{\text{pde}}$, with overall cardinality $\Nd + \Np$.

At the measurement points $x_d^k \in X_{\text{data}}$, the exact state $u(x)$ is corrupted by noise, yielding observations $u^\delta(x_d^k) = u(x_d^k) + \text{noise}$ satisfying
\begin{equation}\label{e.observations}
    |u^\delta(x_d^k) - u(x_d^k)| \le \delta, \quad k = 1, \ldots, \Nd,
\end{equation}
where $\delta \ge 0$ represents the given noise level. 

To approximate the unknown state solution $u: \Omega \to \mathbb{R}$ and the spatially varying parameter $c: \Omega \to \mathbb{R}$ in the 1D inverse PDE problem~\eqref{e.InvPDE} on $\Omega \subset \mathbb{R}$, we introduce two deep neural networks $\hat{u}(\cdot\,; \te_1): \Omega \to \mathbb{R}$ and $\hat{c}(\cdot\,; \te_2): \Omega \to \mathbb{R}$, parameterized by $\te_1 \in \mathbb{R}^{n_1}$ and $\te_2 \in \mathbb{R}^{n_2}$, respectively, and train them on the training dataset to fit the observational data while satisfying the governing PDE. Their evaluations at any spatial point $x^k \in X_{\text{train}}$ are denoted by $\hat{u}(x^k; \te_1)$ and $\hat{c}(x^k; \te_2)$.

{We now introduce a two-phase training procedure inspired by \texttt{DG-PINNs} \cite{zhou2024dgpinn}. 
While \texttt{DG-PINNs} was originally developed for the identification 
of constant parameters, we extend this approach to the more challenging 
setting of \eqref{e.InvPDE}, where the unknown coefficient $c(x)$ 
is a spatially varying function. Moreover, our procedure also includes a
\emph{transition phase} between the two phases, to compute hyper parameters for the second phase. }The objective of this framework is to reconstruct the clean forward solution $u(x)$ from noisy measurements and to identify the unknown parameter $c(x)$. Each phase works as explained below.

\paragraph{\textit{Phase~1.}}{This initial phase serves as a pre-training step to fit the data-driven state network $\hat{u}(x; \te_1)$ to the observed measurement data $\{x_d^k, u^\delta(x_d^k)\}_{k=1}^{\Nd}$ before introducing the governing PDE constraints. Starting from a randomly initialized parameter configuration $\te_1^0$, the model is optimized by solving

\begin{equation}\label{e.Ld}
    \bar \te_1 = \arg\min_{\te_1} \Ld(\te_1),
\end{equation}
where the data loss function $\Ld(\te_1)$ is defined as
\begin{equation}\label{e.Ldata_def}
    \Ld(\te_1) = \frac{1}{\Nd} \sum_{k=1}^{\Nd} \left(\hat{u}(x_d^k; \te_1) - u^\delta(x_d^k)\right)^2.
\end{equation}
The neural network $\hat{u}(\cdot; \bar\te_1)$, with optimal parameters $\bar \te_1$} obtained from this phase, provides an accurate initial representation of the state solution, which is subsequently used to initialize Phase~2.

\paragraph{\textit{Phase~2.}}{In this phase, the PINN framework is trained by minimizing a composite loss function that incorporates both the physical constraints imposed by the governing PDE and the empirical data observations. The composite loss function is defined by
\begin{equation}\label{e.loss}
    \mathcal{L}(\Te) = 
    \gamma_{p}\,\Lp(\Te) 
    + \gamma_{d}\,\Ld(\te_1),
\end{equation}
where $\gamma_{d}$ and $\gamma_{p}$ are weighting hyper-parameters, and $\Ld(\te_1)$ and $\Lp(\Te)$ are the loss components associated with the measurement data and the PDE residual, respectively, defined as
\begin{align}
    \Lp(\Te) 
    &= \frac{1}{\Np} \sum_{k=1}^{\Np} 
    \left( \mathcal{P}\left[\hat{u}(x_p^k;\, \te_1), 
    \hat{c}(x_p^k;\, \te_2)\right] - \phi(x_p^k)\right)^2,     
    \label{e.loss1} \\
    \Ld(\te_1) 
    &= \frac{1}{\Nd} \sum_{k=1}^{\Nd} 
    \left(\hat{u}(x_d^k;\, \te_1) - u^\delta(x_d^k)\right)^2,
    \label{e.loss2}
\end{align}
where 
$$
\Te = [{\te_1}^{\top}, {\te_2}^{\top}]^{\top} \in \mathbb{R}^n, 
\qquad n = n_1 + n_2.
$$
Precisely, the objective of this phase is to simultaneously determine $\tes_1$ and $\tes_2$, representing the optimal parameters for the unknown state solution $u(x)$ and the unknown coefficient function $c(x)$, via:
\begin{equation}\label{e.minimizer}
    \Tes = \arg\min_{\Te} \mathcal{L}(\Te),
    \qquad \Tes = [{\tes_1}^{\top}, {\tes_2}^{\top}]^{\top}.
\end{equation}
}%paragraph

\paragraph{\textit{Transition Phase.}}{To leverage the data-fitting accuracy achieved in Phase~1 and facilitate a balanced optimization between the loss terms $\Ld(\te_1)$ and $\Lp(\Te)$ in Phase~2, the parameters of the state network $\te_1$ are strategically initialized using the optimal parameters $\bar{\te}_1 \in \mathbb{R}^{n_1}$ obtained from \eqref{e.Ld} (i.e., setting $\te_1^0 = \bar{\te}_1$), whereas the parameter vector $\te_2$ for the coefficient model is initialized independently.

This fine-tuning phase employs an adaptive weighting strategy, introduced in \cite{wang2022and}, to compute the loss weights $\gamma_{d}$ and $\gamma_{p}$ in \eqref{e.loss}. Although this strategy can be applied dynamically and periodically during training, in this work, we compute these weights only once at the beginning of the phase to limit computational cost. These weights ensure that
$$
\frac{\gamma_{d}}{\Nd} \operatorname{tr}\left(J_{d} {J_d}^{\top}\right)
\quad \text{and} \quad
\frac{\gamma_{p}}{\Np} \operatorname{tr}\left(J_{p} {J_p}^{\top}\right)
$$
are balanced, where $J_{p} \in \mathbb{R}^{\Np \times n}$ and $J_{d}\in \mathbb{R}^{\Nd \times n_1}$ are the Jacobians of
$\mathcal{P}\left[\hat{u}(x^k_p;\, \te_1), \hat{c}(x^k_p; \te_2)\right] \in \mathbb{R}^{\Np}$ and $\hat{u}(x^k_d;\, \te_1) \in \mathbb{R}^{\Nd}$ with respect to the parameter vector $\Te \in \mathbb{R}^n$, respectively; i.e.,
\begin{align*}
    [J_{p}]_{k,j}   =  \frac{\mathrm{d} \mathcal{P}\left[\hat{u}(x^k_p;\, \te_1), \hat{c}(x^k_p; \te_2)\right]}{\mathrm{d} [\Te]_j}, \qquad \quad
    [J_{d}]_{k,j} = \frac{\mathrm{d} \hat{u}(x^k_d;\, \te_1)}{\mathrm{d} [\te_1]_j}.
\end{align*}
Hence, the loss weights can be expressed as
\begin{equation}\label{e.adaptive_weights}
\gamma_{d} = \frac{\Nd \mathcal R}{\operatorname{tr}(J_{d} {J_d}^{\top})}, \qquad 
\gamma_{p} = \frac{\Np \mathcal R}{\operatorname{tr}(J_{p} {J_p}^{\top})}
\end{equation}
where
\begin{align}\label{e.R}
\mathcal R =\ 
 \frac{\operatorname{tr}(J_{p} {J_p}^{\top})}{\Np} +
  \frac{\operatorname{tr}(J_{d} {J_d}^{\top})}{\Nd}.
\end{align}
}%paragraph
%<================|||=====================
\begin{algorithm}[t]
\caption{\textbf{{PINN2Inv}} }
\label{alg.InvPINN-TFFT}

\begin{algorithmic}[1]
\STATE{Input: Training datasets and hyperparameters}
\medskip

% Phase~1: Data-Driven Model
{\textbf{--- Phase~1: \textit{Data-Driven Model} ---}}
\medskip

\STATE{Initialize parameters $\te_1$ for the neural network model $\hat{u}(.; \te_1)$;}
\STATE{Set the maximum number of iterations $M_{1}$;}
\FOR{$M_{1}$ iterations/epochs}
    \STATE{Calculate the data loss $\Ld(\te_1)$ using \eqref{e.Ld};}
    \STATE{Update $\te_1$ using an optimizer;}
\ENDFOR
\STATE{Output 1: $\bar{\te}_1 = \text{arg}\min_{\te}\Ld(\te_1)$.}
\medskip

% Phase~1 to 2
{\textbf{--- Transition Phase ---}}
\medskip

\STATE{Estimate loss weights $\gamma_{d}$, $\gamma_{p}$ using \eqref{e.adaptive_weights};}
\medskip

% Phase~2: Physics-Informed Model
{\textbf{--- Phase~2: \textit{Physics-Informed} ---}}
\medskip

\STATE{Initialize parameters $\te_1$ for the neural network model  $\hat{u}(.; \te_1)$ with $\bar{\te}$;}
\STATE{Initialize parameters $\te_2$ for the neural network model  $\hat{c}(.; \te_2)$;}
\STATE{Set the maximum number of iterations $M_{2}$;}
\FOR{$M_{2}$ iterations/epochs}
    \STATE{Calculate the composite loss function $\mathcal{L}({\Te})$ using \eqref{e.loss};}
    \STATE{Update $\Te = [{\te_1}^{\top}, {\te_2}^{\top}]^{\top}$ using an optimizer;}
\ENDFOR
\STATE{Output 2: ${\Tes} = \text{arg}\min_{\Te}\mathcal{L}(\Te)$.}
\STATE{Return $\Tes = [{\tes_1}^{\top}, {\tes_2}^{\top}]^{\top}$, and estimated models ${u}^{\star}= \hat{u}(.,\, \Tes)$ and ${c}^{\star}= \hat{c}(.,\, \tes_2)$.}
\end{algorithmic}
\end{algorithm}
%<================|||=====================

Algorithm~\ref{alg.InvPINN-TFFT} summarizes our proposed method, \texttt{{PINN2Inv}}, for solving \eqref{e.InvPDE}.
Specifically, denoting the iteration counter by $t$, Phase~1 iteratively updates $\te_1^{t} \in \mathbb{R}^{n_1}$ for $t = 0, \ldots, M_1 - 1$ to yield $\bar{\te}_1 \in \mathbb{R}^{n_1}$. Following the Transition Phase where the adaptive weights $\gamma_d$ and $\gamma_p$ are computed, Phase~2 initializes $\Te^{0} = [(\te_1^{0})^{\top}, (\te_2^{0})^{\top}]^{\top} \in \mathbb{R}^{n}$ with $\te_1^{0} = \bar{\te}_1$ and a randomly initialized $\te_2^{0} \in \mathbb{R}^{n_2}$, and updates $\Te^{t} \in \mathbb{R}^{n}$ for $t = 0, \ldots, M_2 - 1$ to obtain the final optimal parameter vector $\Tes \in \mathbb{R}^{n}$.

%%%%%%%%%%%%%%%%%%%%%%%%%%%%%%%%%%%%%%%%%%%%%%%%%%%%%%%%%%%%%%%%%%%%%%%%%%%%%%%%%%%%%%%%%%%%%%%%
%%%%%%%%%%%%%%%%%%%%%%%%%%%%%%%%%%%%%%%%%%%%%%%%%%%%%%%%%%%%%%%%%%%%%%%%%%%%%%%%%%%%%%%%%%%%%%%%
%%%%%%%%%%%%%%%%%%%%%%%%%%%%%%%%%%%%%%%%%%%%%%%%%%%%%%%%%%%%%%%%%%%%%%%%%%%%%%%%%%%%%%%%%%%%%%%% ANALYSIS
%%%%%%%%%%%%%%%%%%%%%%%%%%%%%%%%%%%%%%%%%%%%%%%%%%%%%%%%%%%%%%%%%%%%%%%%%%%%%%%%%%%%%%%%%%%%%%%%
\section{Local Convergence}\label{s.Analysis}
In this section, we examine the theoretical properties of the coupled optimization problem~\eqref{e.minimizer} induced by Phase~2 of the proposed \texttt{PINN2Inv} framework (Algorithm~\ref{alg.InvPINN-TFFT}). Our theoretical investigation addresses two distinct and fundamental aspects: first, the \emph{local convergence} of gradient-based optimizers toward a minimizer of the composite training loss $\mathcal{L}(\Te)$; and second, the \emph{local identifiability and stability} of the reconstructed coefficient function $\hat{c}(x; \te_2)$ with respect to perturbations in the state approximation and its spatial derivatives. As is well known in PDE-constrained inverse problems, convergence to a small training loss does not, by itself, guarantee accurate recovery of the unknown coefficient; therefore, analyzing both optimization convergence and parameter stability is essential.

\paragraph{The Local $\mu\text{-}\mathrm{PL}^*$ Condition.}
Establishing reliable convergence for gradient-based algorithms requires that the induced loss landscape be free of spurious local minima or flat saddle regions along the optimization trajectory. In nonlinear optimization, this geometric guarantee is formalized by the Polyak--\L{}ojasiewicz (PL) inequality:
\[
\|\nabla \mathcal{L}(\Te)\|_2^2 \ge \mu \bigl(\mathcal{L}(\Te) - \mathcal{L}(\Tes)\bigr), \qquad \forall \Te \in \mathbb{R}^n,
\]
for some constant $\mu > 0$, where $\Tes$ denotes a global minimizer. Geometrically, this inequality prevents gradient-based optimizers from getting trapped: as long as the loss has not reached its global minimum ($\mathcal{L}(\Te) > \mathcal{L}(\Tes)$), the gradient norm $\|\nabla \mathcal{L}(\Te)\|_2$ remains strictly bounded away from zero, forcing the optimization trajectory to descend continuously toward $\Tes$. However, in deep neural network architectures, the presence of saddle points and non-global critical points prevents the PL inequality from holding globally across the entire parameter space $\mathbb{R}^n$ \cite{liu2022loss}.

In \cite{liu2022loss, oymak2019overparameterized}, the convergence of gradient-based methods for over-parameterized systems has been studied under the localized $\mu\text{-}\mathrm{PL}^*$ condition, which requires the PL inequality to hold only on a set $\mathcal{S} \subset \mathbb{R}^n$. Following this standard theoretical framework, we assume that the networks possess sufficient expressive capacity to achieve zero training residual at $\Tes$, i.e., $\mathcal{L}(\Tes) = 0$.\footnote{When zero training residual ($\mathcal{L}(\Theta^{*}) = 0$) is unattainable, under early stopping or in "almost" over-parameterized regimes, the $\mu\text{-}\mathrm{PL}^{*}$ condition can be relaxed to the $\mu\text{-}\mathrm{PL}^{*}_{\epsilon}$ condition \cite[Section~6]{liu2022loss}, which requires \eqref{eq:pl_star} to hold only on $\{\Theta \in \mathcal{S} : \mathcal{L}(\Theta) \ge \epsilon\}$. All subsequent local convergence results are still valid. However, we adopt $\mu\text{-}\mathrm{PL}^{*}$ throughout without loss of generality.} Under this assumption, a nonnegative loss function $\mathcal{L}$ satisfies the $\mu\text{-}\mathrm{PL}^*$ condition on $\mathcal{S}$ for some $\mu > 0$ if
\begin{equation}\label{eq:pl_star}
\|\nabla \mathcal{L}(\Te)\|_2^2 \ge \mu \mathcal{L}(\Te), \qquad \forall \Te \in \mathcal{S}.
\end{equation}
As shown in \cite{liu2022loss, oymak2019overparameterized}, if $\mathcal{L}$ satisfies~\eqref{eq:pl_star} within a ball of radius $\mathcal{O}(1/\mu)$ around an initial $\Te^0$, then a global minimizer exists inside that ball and (stochastic) gradient-based descent converges to it.

\paragraph{Role of Phase~1 and Over-Parameterization.}
In our \texttt{PINN2Inv} framework, while the coefficient network parameters $\te_2^0$ are initialized randomly at the start of Phase~2, the state network is warm-started using the data-driven pre-trained parameters $\te_1^0 = \bar{\te}$ obtained from Phase~1. Rather than initializing both networks completely at random, this informed initialization provides a physically consistent starting profile for the state variable, which is expected to guide the optimization trajectory into a well-behaved local region $\mathcal{S}$.

Finally, we operate in the over-parameterized regime where the total number of trainable network parameters exceeds the total number of training residuals, i.e., $n = n_1 + n_2 > N = \Nd + \Np$. As we formalize below through the residual Neural Tangent Kernel $K$,
%\todo{we have no defined J}
since $\operatorname{rank}(K) \le \min(N, n)$, over-parameterization is a necessary structural requirement for $K$ to attain full row rank and remain strictly positive definite. 
This latter condition holds whenever the Jacobian $J(\Te)$ is full row rank.  In the following subsections, we derive sufficient block-spectral conditions ensuring a locally full rank Jaconian and  the local $\mathrm{PL}^*$ inequality (Subsection~\ref{subsec:block_pl}) and specialize these bounds to our reaction--diffusion inverse problem (Subsection~\ref{subsec:elliptic_stability}). %, and analyze the local identifiability and noise stability of the recovered coefficient (Subsection~\ref{subsec:identifiability}).

%%%%%%%%%%%%%%%%%%%%%%%%%%%%%%%%%%%%%%%%%%%%%%%%%%%%%%%%%%%%%%%%%%%%%%%%%
\subsection{Local $\mathrm{PL}^*$ Analysis}\label{subsec:block_pl}
%%%%%%%%%%%%%%%%%%%%%%%%%%%%%%%%%%%%%%%%%%%%%%%%%%%%%%%%%%%%%%%%%%%%%%%%%

Recall \eqref{e.loss} the composite objective function $\mathcal{L}(\Te)$ minimized in Phase~2, where  $\Te = [\te_1^{\top}, \te_2^{\top}]^{\top}$. Let $\mathcal{F}_d(\te_1) \in \mathbb{R}^{\Nd}$ and $\mathcal{F}_p(\Te) \in \mathbb{R}^{\Np}$ denote the unweighted data and PDE residual vectors, defined component-wise by
\begin{equation}\label{e.Fd}
    [\mathcal{F}_d(\te_1)]_k = \hat{u}(x_d^k; \te_1) - u^\delta(x_d^k), \quad k = 1, \ldots, \Nd,
\end{equation}
and
\begin{equation}\label{e.Fp}
    [\mathcal{F}_p(\Te)]_k = \mathcal{P}\bigl[\hat{u}(x_p^k; \te_1), \hat{c}(x_p^k; \te_2)\bigr] - \varphi(x_p^k), \quad k = 1, \ldots, \Np,
\end{equation}
so that 
$$\Ld(\te_1) = \frac{1}{\Nd}\|\mathcal{F}_d(\te_1)\|_2^2\qquad \text{and} \qquad \Lp(\Te) = \frac{1}{\Np}\|\mathcal{F}_p(\Te)\|_2^2.$$
Defining the weighted residual map $F : \mathbb{R}^n \to \mathbb{R}^N$, the Phase~2 loss takes the compact nonlinear least-squares form as
\begin{equation}\label{eq:loss_F}
\mathcal{L}(\Te) = \|F(\Te)\|_2^2, \qquad \text{where} \qquad
F(\Te) = \begin{bmatrix}
\sqrt{\frac{\gamma_d}{\Nd}}\,\mathcal{F}_d(\te_1) \\[6pt]
\sqrt{\frac{\gamma_p}{\Np}}\,\mathcal{F}_p(\Te)
\end{bmatrix}.
\end{equation}
Let 
$$J_{d,\te_1}(\te_1) = \frac{\partial \mathcal{F}_d(\te_1)}{\partial \te_1}, \qquad 
J_{p,\te_1}(\Te) = \frac{\partial \mathcal{F}_p(\Te)}{\partial \te_1},  \qquad \text{and} \qquad 
J_{p,\te_2}(\Te) = \frac{\partial \mathcal{F}_p(\Te)}{\partial \te_2},$$
denote the unweighted residual Jacobian blocks. Introducing the scaled Jacobian blocks
\begin{equation}\label{eq:scaled_jacobians} 
\tilde{J}_{d,\te_1} := \sqrt{\frac{\gamma_d}{\Nd}}\,J_{d,\te_1}(\te_1), \qquad
\tilde{J}_{p,\te_1} := \sqrt{\frac{\gamma_p}{\Np}}\,J_{p,\te_1}(\Te), \qquad
\tilde{J}_{p,\te_2} := \sqrt{\frac{\gamma_p}{\Np}}\,J_{p,\te_2}(\Te),
\end{equation}
the Jacobian matrix $J(\Te) \in \mathbb{R}^{N \times n}$ with $N=\Np + \Nd$ and $n=n_1+n_2$ exhibits the block structure
\begin{equation}\label{eq:block_J}
J(\Te) = \frac{\partial F(\Te)}{\partial \Te}= \begin{bmatrix}
\tilde{J}_{d,\te_1} & 0 \\
\tilde{J}_{p,\te_1} & \tilde{J}_{p,\te_2}
\end{bmatrix}.
\end{equation}

To link the gradient norm $\|\nabla \mathcal{L}(\Te)\|_2^2$ to the conditioning of the coupled residual map, we introduce the symmetric positive semidefinite Gram matrix of the weighted residual Jacobian,
\begin{equation}\label{e.KJJt}
    K(\Te) = J(\Te)J(\Te)^{\top} \in \mathbb{R}^{N \times N},
\end{equation}
commonly referred to as {Neural Tangent Kernel} (NTK); see, e.g., \cite{wang2022and}. The NTK matrix $K(\Te)$ admits the $2 \times 2$ block decomposition
\begin{equation}\label{eq:block_K}
K(\Te) = \begin{bmatrix}
K_{11} & K_{12}^{\top} \\
K_{12} & K_{22}
\end{bmatrix},
\end{equation}
where
\begin{align*}
K_{11} &= \tilde{J}_{d,\te_1}\tilde{J}_{d,\te_1}^{\top} = \frac{\gamma_d}{\Nd} J_{d,\te_1}J_{d,\te_1}^{\top}, \\
K_{12}  &= \tilde{J}_{p,\te_1}\tilde{J}_{d,\te_1}^{\top} = \sqrt{\frac{\gamma_d \gamma_p}{\Nd \Np}}\, J_{p,\te_1}J_{d,\te_1}^{\top}, \\
K_{22} &= \tilde{J}_{p,\te_1}\tilde{J}_{p,\te_1}^{\top} + \tilde{J}_{p,\te_2}\tilde{J}_{p,\te_2}^{\top} = \frac{\gamma_p}{\Np}\bigl(J_{p,\te_1}J_{p,\te_1}^{\top} + J_{p,\te_2}J_{p,\te_2}^{\top}\bigr).
\end{align*}

Since $\nabla \mathcal{L}(\Te) = 2 J(\Te)^{\top} F(\Te)$, expanding the squared gradient norm gives
$$
\|\nabla \mathcal{L}(\Te)\|_2^2 = 4 F(\Te)^{\top} K(\Te) F(\Te).
$$
Applying the Rayleigh-quotient inequality $F(\Te)^{\top} K(\Te) F(\Te) \ge \lambda_{\min}\bigl(K(\Te)\bigr)\|F(\Te)\|_2^2$ for the symmetric matrix $K(\Te)$ together with $\mathcal{L}(\Te) = \|F(\Te)\|_2^2$, we obtain
\begin{equation}\label{eq:grad_ntk_bound}
\|\nabla \mathcal{L}(\Te)\|_2^2 \ge 4 \lambda_{\min}\bigl(K(\Te)\bigr)\mathcal{L}(\Te).
\end{equation}
Consequently, $\mathcal{L}(\Te)$ satisfies the $\mu\text{-}\mathrm{PL}^*$ condition~\eqref{eq:pl_star} on a subset $\mathcal{S} \subset \mathbb{R}^n$ whenever $\lambda_{\min}(K(\Te))$ is uniformly bounded away from zero on $\mathcal{S}$.

In a coupled inverse formulation, even if each individual network block  
(i.e., $\tilde{J}_{d,\te_1}$ and $\tilde{J}_{p,\te_2}$ has full row rank with singular values bounded away from zero, %destructive cancellation between variations in $\te_1$ and $\te_2$ through 
the coupling block $K_{12}$ could in principle cause the composite kernel $K$ to become singular or nearly singular. 
%Thus, we need a compositional guarantee ensuring that well-conditioning of the individual network blocks carries over to the coupled system. 
The following lemma provides conditions ensuring  that the smallest eigenvalue of $K(\Te)$, is bounded away from zero in a set $\mathcal{S}\in \mathbb{R}^n$.

\begin{lemma}\label{lem:block_ntk}
Let $J:= J(\Te)$ in~\eqref{eq:block_J} with the scaled Jacobian blocks~\eqref{eq:scaled_jacobians}, let $K := K(\Te)$ be partitioned as in~\eqref{eq:block_K}, and let $\mathcal{S} \subset \mathbb{R}^n$. Assume that there exist constants $a_1 > 0$, $a_2 > 0$, and $\beta \ge 0$ such that
\begin{equation}\label{eq:lemma_assumptions}
\lambda_{\min}\bigl(\tilde{J}_{d,\te_1} \tilde{J}_{d,\te_1}^{\top}\bigr) \ge a_1, \qquad
\lambda_{\min}\bigl(\tilde{J}_{p,\te_2} \tilde{J}_{p,\te_2}^{\top}\bigr) \ge a_2, \qquad
\bigl\|K_{12} K_{11}^{-1}\bigr\|_2 \le \beta,
\end{equation}
for any $\Te \in \mathcal{S}$, where $\lambda_{\min}(.)$ is the smallest eigenvalue of the underlying matrix.
Then 
\begin{equation}\label{eq:lambda_min_bound}
\lambda_{\min}(K) \ge \frac{\min\{a_1, a_2\}}{(1+\beta)^2} > 0,\quad \forall \Te \in \mathcal{S}.
\end{equation}
\end{lemma}

\begin{proof}
Since $\lambda_{\min}(\tilde{J}_{d,\te_1} \tilde{J}_{d,\te_1}^{\top}) \ge a_1 > 0$, the symmetric block $K_{11} = \tilde{J}_{d,\te_1} \tilde{J}_{d,\te_1}^{\top}$ is positive definite and hence invertible. Substituting the block definitions $K_{22} = \tilde{J}_{p,\te_1}\tilde{J}_{p,\te_1}^{\top} + \tilde{J}_{p,\te_2}\tilde{J}_{p,\te_2}^{\top}$ and $K_{12} = \tilde{J}_{p,\te_1}\tilde{J}_{d,\te_1}^{\top}$ from~\eqref{eq:block_K} into the Schur complement of $K_{11}$ in $K$ yields
\begin{align*}
S_c &= K_{22} - K_{12} K_{11}^{-1} K_{12}^{\top} \\
    &= \tilde{J}_{p,\te_2} \tilde{J}_{p,\te_2}^{\top} + \tilde{J}_{p,\te_1} (I_{n_1} - P_d) \tilde{J}_{p,\te_1}^{\top},
\end{align*}
where $P_d = \tilde{J}_{d,\te_1}^{\top} (\tilde{J}_{d,\te_1} \tilde{J}_{d,\te_1}^{\top})^{-1} \tilde{J}_{d,\te_1}$ satisfies $P_d^{\top} = P_d$ and $P_d^2 = P_d$, and is thus the orthogonal projector onto the row space of $\tilde{J}_{d,\te_1}$. Consequently, its complement $I_{n_1} - P_d$ is also an orthogonal projector and hence positive semidefinite ($I_{n_1} - P_d \succeq 0$). Thus, for any vector $y \in \mathbb{R}^{\Np}$, we end up with $y^{\top} \tilde{J}_{p,\te_1} (I_{n_1} - P_d) \tilde{J}_{p,\te_1}^{\top} y \ge 0$, which shows that $\tilde{J}_{p,\te_1} (I_{n_1} - P_d) \tilde{J}_{p,\te_1}^{\top} \succeq 0$. Furthermore, by the second spectral bound in~\eqref{eq:lemma_assumptions}, we have $\tilde{J}_{p,\te_2} \tilde{J}_{p,\te_2}^{\top} \succeq a_2 I_{\Np}$. Combining these inequalities gives
$$
S_c \succeq \tilde{J}_{p,\te_2} \tilde{J}_{p,\te_2}^{\top} \succeq a_2 I_{\Np},
$$
which implies that $y^{\top} S_c y \ge a_2 \|y\|_2^2$ for all $y \in \mathbb{R}^{\Np}$, and therefore $\lambda_{\min}(S_c) \ge a_2 > 0$.

Furthermore, $K$ admits the block congruence factorization
$$
K = Z^{\top} D Z, \quad \text{where} \qquad
D = \begin{bmatrix} K_{11} & 0 \\ 0 & S_c \end{bmatrix}, \qquad
Z= \begin{bmatrix} I_{\Nd} & X^{\top} \\ 0 & I_{\Np} \end{bmatrix},\qquad
X = K_{12} K_{11}^{-1} \in \mathbb{R}^{N_p \times N_d}.
$$
Since $D$ is symmetric block-diagonal, its smallest eigenvalue satisfies 
$$\lambda_{\min}(D) = \min\{\lambda_{\min}(K_{11}), \lambda_{\min}(S_c)\} \ge \min\{a_1, a_2\} > 0.$$
Moreover, because $R$ is upper block-triangular with identity diagonal blocks, it is invertible. Thus, its smallest singular value $\sigma_{\min}(Z) = \|Z^{-1}\|_2^{-1}$ is strictly positive. For any nonzero vector $v \in \mathbb{R}^{\Nd + \Np}$, setting $w = Z v \neq 0$ and applying the Rayleigh-quotient characterization yields
$$
v^{\top} K v = (Z v)^{\top} D (Z v) = w^{\top} D w \ge \lambda_{\min}(D) \|w\|_2^2 \ge \lambda_{\min}(D) \sigma_{\min}(Z)^2 \|v\|_2^2.
$$
Dividing by $\|v\|_2^2$ and taking the minimum over all $v \neq 0$, we obtain
$$
\lambda_{\min}(K) = \min_{v \neq 0} \frac{v^{\top} K v}{\|v\|_2^2} \ge \min\bigl\{\lambda_{\min}(K_{11}), \lambda_{\min}(S_c)\bigr\}\,\sigma_{\min}(Z)^2.
$$
Finally, the spectral norm of $Z^{-1}$ satisfies
$$
\|Z^{-1}\|_2 \le 1 + \|X^{\top}\|_2 = 1 + \|X\|_2 \le 1 + \beta,
$$
which implies $\sigma_{\min}(Z) = \|Z^{-1}\|_2^{-1} \ge (1+\beta)^{-1}$. Combining these estimates yields~\eqref{eq:lambda_min_bound}.
\end{proof}

We now translate the spectral lower bound of Lemma~\ref{lem:block_ntk} into a sufficient condition for the local $\mu\text{-}\mathrm{PL}^*$ property of the Phase~2 composite loss function $\mathcal{L}(\Te)$ defined in~\eqref{e.loss}. 

\begin{proposition}\label{prop:local_pl}
Let $\mathcal{S} \subset \mathbb{R}^n$ be a neighborhood on which the weighted residual map $F(\Te)$ in \eqref{eq:loss_F} is continuously differentiable, and let $\mathcal{L}(\Te)$ be the Phase~2 composite loss function in~\eqref{e.loss}. Suppose that the conditions in~\eqref{eq:lemma_assumptions} hold for every $\Te \in \mathcal{S}$ with constants $a_1, a_2 > 0$ and $\beta \ge 0$ independent of $\Te$. Then $\mathcal{L}(\Te)$ satisfies the local $\mu\text{-}\mathrm{PL}^*$ condition~\eqref{eq:pl_star} on $\mathcal{S}$ with constant
\begin{equation}\label{eq:mu_bound}
\mu = \frac{4 \min\{a_1, a_2\}}{(1+\beta)^2} > 0.
\end{equation}
\end{proposition}

\begin{proof}
Since $F(\Te)$ is continuously differentiable on $\mathcal{S}$, the composite loss $\mathcal{L}(\Te) = \|F(\Te)\|_2^2$ is differentiable on $\mathcal{S}$ and satisfies~\eqref{eq:grad_ntk_bound}. Substituting the uniform bound \eqref{eq:lambda_min_bound} in Lemma~\ref{lem:block_ntk} into~\eqref{eq:grad_ntk_bound} yields
\[
\|\nabla \mathcal{L}(\Te)\|_2^2 \ge \frac{4 \min\{a_1, a_2\}}{(1+\beta)^2} \mathcal{L}(\Te) = \mu \mathcal{L}(\Te), \qquad \forall \Te \in \mathcal{S},
\]
which shows that $\mathcal{L}(\Te)$ satisfies the $\mu\text{-}\mathrm{PL}^*$ condition~\eqref{eq:pl_star} on $\mathcal{S}$ with $\mu$ given by~\eqref{eq:mu_bound}.
\end{proof}

Let $\ell_i(\Te) := N F_i(\Te)^2$ for $i = 1, \ldots, N$, where $N = \Nd + \Np$. From~\eqref{eq:loss_F}, the Phase~2 objective can be written as the finite sum $\mathcal{L}(\Te) = N^{-1}\sum_{i=1}^N \ell_i(\Te)$. If the residual map $F(\Te)$ is twice continuously differentiable with respect to $\Te$ on the closed ball $\overline{B}(\Te^0, R)$, then each component loss $\ell_i(\Te) = N F_i(\Te)^2$ is also twice continuously differentiable on the compact set $\overline{B}(\Te^0, R)$. This guarantees that every $\ell_i(\Te)$ is $L_g$-smooth on $B(\Te^0, R)$ with 
a positive constant $L_g < \infty$, i.e.,
$$
\|\nabla_{\Te} \ell_i(\Te) - \nabla_{\Te} \ell_i(\Te')\|_2 \le L_g \|\Te - \Te'\|_2, \qquad \forall \Te, \Te' \in B(\Te^0, R).
$$
Once the local $\mu\text{-}\mathrm{PL}^*$ condition holds on a sufficiently large ball around the Phase~2 initialization $\Te^0$, convergence of mini-batch stochastic gradient descent is guaranteed by the following result from \cite{liu2022loss}.

\begin{theorem}[{\cite[Theorem~7]{liu2022loss}}]\label{thm:liu}
Given $\delta \in (0, 1)$, assume that $\mathcal{L}(\Te) = N^{-1}\sum_{i=1}^N \ell_i(\Te)$, where each component loss $\ell_i(\Te)$ is $L_g$-smooth on the ball $B(\Te^0, R)$ with radius
$$
R = \frac{2N\sqrt{2 L_g \mathcal{L}(\Te^0)}}{\mu \delta}, \qquad \delta \in (0, 1).
$$
Suppose further that $\mathcal{L}(\Te)$ satisfies the $\mu\text{-}\mathrm{PL}^*$ condition on a neighborhood $\mathcal{S} \subset \mathbb{R}^n$ such that $B(\Te^0, R) \subseteq \mathcal{S}$. Then, with probability at least $1 - \delta$, stochastic gradient descent (SGD) iteration 
$$ \Te^t = \Te^{t-1} - \eta s^{-1}\sum_{i\in \mathcal M_t} \nabla\ell_i(\Te^{t-1}),$$
with $\mathcal{M}_t$ as a mini-batch of size $s \in \mathbb{N}$ selected uniformly at random at iteration $t$ and step size $\eta>0$ converges to a global minimizer in $B(\Te^0, R)$; that is, for every iteration $t \ge 1$,
$$
\mathbb{E}\bigl[\mathcal{L}(\Te^{t})\bigr] \le \left(1 - \frac{\mu s \eta}{N}\right)^{t} \mathcal{L}(\Te^0), \qquad \text{where} \qquad \eta \le \frac{N\mu}{N L_g (N^2 L_g + \mu(s-1))}.
$$
\end{theorem}

While Theorem~\ref{thm:liu} is stated for stochastic mini-batch updates, the following remark clarifies how the convergence guarantee specializes to the deterministic full-batch regime.

\begin{remark}\label{rem:fullbatch_optimizers}
When the mini-batch size equals the total number of residuals ($s = N$), the stochastic update reduces to deterministic full-batch gradient descent (GD). Since $\mathcal{L}(\Te) = N^{-1}\sum_{i=1}^N \ell_i(\Te)$ is $L_g$-smooth on $B(\Te^0, R)$, \cite[Theorem~14]{liu2022loss} guarantees deterministic convergence with probability one at the rate $\mathcal{L}(\Te^{t}) \le (1 - \eta\mu)^{\top} \mathcal{L}(\Te^0)$ for step size $\eta \le 1/L_g$. While this theoretical result is established specifically for GD, in our numerical experiments we employ a two-stage full-batch gradient-based optimization scheme consisting of Adam followed by L-BFGS, as recommended in the PINN literature to overcome spectral and ill-conditioning challenges \cite{rathore2024challenges}. 
\end{remark}

Moreover, Theorem~\ref{thm:liu}, as well as its full-batch counterpart in Remark~\ref{rem:fullbatch_optimizers}, requires the local $\mu\text{-}\mathrm{PL}^*$ condition and $L_g$-smoothness to hold on the ball $B(\Te^0, R)$, whose radius $R$ scales directly with the square root of $\mathcal{L}(\Te^0)$. The following remark highlights how Phase~1 pre-training (together with initial gradient-based steps) helps localize the optimization within $\mathcal{S}$.

\begin{remark}\label{rem:phase1_neighborhood}
In our two-phase strategy with the parameter vector $\Te = [\te_1^{\top}, \te_2^{\top}]^{\top}$, the Phase~2 initial vector $\Te^0$ combines a randomly initialized coefficient vector $\te_2^0$ (bounded with high probability under standard initialization schemes) with a warm-started state parameter $\te_1^0 = \overline{\te}_1$ obtained from Phase~1 data fitting. Because $\hat{u}(\cdot;\te_1^0)$ already fits the measurement data and approximates the true state $u$, the data error in $\mathcal{L}(\Te^0)$ is very small. As a result, the initial Phase~2 loss $\mathcal{L}(\Te^0)$ should be smaller than under purely random initialization, which directly reduces the required radius $R$ and makes it easier for the ball $B(\Te^0, R)$ to remain inside $\mathcal{S}$. 
\end{remark}

\begin{remark}\label{rem:direct_vs_inverse}
Suppose we fix the coefficient parameters $\te_2$ at a given point $\Te = [\te_1^{\top}, \te_2^{\top}]^{\top}$, which corresponds to solving the direct PDE problem for $\hat{u}$ with a known coefficient $\hat{c}(\cdot;\te_2)$. In this case, the residual NTK reduces to
$$
K_u = \begin{bmatrix}
K_{11}& K_{12}^{\top} \\
K_{12} & \tilde{J}_{p,\te_1}\tilde{J}_{p,\te_1}^{\top}
\end{bmatrix}.
$$
Subtracting $K_u$ from the full matrix $K$ in~\eqref{eq:block_K} yields
$$
K - K_u = \begin{bmatrix}
0 & 0 \\
0 & \tilde{J}_{p,\te_2}\tilde{J}_{p,\te_2}^{\top}
\end{bmatrix} \succeq 0.
$$
Hence, $\lambda_{\min}(K) \ge \lambda_{\min}(K_u)$ at any fixed linearization point. In the direct PINN problem, ill-conditioning induced by differential operators can cause $K_u$ to become nearly singular  \cite{rathore2024challenges}. By contrast, the inequality above shows that the convergence of the inverse problem does not rely on the well-conditioning of the state differential operator alone: even when the direct problem fails to satisfy the $\mathrm{PL}^*$ condition ($\lambda_{\min}(K_u) = 0$), the coupled inverse objective can still satisfy $\mu\text{-}\mathrm{PL}^*$, provided the conditional hypotheses of Lemma~\ref{lem:block_ntk} and Theorem~\ref{thm:liu} hold. Nevertheless, this property alone does not imply that the inverse problem is overall easier or converges faster than the direct one, as introducing $\te_2$ can also alter the largest eigenvalue $\lambda_{\max}(K)$ and the gradient smoothness constant $L_g$.
\end{remark}

%%%%%%%%%%%%%%%%%%%%%%%%%%%%%%%%%%%%%%%%%%%%%%%%%%%%%%%%%%%%%%%%%%%%%%%%%
\subsection{Local $\mathrm{PL}^*$ Analysis for the Schr\"odinger Inverse Problem}\label{subsec:elliptic_stability}
%%%%%%%%%%%%%%%%%%%%%%%%%%%%%%%%%%%%%%%%%%%%%%%%%%%%%%%%%%%%%%%%%%%%%%%%%

We now specialize our analysis to the representative elliptic inverse problem~\eqref{e.elliptic_example}. Evaluated at the collocation set $X_{\text{pde}} = \{x_p^k\}_{k=1}^{\Np}$, the unweighted PDE residual vector $\mathcal{F}_p(\Te) \in \mathbb{R}^{\Np}$ has components, for $k = 1, \ldots, \Np$,
\begin{equation*}\label{eq:Fp_elliptic}
[\mathcal{F}_p(\Te)]_k  = a\hat{u}_{xx}(x_p^k;\te_1) + b\hat{c}(x_p^k;\te_2)\hat{u}(x_p^k;\te_1) - \varphi(x_p^k).
\end{equation*}
Differentiating $\mathcal{F}_p(\Te)$ with respect to the coefficient-network parameters $\te_2 \in \mathbb{R}^{n_2}$ yields the Jacobian
\begin{equation}\label{eq:Jp2_elliptic}
J_{p,\te_2}(\Te) = \frac{\partial \mathcal{F}_p(\Te)}{\partial \te_2} = b\operatorname{diag}\bigl(\hat{u}_p(\te_1)\bigr)\, \frac{\partial \hat{c}_p(\te_2)}{\partial \te_2} \in \mathbb{R}^{\Np \times n_2},
\end{equation}
where
$$\hat{u}_p(\te_1) = \bigl[\hat{u}(x_p^1;\te_1), \ldots, \hat{u}(x_p^{\Np};\te_1)\bigr]^{\top} \qquad \text{and} \qquad \hat{c}_p(\te_2) = \bigl[\hat{c}(x_p^1;\te_2), \ldots, \hat{c}(x_p^{\Np};\te_2)\bigr]^{\top},$$
collect the state- and coefficient-network predictions on $X_{\text{pde}}$, respectively. Here, $\operatorname{diag}\bigl(\hat{u}_p(\te_1)\bigr)$ is the diagonal matrix of entries in $\hat{u}_p(\te_1)$, and $\frac{\partial \hat{c}_p(\te_2)}{\partial \te_2}$ is the Jacobian of $\hat{c}_p(\te_2)$ with respect to $\te_2$. The factored structure in \eqref{eq:Jp2_elliptic} directly reveals how the conditioning of the sensitivity block $J_{p,\te_2}(\Te)$ depends on both the expressive conditioning of the coefficient network $\hat{c}(\cdot;\te_2)$ and the magnitude of the state approximation $\hat{u}(\cdot;\te_1)$ at the collocation points.

Moreover, evaluated at the $\Nd$ observation points $X_{\text{data}} = \{x_d^k\}_{k=1}^{\Nd}$, differentiating $\mathcal{F}_d(\te_1)$ with respect to the solution-network parameters $\te_1 \in \mathbb{R}^{n_1}$ yields the  Jacobian
\begin{equation}\label{eq:Jd1_elliptic}
     J_{{d}, \te_1}(\te_1) = \frac{\partial \mathcal{F}_d(\te_1)}{\partial \te_1}= \frac{\partial \hat{u}_d}{\partial \te_1}(\te_1) \in \mathbb{R}^{\Nd \times n_1}.
\end{equation}
where $$\hat{u}_d(\te_1) = [\hat{u}(x_d^1; \te_1), \dots, \hat{u}(x_d^{\Nd}; \te_1)]^{\top}.$$

By substituting \eqref{eq:Jp2_elliptic} and \eqref{eq:Jd1_elliptic} into the general block-structured framework of Lemma~\ref{lem:block_ntk} and Proposition~\ref{prop:local_pl}, we obtain the following specialized sufficient condition ensuring that the Phase~2 objective $\mathcal{L}(\Te)$ satisfies the local $\mu$-$\mathrm{PL}^*$ property for the elliptic inverse problem.

\begin{corollary}\label{cor:elliptic_PL}
Consider the elliptic inverse problem~\eqref{e.elliptic_example} with the Phase~2 composite loss function $\mathcal{L}(\Te)$ defined in~\eqref{e.loss} (with loss weights $\gamma_d, \gamma_p > 0$ and sample sizes $\Nd, \Np$), and let $K_{11}$ and $K_{12}$ denote the residual NTK blocks in~\eqref{eq:block_K}. Suppose that on a neighborhood $\mathcal{S} \subset \mathbb{R}^n$, the network approximations $\hat{u}(\cdot;\te_1)$ and $\hat{c}(\cdot;\te_2)$ are sufficiently smooth such that $\hat{u}(\cdot;\te_1)$ is twice continuously differentiable in space and the weighted residual map $F(\Te)$ in~\eqref{eq:loss_F} is twice continuously differentiable with respect to $\Te$. Assume further that there exist constants $\overline{\lambda}_d > 0$, $\tilde{\lambda}_p > 0$, and $\beta \ge 0$ such that for all $\Te = [\te_1^{\top}, \te_2^{\top}]^{\top} \in \mathcal{S}$, the following conditions hold:
\begin{enumerate}
    \item[\textup{(i)}] The unweighted data-fitting Gram matrix satisfies
$$\lambda_{\min}\bigl(J_{d,\te_1}(\te_1) J_{d,\te_1}(\te_1)^{\top}\bigr) \ge \overline{\lambda}_d > 0,$$
    where $J_{d,\te_1}(\te_1)$ as in~\eqref{eq:Jd1_elliptic};
    \item[\textup{(ii)}] The unweighted coefficient-block Gram matrix on $X_{\text{pde}}$ satisfies
$$\lambda_{\min}\!\bigl(J_{p,\te_2}(\Te) J_{p,\te_2}(\Te)^{\top}\bigr) \ge \tilde{\lambda}_p > 0,$$
    where $J_{p,\te_2}(\Te)$ as in~\eqref{eq:Jp2_elliptic};
\end{enumerate}
Then, there exists a finite constant $\beta \ge 0$ such that $\bigl\|K_{12}(\Te)K_{11}(\Te)^{-1}\bigr\|_2 \le \beta$ for all $\Te \in \mathcal{S}$, and the Phase~2 composite loss $\mathcal{L}(\Te)$ satisfies the local $\mu\text{-}\mathrm{PL}^*$ condition on $\mathcal{S}$ with constant
\begin{equation}\label{eq:mu_elliptic}
\mu = \frac{4}{(1+\beta)^2} \min\left\{ \frac{\gamma_d}{\Nd}\overline{\lambda}_d, \; \frac{\gamma_p}{\Np}\tilde{\lambda}_p \right\} > 0.
\end{equation}
Moreover, on any closed ball $\overline{B}(\Te^0, R) \subseteq \mathcal{S}$ with radius $R$ as in Theorem~\ref{thm:liu}, each component loss $\ell_i(\Te) = N F_i(\Te)^2$ is $L_g$-smooth on $B(\Te^0, R)$, and mini-batch SGD (as well as deterministic full-batch GD for $s = N$) converges to a global minimizer in $B(\Te^0, R)$. 
\end{corollary}
\begin{proof}
Using $\gamma_d, \Nd > 0$ and condition~\textup{(i)}, we obtain for all $\Te \in \mathcal{S}$,
\[
\lambda_{\min}\bigl(K_{11}(\Te)\bigr) = \frac{\gamma_d}{\Nd}\lambda_{\min}\bigl(J_{d,\te_1}(\te_1)J_{d,\te_1}(\te_1)^{\top}\bigr) \ge \frac{\gamma_d}{\Nd}\,\overline{\lambda}_d =: a_1 > 0.
\]
Similarly, since $\gamma_p, \Np > 0$, condition~\textup{(ii)} yields for all $\Te \in \mathcal{S}$,
\[
\lambda_{\min}\bigl(\tilde{J}_{p,\te_2}(\Te)\tilde{J}_{p,\te_2}(\Te)^{\top}\bigr) = \frac{\gamma_p}{\Np}\,\lambda_{\min}\bigl(J_{p,\te_2}(\Te) J_{p,\te_2}(\Te)^{\top}\bigr) \ge \frac{\gamma_p}{\Np}\,\tilde{\lambda}_p =: a_2 > 0.
\]
Furthermore, the uniform lower bound $\lambda_{\min}\bigl(K_{11}(\Te)\bigr) \ge a_1 > 0$ implies that $K_{11}(\Te)$ is invertible on $\mathcal{S}$ with $\bigl\|K_{11}(\Te)^{-1}\bigr\|_2 = \lambda_{\min}\bigl(K_{11}(\Te)\bigr)^{-1} \le a_1^{-1} < \infty$. 

Because $F(\Te)$ is continuously differentiable on $\mathcal{S}$ and $\overline{B}(\Te^0, R) \subseteq \mathcal{S}$, its Jacobian matrix $J(\Te)$ in~\eqref{eq:block_J} is continuous on the compact set $\overline{B}(\Te^0, R)$. In particular, the scaled Jacobian blocks $\tilde{J}_{d,\te_1}(\te_1)$ and $\tilde{J}_{p,\te_1}(\Te)$ in~\eqref{eq:scaled_jacobians} are continuous on $\overline{B}(\Te^0, R)$, so $K_{12}(\Te) = \tilde{J}_{p,\te_1}(\Te)\tilde{J}_{d,\te_1}(\te_1)^{\top}$ in~\eqref{eq:block_K} is also continuous on $\overline{B}(\Te^0, R)$. By continuity of the spectral norm, $\bigl\|K_{12}(\Te)\bigr\|_2$ is continuous on the compact set $\overline{B}(\Te^0, R)$ and therefore achieves a finite maximum $M_{12} := \max_{\Te \in \overline{B}(\Te^0, R)} \bigl\|K_{12}(\Te)\bigr\|_2 < \infty$. Thus,
\[
\bigl\|K_{12}(\Te)K_{11}(\Te)^{-1}\bigr\|_2 \le \bigl\|K_{12}(\Te)\bigr\|_2 \bigl\|K_{11}(\Te)^{-1}\bigr\|_2 \le \frac{M_{12}}{a_1} =: \beta < \infty,
\qquad \forall \Te \in \overline{B}(\Te^0, R).
\]
Hence, all hypotheses of Lemma~\ref{lem:block_ntk} and Proposition~\ref{prop:local_pl} are satisfied on $B(\Te^0, R)$, establishing~\eqref{eq:mu_elliptic}. Finally, because $F(\Te)$ is twice continuously differentiable on the compact set $\overline{B}(\Te^0, R)$, each component loss $\ell_i(\Te) = N F_i(\Te)^2$ has a continuous, bounded Hessian on $\overline{B}(\Te^0, R)$ and is therefore $L_g$-smooth on $B(\Te^0, R)$. The convergence guarantees then follow directly from Theorem~\ref{thm:liu} (as well as Remark~\ref{rem:fullbatch_optimizers}).
\end{proof}

From~\eqref{eq:Jp2_elliptic}, the coefficient-block Gram matrix admits the congruence factorization
$$J_{p,\te_2}(\Te) J_{p,\te_2}(\Te)^{\top} = b^2\operatorname{diag}\bigl(\hat{u}_p(\te_1)\bigr) \left(\frac{\partial \hat{c}_p(\te_2)}{\partial \te_2}\left(\frac{\partial \hat{c}_p(\te_2)}{\partial \te_2}\right)^{\top}\right) \operatorname{diag}\bigl(\hat{u}_p(\te_1)\bigr).$$
This representation explicitly reveals how the state predictions $\hat{u}(x_p^k;\te_1)$ weight the sensitivity of the coefficient network at every collocation point $x_p^k \in X_{\text{pde}}$, which is quantified by $\frac{\partial\hat{c}_p(\te_2)}{\partial \te_2}$. Consequently, if $\hat{u}(x_p^k;\te_1) = 0$ at any collocation point $x_p^k$, the $k$-th row of $J_{p,\te_2}(\Te)$ vanishes identically. In that case, $J_{p,\te_2}(\Te) J_{p,\te_2}(\Te)^{\top}$ becomes rank-deficient ($\lambda_{\min} = 0$), violating condition~\textup{(ii)} of Corollary~\ref{cor:elliptic_PL}.

Crucially, however, condition~\textup{(ii)} is a sufficient condition for local $\mu\text{-}\mathrm{PL}^*$ property and optimization convergence. Thus, its violation at points where $\hat{u}(x_p^k;\te_1) = 0$ does not imply failure of convergence in practice; it merely indicates that the explicit theoretical guarantee provided by~\eqref{eq:mu_elliptic} no longer applies. While one could enforce a stricter analytical assumption by requiring a uniform lower bound $|\hat{u}(x_p^k;\te_1)| \ge m_u > 0$ across all collocation points $x_p^k \in X_{\text{pde}}$, imposing such an artificial constraint on problems whose exact state vanishes on or inside $\Omega$ would distort the state approximation $\hat{u}$ during training, thereby introducing artificial errors that propagate directly into the identified coefficient $\hat{c}$ through the coupling term in the PDE residual $\mathcal{F}_p(\Te)$.

Conversely, for physical problems whose true state is intrinsically bounded away from zero on $\Omega$, the Phase~1 data-driven pre-training ensures that $\hat{u}(\cdot;\overline{\theta}_1)$ naturally stays away from zero across $X_{\text{pde}}$ and throughout a sufficiently small neighborhood $\mathcal{S}$ around $\Te^0$. In this non-vanishing regime, condition~\textup{(ii)} reduces directly to the uniform conditioning of the standalone coefficient network:
\[
\lambda_{\min}\!\bigl(J^{c}_{p,\te_2}(\te_2) J^{c}_{p,\te_2}(\te_2)^{\top}\bigr) \ge \hat{\lambda}_p > 0, \qquad \text{where} \qquad J^{c}_{p,\te_2}(\te_2) := \frac{\partial \hat{c}_p(\te_2)}{\partial \te_2},
\]
for some constant $\hat{\lambda}_p > 0$, which directly guarantees~\textup{(ii)} for $\tilde{\lambda}_p > 0$. In this case, conditions~\textup{(i)} and~\textup{(ii)} reduce to standard single-network conditions requiring the smallest eigenvalues of the Gram matrices of $\hat{u}$ and $\hat{c}$ to remain strictly positive on $\mathcal{S}$, which follows from \cite[Theorems~2 and~4]{liu2022loss} provided that the network is sufficiently wide. 
Specifically, by \cite[Theorem~2]{liu2022loss}, if the Phase~2 initialization $\Te^0 = [(\te_1^0)^{\top}, (\te_2^0)^{\top}]^{\top}$ satisfies
\[
\lambda_{\min}\!\bigl(J_{d,\te_1}(\te_1^0) J_{d,\te_1}(\te_1^0)^{\top}\bigr) > 0 \qquad \text{and} \qquad \lambda_{\min}\!\bigl(J^{c}_{p,\te_2}(\te_2^0) J^{c}_{p,\te_2}(\te_2^0)^{\top}\bigr) > 0,
\]
and the norms of the second-order derivatives of the individual network outputs $\hat{u}(\cdot;\te_1)$ and $\hat{c}(\cdot;\te_2)$ with respect to their parameters remain sufficiently small, then strict positive definiteness of both Gram matrices is preserved throughout a Euclidean ball $\overline{B}(\Te^0, R)$. Moreover, assuming to use a sufficiently wide neural network, in accordance with \cite[Section~4.2 and Theorem~4]{liu2022loss}, $\te_2^0$ is initialized randomly at the start of Phase~2, which ensures that $J^{c}_{p,\te_2}(\te_2^0) J^{c}_{p,\te_2}(\te_2^0)^{\top}$ is strictly positive definite with high probability. For the state network, $\te_1^0 = \overline{\theta}_1$ is obtained from Phase~1, which itself starts from a random initialization and trains $\hat{u}$ solely on the data loss. By \cite[Theorems~4 and~8]{liu2022loss}, the entire Phase~1 optimization trajectory remains within a ball where the data Gram matrix $J_{d,\te_1}(\te_1) J_{d,\te_1}(\te_1)^{\top}$ stays strictly positive definite with high probability; hence, $\te_1^0 = \overline{\theta}_1$ naturally inherits this property at the onset of Phase~2.

\section{Numerical Experiments}%<================|||===================== 
\label{s.numerical}
In this section, we first describe the experimental configurations used for solving each problem and then present the numerical results. All experiments were conducted with MATLAB (R2025a) on a Rocky Linux 8.10 (64-bit) server with 256 GiB memory using an NVIDIA A100 PCIe GPU (with 80 GiB on-board memory). We have used the Deep Learning Toolbox and Custom Training Using Automatic Differentiation. \footnote{ \url{https://www.mathworks.com/help/deeplearning/deep-learning-custom-training-loops.html}}

\subsection{Implementation Configuration}\label{sec.ImCo}
%-------------------------------------------------------------------------------------------------------------------
\paragraph{Network architecture and parameter initialization.}
%-------------------------------------------------------------------------------------------------------------------
We considered a sinusoidal representation network (SIREN) \cite{sitzmann2020implicit} with input dimension $d$, $L$ fully connected  layers, where the $\ell$-th hidden layer has $m_\ell$ neurons. The activation function is the sinusoidal function $h(z) = \sin(\omega_0 z)$ where $\omega_0>0$ is a frequency scaling parameter. Classical architectures based on non-periodic activation functions (such as {ReLU}) are incapable of accurately modeling fine signal details, particularly failing to represent their spatial derivatives. Conversely, SIREN relies on periodic sinusoidal activation functions, where weights act as angular frequencies and biases as phase offsets, and benefits from the fact that the derivative of a SIREN is itself a SIREN. This structural property preserves smooth, well-behaved behavior across all derivative orders, enabling effective gradient supervision when solving PDEs.

In \cite{sitzmann2020implicit}, a specialized initialization scheme is proposed with the explicit goal of preserving the activation distribution throughout the network layers. Specifically, the input (pre-activation) to any hidden sinusoidal layer is designed to follow a standard normal distribution with a variance of $1.0$. Upon passing through the sine activation, these signals are mapped into an $\arcsin$ distribution (post-activation) with a variance of $0.5$. Crucially, when these independent $\arcsin$-distributed activations are linearly combined via the weights sampled from a special uniform distribution, described below, the Central Limit Theorem guarantees that their weighted sum converges back to a standard normal distribution at the input of the subsequent layer. This continuous, closed-loop cycle effectively prevents both the vanishing and exploding of activations and gradients, ensuring robust training stability in extremely deep architectures, see Theorem 1.8 and further details in \cite{sitzmann2020implicit}. The principled initialization scheme based on the preservation of activation distributions is described as follows.

Let $x \in \Omega \subset \mathbb{R}^d$ denote any input, where $d$ denotes the dimension of the considered PDE.  For each hidden layer $\ell$, let $W^{(\ell)}$ and $b^{(\ell)}$ denote the weight matrix and bias vector, respectively. All weights and biases are initialized by sampling from a uniform distribution as described below. For the first hidden layer $(\ell = 1)$ we have
\begin{equation}
W^{(1)}_{ij} \sim \mathcal{U}\left(-\frac{1}{d},\frac{1}{d}\right), 
\qquad
b^{(1)}_{i} \sim \mathcal{U}\left(-\frac{1}{d},\frac{1}{d}\right),
\end{equation}
\begin{equation}\label{e.h1}
h^{(1)} = \sin\left(\omega_0 \left(W^{(1)} x + b^{(1)}\right)\right),
\end{equation}
where $i = 1,\dots,m_1$, and $j=1,\dots, m_0$. For subsequent hidden layers $(\ell = 2,\dots,L-1)$, we have
\begin{equation}\label{e.uniInit}
W^{(\ell)}_{ij} \sim 
\mathcal{U}\left(
-\frac{\sqrt{6/m_{\ell-1}}}{\omega_0},
\frac{\sqrt{6/m_{\ell-1}}}{\omega_0}
\right),
\qquad
b^{(\ell)}_{i} \sim 
\mathcal{U}\left(
-\frac{\sqrt{6/m_{\ell-1}}}{\omega_0},
\frac{\sqrt{6/m_{\ell-1}}}{\omega_0}
\right),
\end{equation}

\begin{equation}
h^{(\ell)} =
\sin\left(
\omega_0 \left(W^{(\ell)} h^{(\ell-1)} + b^{(\ell)}\right)
\right),
\end{equation}
where $i = 1,\dots,m_\ell$, and $j=1,\dots, m_{\ell - 1}$. The division by $\omega_0$ in \eqref{e.uniInit} is crucial to neutralize the frequency scaling. Without this adjustment, the pre-activation variance would scale by $\omega_0^2$ instead of remaining at $1.0$, leading to immediate gradient degradation \cite{sitzmann2020implicit}. Since the first hidden layer computes $h^{(1)}$ as in \eqref{e.h1}, each of the $m_1$ neurons oscillates at a frequency determined by $\omega_0$ and its corresponding weights in $W^{(1)}$; hence $\omega_0$ sets the range of spatial frequencies the network can represent, with larger values producing faster oscillations.

The last layer $(\ell = L)$ has $m_{L}$ neurons (equal to the output dimension) and is initialized similarly but without activation function. The network output is
$$\hat u(x) = W^{(L)} h^{(L-1)} + b^{(L)}.$$

In our implementation, we employ two neural networks, $\hat u(x):=\hat{u}(x; \te_1)$ and $\hat c(x):=\hat{c}(x; \te_2)$, to approximate the state solution $u(x)$ and the unknown coefficient $c(x)$, respectively. Here, $\te_1 \in \mathbb{R}^{n_1}$ and $\te_2 \in \mathbb{R}^{n_2}$ represent the trainable parameter vectors formed by concatenating all layer-wise weights $W^{(\ell)}$ and biases $b^{(\ell)}$ of each respective network. Both networks are initialized independently following the SIREN initialization scheme described above, with $\omega_{01}$ and $\omega_{02}$ denoting the frequency parameters $\omega_0$ for $\hat u$ and $\hat c$, respectively. The role of $\omega_{01}$ and $\omega_{02}$ is discussed in Subsection~\ref{sec:omega}, whereas their specific values—together with the network architectures (numbers of layers and neurons)—are specified in Subsection~\ref{sec.numRes}, where the numerical results are presented.

%-------------------------------------------------------------------------------------------------------------------
\paragraph{Training points.}
%-------------------------------------------------------------------------------------------------------------------
To generate the spatial inputs $x \in \mathbb{R}$ for both networks, a uniform grid of $2\times 10^4$ points is first constructed over the problem domain. To form the training sets $X_{\text{data}} = \{x_d^k\}_{k=1}^{\Nd}$ and $X_{\text{pde}} = \{x_p^k\}_{k=1}^{\Np}$, with $\Nd = 10^3$ and $\Np=10^4$, the two boundary endpoints are explicitly included in both sets, while the remaining $\Nd - 2$ and $\Np - 2$ interior points are randomly sampled without replacement from the interior grid points. Collocation and data points are permitted to overlap; such share spatial coordinates reflect real-world naturally placements over a continuous domain. Next, a random permutation is applied to the remaining unselected interior grid points to extract disjoint validation and test sets containing $\Nv = 10^3$ and $\Nt = 10^3$ samples, respectively. Finally, all point sets are sorted to preserve monotonic spatial ordering for evaluation and visualization.

For performance assessment, model accuracy is evaluated directly against the noise-free exact solutions $u(x)$ and $c(x)$ at the locations of the validation and test points to quantify the true reconstruction error. In contrast, to emulate realistic experimental conditions during training, synthetic Gaussian noise with a prescribed standard deviation (noise level) $\sigma$ is added to the interior training observations. Following the spatial ordering, where $x_d^1$ and $x_d^{\Nd}$ correspond to the boundary endpoints, the noisy observations are formulated as

$$ u^\delta(x_d^k) = u(x_d^k) + \epsilon^k, \quad \epsilon^k \sim \mathcal{N}(0, \sigma^2), \quad k = 2,\dots,\Nd-1, \quad \epsilon^1 = \epsilon^{\Nd} = 0, $$ indicating that exact boundary conditions are preserved without noise perturbation.

%-------------------------------------------------------------------------------------------------------------------
\paragraph{Training.}
%-------------------------------------------------------------------------------------------------------------------
In accordance with the \texttt{PINN2Inv} framework, with iteration/epoch counter $t\geq 0$, the state network $\hat{u}(\cdot\,; \te_1)$ is trained across both phases, whereas the coefficient network $\hat{c}(\cdot\,; \te_2)$ is introduced and trained only in Phase~2. Specifically, in Phase~1, the state SIREN is initialized at $\te_1 = \te_1^0$ and trained solely on the observational data to yield the pre-trained parameter vector $\bar{\te}_1$. At the onset of Phase~2, the state network is warm-started from these pre-trained parameters ($\te_1 = \bar{\te}_1$), while the coefficient SIREN $\hat{c}(\cdot\,; \te_2)$ is initialized at $\te_2 = \te_2^0$. Both models $\hat{u}(\cdot\,; \te_1)$ and $\hat{c}(\cdot\,; \te_2)$ are then jointly fine-tuned to reconstruct the state field and identify the unknown coefficient function simultaneously.
In Phase~1, the network is optimized using the Adam optimizer with a full-batch setup, where the mini-batch size equals the number of training data points. Standard Adam hyper-parameters are employed, including a gradient decay factor of 0.9, squared gradient decay factor of 0.999, and a small constant of $10^{-8}$ for preventing divide-by-zero errors, with no regularization term. Training of Phase~1 is performed for a maximum of $M_1$ epochs with a learning rate of $\alpha$. All the hyperparameter values are listed in Table~\ref{tab:hyperparams}. To prevent overfitting to measurement noise and to avoid propagating high-frequency noise into Phase~2, we employ early stopping using validation data with patience $P_1$, meaning that training terminates if no improvement in the validation loss is observed for $P_1$ consecutive validation checks. The parameters $\bar{\te}$ achieving the lowest validation loss are retained.

Although the parameters $\gamma_p$ and $\gamma_d$ in the total loss can  be recomputed periodically during Phase~2, doing so increases the computational cost while the resulting trace values do not differ significantly across periods. 
We verified this behavior experimentally; therefore, in all our implementation these parameters were computed only once and then kept fixed during Phase~2. We compute the traces of $J_d{J_d}^{\top}$ and $J_p{J_p}^{\top}$ required for the loss weighting parameters $\gamma_d$ and $\gamma_p$ (see \eqref{e.adaptive_weights}) via
$$\operatorname{tr}(J_d{J_d}^{\top}) =\|J\|_F^2 = \sum_{k=1}^{\Nd} \|J_{k,:}\|_2^2, \quad \text{and} \quad \operatorname{tr}(J_p{J_p}^{\top}) =\|J\|_F^2 = \sum_{k=1}^{\Np} \|J_{k,:}\|_2^2.$$

In Phase~2, given the total loss, the networks are trained using a two-stage optimization strategy recommended in~\cite{rathore2024challenges} with a switching epoch at $M_s$. During the first stage (up to $M_s$ epochs), we use the Adam optimizer with a learning rate of $\alpha$, as in Phase~1.
%a cosine-decayed learning rate as $\alpha_{k}  = \alpha_0\, c_{k}(\mu_0, \mu_1)$ is used \cite{loshchilov2016sgdr, matlab_cosine}, where $\alpha_0$ is the initial learning rate and
% \begin{equation}\label{e.cosine}
%     c_{k}(\mu_0, \mu_1) =  \mu_1 + 0.5(\mu_0 - \mu_1)\Big(1 + \cos\Big(\frac{k\pi}{\bar k}\Big)\Big). 
% \end{equation}
% In \eqref{e.cosine}, $\mu_0, \mu_1 > 0$ are positive constants, which implies
% $c_0(\mu_0,\mu_1)=\mu_0$, $c_{k_{\max}}(\mu_0,\mu_1)=\mu_1$, and $\bar k$ (the period) denotes the number of steps in one cosine cycle, controlling how quickly the learning rate decays from $\mu_0$ to $\mu_1$. All the other hyper-parameters required for the implementation by ADAM (e.g., first and second momentum parameters) were set to the default values identified in Matlab built-in function \texttt{adamupdate}.
In the second stage of Phase~2, the L-BFGS optimizer \cite{nocedal1999numerical} with a line search procedure (backtracking) is employed. To control the termination of the joint optimization process in Phase~2, three complementary stopping criteria were set. The L-BFGS optimizer is performed for a maximum of $M_2$ epochs and is terminated early if the validation loss does not improve for $P_2$ consecutive epochs. The network achieving the lowest validation loss is selected as the optimal model for Phase~2. In addition, we impose gradient- and step-size-based stopping criteria for the L-BFGS iterations, namely, $\|\nabla \mathcal{L}(\Te^{(t)})\|_2\leq\tau_1$ and $\|\Te^{t+1}-\Te^{(t)}\|_2\leq\tau_2$, respectively. Note that, given a small threshold $\tau_1$, the gradient tolerance condition was never satisfied. Consequently, the practical execution of the algorithm was consistently terminated either by the step tolerance criterion or by validation early stopping, which halts optimization before overfitting to noise occurs.

According to the default values specified in Matlab built-in function \texttt{lbfgsupdate}, we adjusted some required hyper-parameters: the limited memory size ($m$) of L-BFGS update, the required tolerances $\tau_1$ and $\tau_2$, and number of inner iterations ($M_\ell$) for the line search procedure. When a line search failure occurs for $t > M_s$, we let the solver restart at the subsequent iteration by flushing the limited-memory buffer and rebuilding the inverse Hessian approximation upon the  identity matrix. The inverse Hessian factor approximation is updated upon a fresh initial (scaled) identity matrix $ \gamma_t I$ at each $m$ iteration, where $\gamma_t>0$. Thus, for all $t>M_s$, the initial inverse Hessian factor $\gamma_{t}$ was set to 1. For the first initial inverse Hessian factor $\gamma_{M_s}$, when $t=M_s$, we introduce a coordinate-wise strategy to facilitate a seamless transition from the Adam optimizer to the L-BFGS fine-tuning. At the switch epoch $M_s$, let us consider $\gamma_{M_s}$ as the initial inverse Hessian factor, and $\Te^{M_s-1}$ and $\Te^{M_s}$ denote the network parameters at the last two iterations of the Adam stage. We derive the initial inverse Hessian factor: $$\gamma_{M_s} = \min(\max(\frac{\|\Te^{M_s} - \Te^{M_s-1}\|_\infty}{\|\nabla \mathcal{L}(\Te^{M_s}) - \nabla \mathcal{L}(\Te^{M_s-1})\|_\infty}, 10^{-6}, \alpha).$$ 
This formulation yields a mathematically pure, parameter-free initialization that directly bridges the coordinate-wise dynamics of the two optimization phases without requiring manual tuning. By construction, $10^{-6} \leq \gamma_{M_s}\leq \alpha$; this safeguarding condition prevents $\gamma_{M_s}$ from taking excessively small or large values.

\begin{table}[t]
\centering
\small
\caption{Common hyper-parameters used in the experiments.}
\begin{tabular}{c|ccccccccccc}
\hline
Hyper-parameters & $M_1$ & $\alpha$ & $P_1$ & $M_s$  & $M_2$ & $P_2$ & $\tau_1$ & $\tau_2$  & $\gamma$ & $m$ & $M_\ell$\\
\hline
%Example 1 &  &  &  &  &  &  &  &  &  \\
Values    & $10^3$ & $10^{-3}$ & $100$ & $100$  & $2\times 10^3$ & $100$ & $10^{-6}$ & $10^{-6}$ & $10^{-1}$ & $10$ & $20$\\
% \hline
% Example 2 &  &  &  &  &  &  &  & & &  & &  &\\
% Values    &  &  &  &  &  &  &  & & &  & &  &\\
% \hline
% Example 3 &  &  &  &  &  &  &  & & &  & &  &\\
% Values    &  &  &  &  &  &  &  & & &  & &  &\\
\hline
\end{tabular}
\label{tab:hyperparams}
\end{table}

%-------------------------------------------------------------------------------------------------------------------
\paragraph{Inference.}
%-------------------------------------------------------------------------------------------------------------------

To evaluate the performance of the trained \texttt{PINN2Inv} at the end of the training process, we use a test dataset. Let $U_{\text{test}} = \{u(x_t^k)\}_{k=1}^{\Nt}$ and $C_{\text{test}} = \{c(x_t^k)\}_{k=1}^{\Nt}$ denote the reference solutions evaluated at $X_{\text{test}} = \{x_t^k\}_{k=1}^{\Nt}$. Similarly, let $\hat U_{\text{test}} = \{\hat u(x_t^k)\}_{k=1}^{\Nt}$ and $\hat C_{\text{test}} = \{\hat c(x_t^k)\}_{k=1}^{\Nt}$ denote the corresponding predictions obtained by \texttt{PINN2Inv}. By vectorizing these quantities, we obtain $u_{\text{test}}$, $c_{\text{test}}$, $\hat u_{\text{test}}$, and $\hat c_{\text{test}}$, respectively. 

To quantify the prediction errors, we first compute the mean squared error (MSE) between the predicted and reference values for all relevant quantities of interest, defined as
\begin{equation}
  \mathcal{E}_u^{\text{MSE}} = \frac{1}{\Nt} \|u_{\text{test}} - \hat u_{\text{test}}\|_2^2, \qquad \mathcal{E}_c^{\text{MSE}} = \frac{1}{\Nt} \|c_{\text{test}} - \hat c_{\text{test}}\|_2^2.
\end{equation}

Furthermore, for a clearer and scale-invariant interpretation of the global error, we also employ the relative $L^2$ errors expressed as percentages, defined as
\begin{equation}
  \mathcal{E}_u^{\text{L2}} = 100 \times \frac{\|u_{\text{test}} - \hat u_{\text{test}}\|_2}{\|u_{\text{test}}\|_2}, \qquad  \mathcal{E}_u^{\text{L2}} = 100 \times\frac{\|c_{\text{test}} - \hat c_{\text{test}}\|_2}{\|c_{\text{test}}\|_2}.
\end{equation}

In tables of numerical results, we report testing error $\mathcal{E}_u^{\text{MSE}}$ obtained by the optimal network, whose validation loss is least in the first phase. We report $\mathcal{E}_u^{\text{MSE}}$, $\mathcal{E}_c^{\text{MSE}}$, $\mathcal{E}_u^{\text{L2}}$ and $\mathcal{E}_u^{\text{L2}}$ for the second phase.

%---------------------------------------------------------------------------------------------------------------------------------------------------
\subsection{Test Problems}\label{TestCases}
For the numerical experiments, we consider three representative inverse PDE test cases. The first two test cases are one-dimensional (1D) elliptic problems, while the third one extends the methodology to a more challenging two-dimensional (2D) domain.
\begin{enumerate}
    \item  The first test case is the following PDE  
$$ -u_{xx}(x) + c(x)u(x)= \varphi(x), \qquad x\in[-1,1],$$
where $u(-1) = u(1) = 1$, assuming the source term $\phi(x)$ is given as $- \Delta u(x) + c(x) \,  u(x)$ with exact solutions 
$$  u(x) = cos{(4\pi x)}, \quad \text{and} \qquad  c(x) = \sqrt{2} \cos{(2\pi x)} + \cos{(4\pi x)}.$$
\item The second test case is the governing elliptic PDE \cite{yu2022gradient} given by
\begin{equation}
0.01 u_{xx} - c(x)u = \varphi(x), \qquad x \in [0,1],
\end{equation}
where $u(0) = u(1) = 0$. The source term is defined as $\varphi(x) = \sin(2\pi x)$.  The exact reaction rate is given by
\begin{equation}
c(x) = 0.1 + \exp\left(-\frac{0.5(x-0.5)^2}{0.15^2}\right).
\end{equation}
Synthetic observation data for $u(x)$ are generated by numerically solving the boundary value problem using {MATLAB}'s \texttt{bvp4c} solver. Specifically, the second-order differential equation is first rewritten as a system of first-order equations and then solved on the interval $[0,1]$ with the prescribed boundary conditions. The resulting numerical solution is sampled at a set of spatial points to produce noise-free observations of $u(x)$, which are subsequently used for training. This test case  is adapted from the example available in the {DeepXDE} repository.\footnote{ \url{https://github.com/lululxvi/deepxde/blob/master/examples/pinn_inverse/diffusion_reaction_rate.py}}
\item For the spatial domain $\Omega \subseteq \mathbb{R}^d$ with $d=2$, we denote a spatial point by $(x,y) \in \Omega$ differ from the scalar variable $x$ used in the one-dimensional test cases. 
The governing PDE \cite{bellavia2018elliptical} is given by
\begin{equation}
    -\Delta u(x,y) + c(x,y) u(x,y) = \phi(x,y), \quad (x,y) \in \Omega:=(0, 1) \times (0, 1),
    \label{eq:pde_2d}
\end{equation}
subject to $u(x,y) = 1$ on the border of the spatial domain. The exact solution field $u(x,y)$ and the spatially varying coefficient function $c(x,y)$ to be identified are given by:
\begin{equation}
    u(x,y) = 16x(1-x)y(1-y) + 1,
    \label{eq:true_u_2d}
\end{equation}
\begin{equation}
    c(x,y) = 1.5 \sin(4\pi x) \sin(6\pi y) + 3 \left( (x - 0.5)^2 + (y - 0.5)^2 \right) + 2.
    \label{eq:true_c_2d}
\end{equation}
The source term $\phi(x,y)$ is derived analytically as $\phi(x,y) = -\Delta u(x,y) + c(x,y) u(x,y)$, where $-\Delta u(x,y) = -\left( u_{xx} + u_{yy} \right) = 32 \left( x(1-x) + y(1-y) \right)$.

\end{enumerate}
%---------------------------------------------------------------------------------------------------------------------------------------------------
\subsection{Asymptotic Scaling of Loss Weights}\label{Asy}
Let $\hat{u}(x; \te_1)$ denote the model representing the solution function $u(x)$ with frequency parameter $\omega_{01}:=\omega$ and weights $\te_1 \in \mathbb{R}^{n_1}$, and let $\hat{c}(x; \te_2)$ denote the model representing the unknown coefficient $c(x)$ with frequency parameter $\omega_{02}:=\omega$ and weights $\te_2 \in \mathbb{R}^{n_2}$. 
For the 1D elliptic PDE in \eqref{e.elliptic_example}, the residual operator is given by
$$\mathcal{P}[\hat{u}(x; \te_1), \hat{c}(x; \te_2)] - \phi(x) = -\frac{\partial^2 \hat{u}(x; \te_1)}{\partial x^2} + \hat{c}(x; \te_2)\hat{u}(x; \te_1) - \phi(x).$$

Evaluated at the $\Nd$ observation points $\{x_d^k\}_{k=1}^{\Nd}$, $\hat{u}_d(\te_1) = [\hat{u}(x_d^1; \te_1), \dots, \hat{u}(x_d^{\Nd}; \te_1)]^{\top}$, the data Jacobian matrix $J_d \in \mathbb{R}^{\Nd \times n}$ takes the block-sparse form:
\begin{equation}\label{eq:J_data}
    J_{{d}} = \left[ J_{{d}, \te_1} \quad \Big| \quad \mathbf{0} \right], \qquad \text{with} \quad J_{{d}, \te_1} = \frac{\partial \hat{u}_d(\te_1)}{\partial \te_1} \in \mathbb{R}^{\Nd \times n_1}.
\end{equation}
Conversely, evaluated over the $\Np$ collocation points $\{x_p^k\}_{k=1}^{\Np}$, the PDE Jacobian matrix $J_{{p}} \in \mathbb{R}^{\Np \times n}$ decomposes into two block components:
\begin{equation}\label{eq:J_pde}
    J_{{p}} = \left[ J_{{p}, \te_1} \quad \Big| \quad J_{{p}, \te_2} \right],
\end{equation}
where, letting $\hat{u}_p(\te_1)$, $\hat{c}_p(\te_2)$, and $\hat{u}_{xx,p}(\te_1)$ denote the vectors of $\hat{u}(x, \te_1)$, $\hat{c}(x, \te_2)$, and $\frac{\partial^2 \hat{u}(x, \te_1)}{\partial x^2}$ evaluated at $\{x_p^k\}_{k=1}^{\Np}$, the blocks take the compact matrix form
\begin{align}
    J_{{p}, \te_1} &= -\frac{\partial \hat{u}_{xx,p}(\te_1)}{\partial \te_1} + \operatorname{diag}(\hat{c}_p(\te_2)) \frac{\partial \hat{u}_p(\te_1)}{\partial \te_1} \in \mathbb{R}^{\Np \times n_1}, \label{eq:J_pde_theta1} \\
    J_{{p}, \te_2} &= \operatorname{diag}(\hat{u}_p(\te_1)) \frac{\partial \hat{c}_p(\te_2)}{\partial \te_2} \in \mathbb{R}^{\Np \times n_2}. \label{eq:J_pde_theta2}
\end{align}
The corresponding Gram matrix traces are  
\begin{align*}
    \mathrm{TR}_{\mathrm{pde}} &= \operatorname{tr}\left( J_{{p}} J_{{p}}^{\top} \right) = \| J_{{p}, \te_1} \|_F^2 + \| J_{{p}, \te_2} \|_F^2, \\
    \mathrm{TR}_{\mathrm{data}} &= \operatorname{tr}\left( J_{{d}} J_{{d}}^{\top} \right) = \| J_{{d}, \te_1} \|_F^2.
\end{align*}

Using the submultiplicative property of matrix norms together with $\|\operatorname{diag}(\cdot)\|_2 = \|\cdot\|_\infty \le \|\cdot\|_2$, the asymptotic bounds in Appendix~\ref{app.deriv} (\eqref{e.O1}--\eqref{eq:ct2} and \eqref{eq:final_global_asymptotic_bound}) directly yield:
\begin{align*}
    \left\|J_{{p},\te_2}\right\|_F &\le \|\hat{u}_p(\te_1)\|_2 \left\| \frac{\partial \hat{c}_p(\te_2)}{\partial\te_2} \right\|_F = \mathcal{O}(\omega_{01}^{-1}) \cdot \mathcal{O}(1) = \mathcal{O}(\omega_{01}^{-1}), \\
    \left\|J_{{p},\te_1}\right\|_F &\le \left\| \frac{\partial \hat{u}_{xx,p}(\te_1)}{\partial \te_1} \right\|_F + \|\hat{c}_p(\te_2)\|_2 \left\| \frac{\partial \hat{u}_p(\te_1)}{\partial\te_1} \right\|_F = \mathcal{O}(\omega_{01}^2) + \mathcal{O}(\omega_{02}^{-1}) \cdot \mathcal{O}(1).
\end{align*}
Since $\omega_{01}, \omega_{02} \ge 1$, combining both blocks leads the leading-order behavior tobe governed by $\omega_{01}^4$. From \eqref{eq:J_data} and \eqref{e.O1},
\begin{align*}
    \left\|J_{{d},\te_1}\right\|_F = \left\| \frac{\partial \hat{u}_d(\te_1)}{\partial\te_1} \right\|_F = \mathcal{O}(1), 
    \end{align*}
Therefore
\begin{equation}
    \mathrm{TR}_{\mathrm{pde}} = \mathcal{O}\left( \omega_{01}^4 \right), \qquad \mathrm{TR}_{\mathrm{data}} = \mathcal{O}(1). \label{eq.As1}
\end{equation}

Finally, recall the trace-balanced loss scheme in the transition phase and 
$$ \gamma_{p} = \frac{\Np \mathcal R}{\mathrm{TR}_{\mathrm{pde}}} = 1 + \frac{\Np}{\Nd} \cdot \frac{\mathrm{TR}_{\mathrm{data}}}{\mathrm{TR}_{\mathrm{pde}}}, \qquad \gamma_{d} = \frac{\Nd \mathcal R}{\mathrm{TR}_{\mathrm{data}}} = 1 + \frac{\Nd}{\Np} \cdot \frac{\mathrm{TR}_{\mathrm{pde}}}{\mathrm{TR}_{\mathrm{data}}}. $$
By \eqref{eq.As1}, the weighting PDE loss is forced to be one; $\gamma_{p} \approx 1$. In contrast, the data loss weighting coefficient $\gamma_{d}$ scales as $\mathcal{O}(\omega_{01}^4)$,  elevating the data loss weight to counterbalance the gradient dominance exerted by the PDE residual during fine-tuning. In our numerical experiments, the transition-phase weights consistently exhibit this predicted behavior; see Subsection~\ref{sec.numRes}

%-------------------------------------------------------------------------------------------------------------------
\subsection{Role of the Frequency Scaling Parameter $\omega_0$ in SIREN}\label{sec:omega}

The frequency scaling parameter $\omega_0$ governs the frequency range that a SIREN network can represent: by \eqref{e.h1}, the neurons of the first hidden layer oscillate at frequencies of the order of $\omega_0$ times their weights, and the subsequent sine layers combine them into richer oscillatory patterns. In our two-network formulation, $\omega_{01}$ and $\omega_{02}$ play this role for the state approximation $\hat{u}(x; \te_1)$ and the coefficient approximation $\hat{c}(x; \te_2)$, respectively. Although both networks have the same architecture, the models enter the PDE residual in different ways: $\hat{u}(x; \te_1)$ is differentiated twice, whereas the coefficient network $\hat{c}(x; \te_2)$ is never differentiated. We therefore discuss them separately.

\paragraph{The parameter $\omega_{01}$ in the state network.}

\begin{figure}[H]
    \centering
    \includegraphics[width=0.6\linewidth]{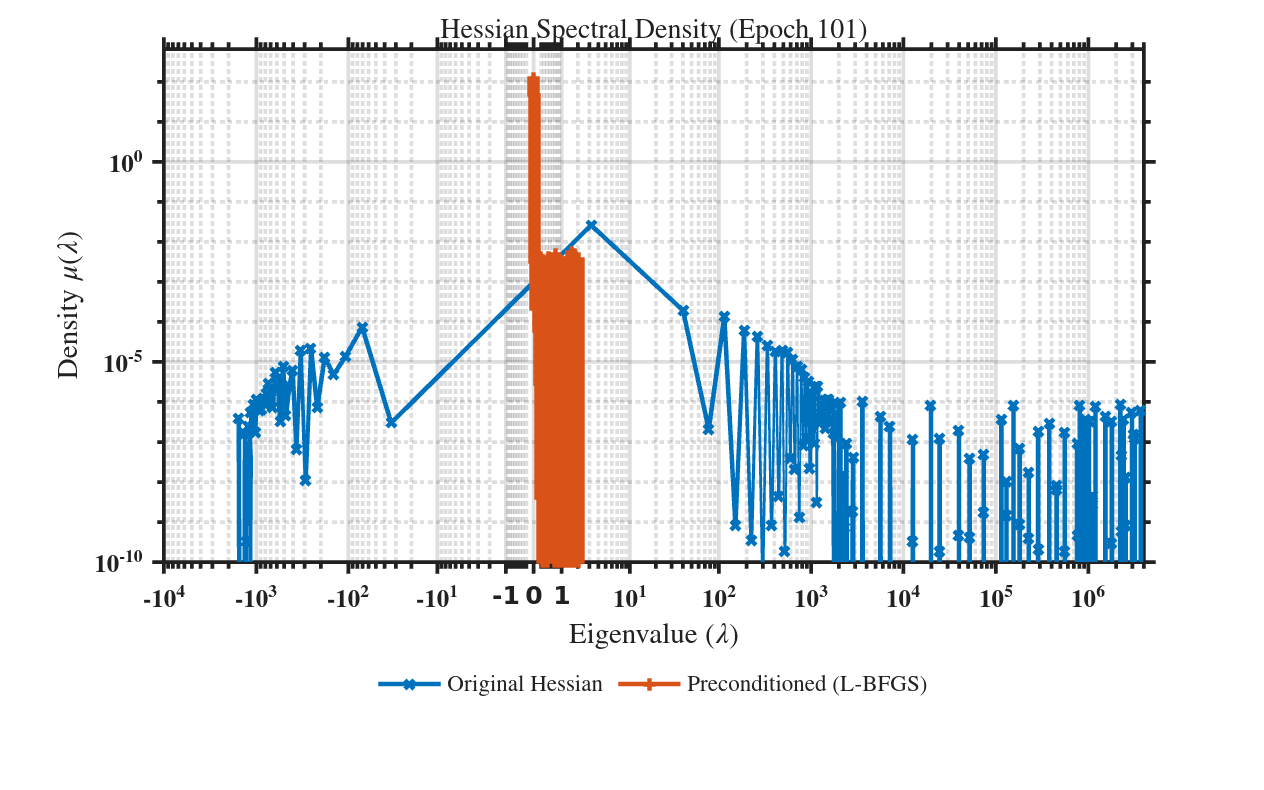}
    \caption{Density analysis per epoch 101 (switching to L-BFGS): Hessian and preconditioned Hessian}
    \label{fig_density}
\end{figure}

Selecting the frequency scaling parameter $\omega_{01}$ in the state network $\hat{u}(x\,;\te_1)$ entails a fundamental trade-off between spectral expressivity and optimization conditioning. On the one hand, $\omega_{01}$ governs the frequency bandwidth of the sinusoidal basis functions; hence, it must be sufficiently large for $\hat{u}(x\,;\te_1)$---and, by the self-similarity of sinusoidal derivatives, its second spatial derivative $\hat{u}_{xx}(x\,;\te_1)$---to resolve the oscillatory modes of the exact solution without underfitting. We note that while the SIREN initialization scheme keeps the spatial derivative magnitude itself moderately scaled at initialization, each spatial differentiation still introduces a multiplicative factor of $\omega_{01}$ into the parameter sensitivities; see \eqref{e.uxxAbs} in Appendix~\ref{app.deriv}. On the other hand, as seen in Subsection~\ref{Asy}, $\mathrm{TR}_{\mathrm{pde}}=\mathcal{O}(\omega_{01}^4)$ and $\gamma_d=\mathcal{O}(\omega_{01}^4)$, see \eqref{eq.As1}. Large values of $\omega_{01}$ thus make the PDE term dominate the gradient of the loss. Moreover, since $K$ is positive semidefinite, its largest eigenvalue satisfies 
$$\lambda_{\max}(K) \le \operatorname{tr}(K) = \Vert{}J\Vert{}_F^2 = \frac{\gamma_d}{N_d} \mathrm{TR}_{\mathrm{data}} + \frac{\gamma_p}{N_p} \mathrm{TR}_{\mathrm{pde}} = 2\mathcal R,$$
where $R$ is the constant defining the trace-balanced weights in \eqref{e.R}. This upper bound on $\lambda_{\max}(K)$ grows like $\omega_{01}^4$. Hence, large values of $\omega_{01}$ may increase the largest eigenvalue of $K$ up to the order $\omega_{01}^4$, which worsens the conditioning of the problem and severely restricts the admissible step sizes of standard gradient descent. This directly motivates our hybrid Adam--L-BFGS strategy, where Adam provides adaptive coordinate-wise gradient rescaling during the early iterations, followed by L-BFGS, which incorporates quasi-Newton curvature preconditioning to overcome ill-conditioning. The hybrid Adam--L-BFGS optimization strategy recommended in~\cite{rathore2024challenges}, we performed a dedicated run of Test Case~1 to examine the Hessian spectral density at the transition to L-BFGS (after $100$ Adam epochs). To compute the Hessian spectral density, we use the Stochastic Lanczos Quadrature (SLQ) framework; see Appendix~\ref{app1}. This methodology follows standard implementations in PyHessian \cite{9378171}.\footnote{ \url{https://github.com/amirgholami/PyHessian}} Figure~\ref{fig_density} shows conditioning of the loss function \eqref{e.loss} with and without L-BFGS preconditioning. As shown in this figure, already at the first L-BFGS epoch (epoch~101), the approximate inverse Hessian acts as an effective preconditioner, clustering the eigenvalues of the preconditioned Hessian around~$1$ and significantly improving the conditioning once Adam has brought the iterate into a neighborhood of the solution. This justifies the use of the hybrid Adam–L-BFGS optimization strategy in \texttt{PINN2Inv}.

\paragraph{The parameter $\omega_{02}$ in the coefficient network.}
The coefficient network $\hat{c}(x; \te_2)$ appears only algebraically through the product $\hat{c}(x; \te_2)\hat{u}(x; \te_1)$ in $\mathcal{P}[\hat{u}(x; \te_1), \hat{c}(x; \te_2)] - \phi(x)$. Its evaluation $\hat{c}_p(\te_2)$ at collocation points enters the Jacobian block $J_{p,\te_2}$ in~\eqref{eq:J_pde_theta2}. By Appendix~\ref{app.deriv}, $\|\partial\hat{c}_p(\te_2)/\partial\te_2\|_F = \mathcal{O}(1)$, so the contribution of  $\hat{c}_p(\te_2)$ to $\mathrm{TR}_{\mathrm{pde}}$ does not grow with $\omega_{02}$. As a result, the Gram traces and the loss weights $\gamma_d,\gamma_p$ are practically insensitive to $\omega_{02}$. Therefore, $\omega_{02}$ is not limited by derivative-induced amplification and can be chosen according to the expected spatial variation of $c(x)$. If $\omega_{02}$ is too small, $\hat c$ becomes overly smooth and fails to capture the oscillations of $c(x)$. If $\omega_{02}$ is too large, $\hat{c}_p(\te_2)$ can contain high-frequency components that are weakly identifiable: a perturbation of $\hat{c}_p(\te_2)$ changes the residual through the product $\hat{c}_p(\te_2)\hat{u}_p(\te_1)$, and, because of the second derivative in the residual, this change can be compensated by a perturbation of the state network. %This is consistent with the weak identifiability analyzed in Subsection~\ref{subsec:identifiability}.

In practice, we select $\omega_{01}$ and $\omega_{02}$ by comparing the errors obtained for several pairs of values. As described in Subsection~\ref{sec.numRes}, the resulting trends are consistent with the analysis above.

%-------------------------------------------------------------------------------------------------------------------
\subsection{Numerical Results}\label{sec.numRes}

In this subsection, we evaluate the performance and the robustness of \texttt{PINN2Inv} on the test cases described in Subsection~\ref{TestCases}. The state network $\hat u$ and the coefficient network $\hat c$ are SIRENs with frequency parameters $\omega_{01}$ and $\omega_{02}$, respectively, whose values are specified for each test case. Both networks share the same architecture with $L=3$ layers, with widths $m_0=d$, $m_1=m_2=100$ and $m_L=1$, where $d=1$ for the one-dimensional problems and $d=2$ for the two-dimensional one. All results are reported at the best training epoch determined (by early stopping) at the minimum validation total loss.

Before presenting the results for the three test cases, we describe how $\omega_{01}$ and $\omega_{02}$ were selected, using Test Case~1 as the reference problem. We compared the errors obtained across all 36 pairs with $\omega_{01}, \omega_{02} \in \{1, 2, 4, 5, 15\}$, using one realization per pair. The testing loss in the Phase~1, testing loss, and testing mean square error of $\hat u$ and $\hat u$ in the Phase~2 are reported in Table~\ref{tab:omega_mse_grid}. Because the coefficient network $\hat{c}(\cdot\,; \te_2)$ is not involved in Phase~1, the Phase~1 data loss $\mathcal{L}_d$ depends solely on $\omega_{01}$ and remains constant across all values of $\omega_{02}$. Across the grid, the results confirm the trade-off analyzed in Subsection~\ref{sec:omega}: small values such as $\omega_{01} = 1$ underfit both $u$ and $c$, whereas overly large values such as $\omega_{01} = 15$ induce severe second-derivative amplification, sharply increasing $\mathcal{L}$ and $\mathcal{E}_{u_{xx}}^{\text{MSE}}$ and causing early termination at Epoch~100. For a fixed $\omega_{01}$, increasing $\omega_{02}$ initially improves coefficient reconstruction up to $\omega_{02} \in \{4, 5\}$, after which further increases (e.g., $\omega_{02} = 15$) degrade $\mathcal{E}_c^{\text{MSE}}$ due to weak identifiability. Overall, $(\omega_{01}, \omega_{02}) = (5, 4)$ and $(5, 5)$ emerge as the best-performing configurations, achieving the lowest coefficient errors.

Table~\ref{tab:omega_ntk_grid} reports the NTK traces and adaptive loss weights, computed once at the transition phase (immediately after $\hat{c}(\cdot\,;\theta_2)$ is randomly initialized with $\omega_{02}$) and kept fixed throughout Phase~2. As shown in Subsection~\ref{Asy}, although $\mathrm{TR}_{\mathrm{pde}}$ depends on both $\omega_{01}$ and $\omega_{02}$, its dominant contribution scales with a high-order power of $\omega_{01}$. The numerical results reflect this directly: increasing $\omega_{01}$ from $1$ to $15$ drives $\mathrm{TR}_{\mathrm{pde}}$ and $\gamma_d$ up by over three orders of magnitude, whereas $\mathrm{TR}_{\mathrm{data}}$ remains comparatively moderate and $\gamma_p \approx 1$ throughout. By contrast, for a fixed $\omega_{01}$, changing $\omega_{02}$ barely affects $\mathrm{TR}_{\mathrm{pde}}$ and $\gamma_d$ (varying by less than $0.75\%$), while $\mathrm{TR}_{\mathrm{data}}$ and $\gamma_p$ stay practically constant.

\subsubsection{Test Case~1.} Table~\ref{tab:hyperparams} summarizes the hyper-parameters used by \texttt{PINN2Inv} for the training task in this example and the evaluation of \texttt{PINN2Inv} with and without Phase~1. 

\begin{figure}[H]
\centering

\begin{subfigure}{0.65\textwidth}
    \centering
    \includegraphics[width=\linewidth]{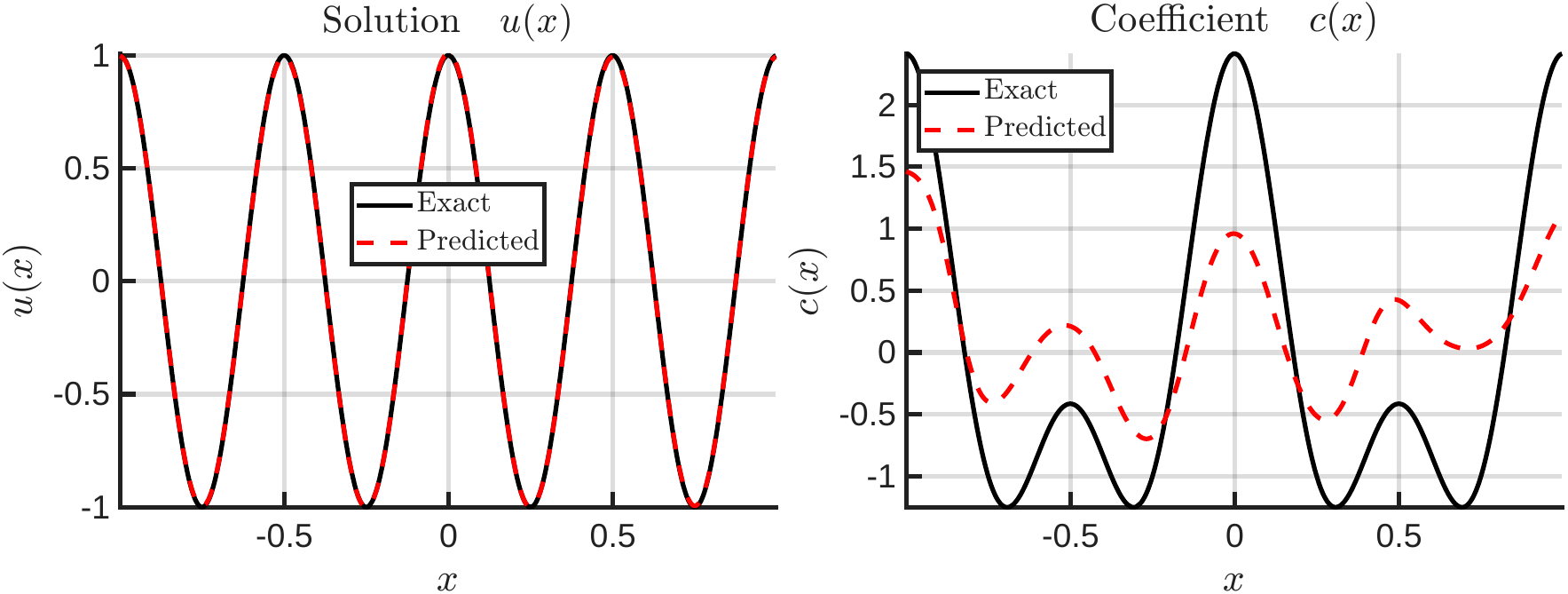}
    \caption{without Phase~1}
\end{subfigure}
\\
\begin{subfigure}{0.65\textwidth}
    \centering
    \includegraphics[width=\linewidth]{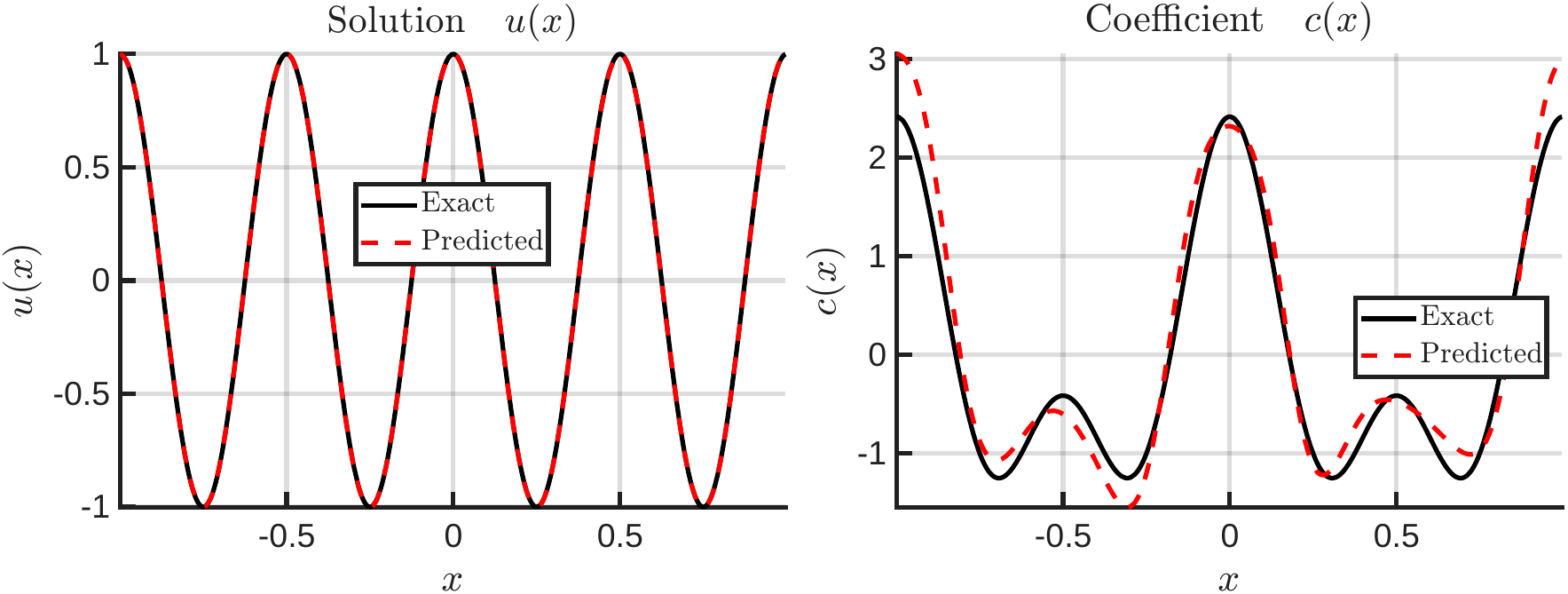}
    \caption{with Phase~1}
\end{subfigure}
\caption{\small Reconstructed solutions at the best epoch of \texttt{PINN2Inv} for Test Case~1.}
\label{fig.test1_sol}
\end{figure}

\begin{figure}[H]
\centering
\begin{subfigure}{0.8\textwidth}
    \centering
    \includegraphics[width=\linewidth]{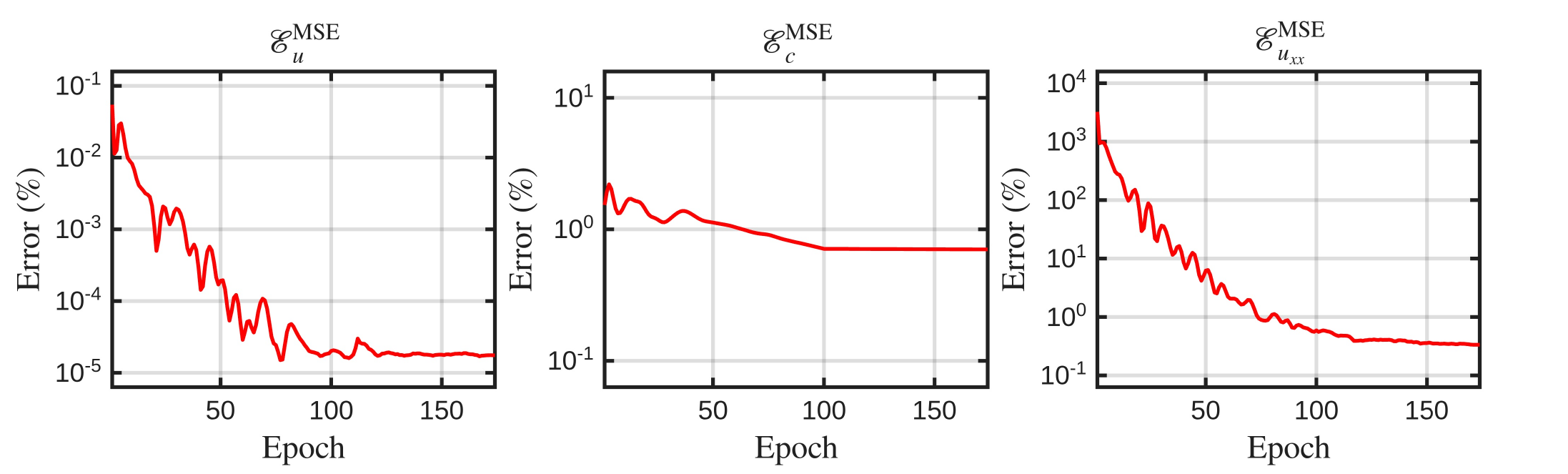}
    \caption{without Phase~1}
\end{subfigure}
\\
\begin{subfigure}{0.8\textwidth}
    \centering
    \includegraphics[width=\linewidth]{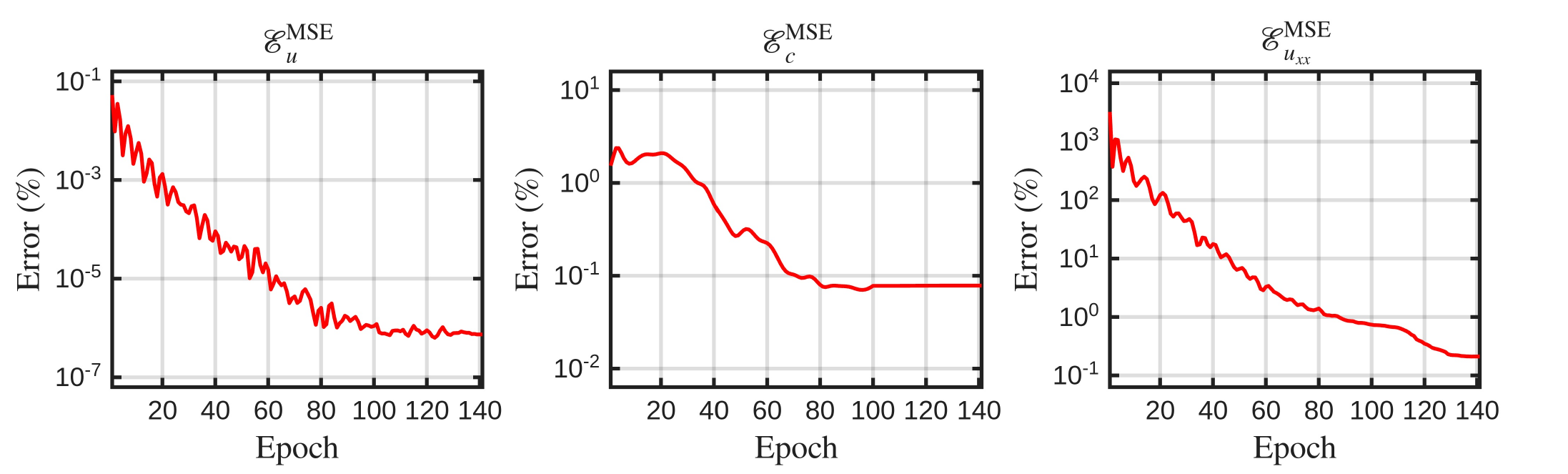}
    \caption{with Phase~1}
\end{subfigure}
\caption{\small Mean square errors during training process by \texttt{PINN2Inv} for Test Case~1.}
\label{fig.test1_err}
\end{figure}

\begin{figure}[H]
\centering
\begin{subfigure}{0.8\textwidth}
    \centering
    \includegraphics[width=\linewidth]{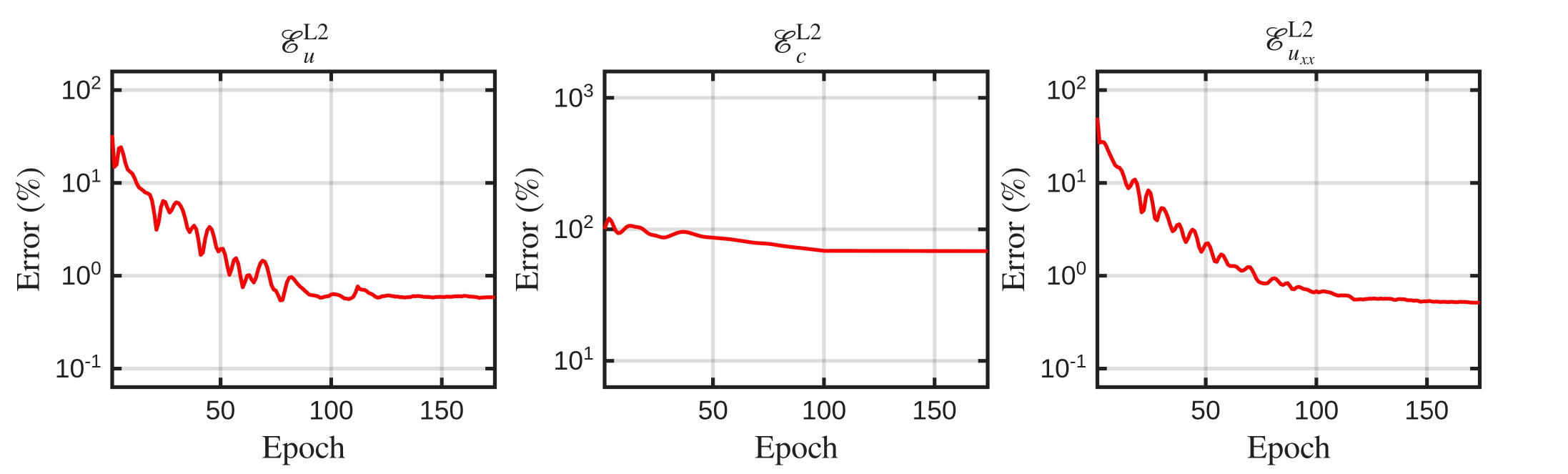}
    \caption{without Phase~1}
\end{subfigure}
\\
\begin{subfigure}{0.8\textwidth}
    \centering
    \includegraphics[width=\linewidth]{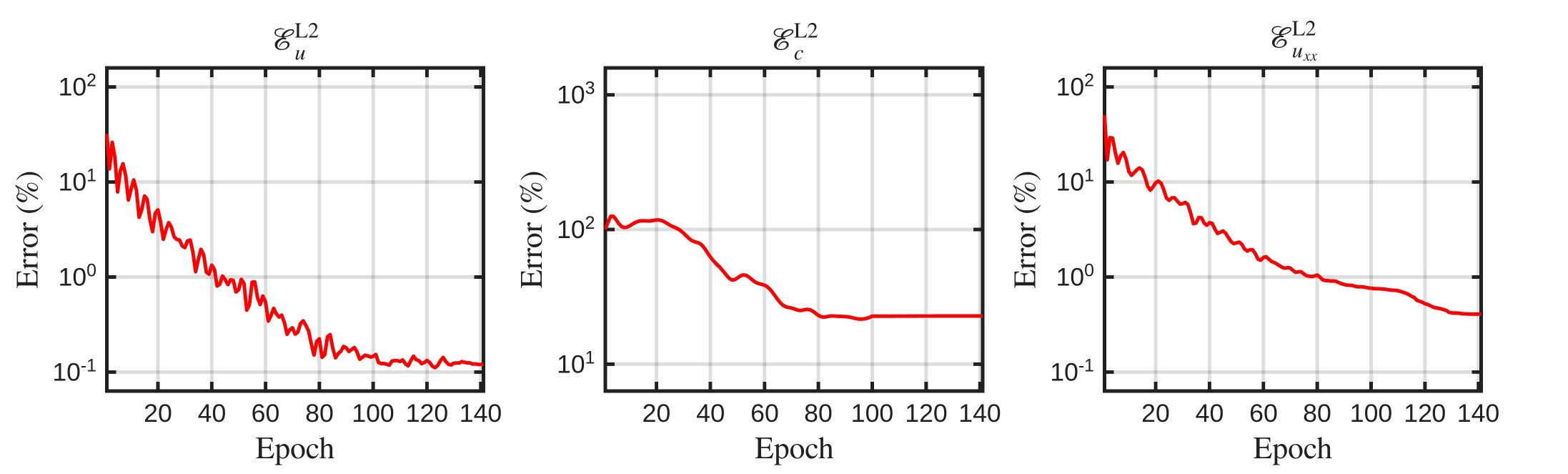}
    \caption{with Phase~1}
\end{subfigure}
\caption{\small L2 errors during training process by \texttt{PINN2Inv} for Test Case~1.}
\label{fig.test1_L2err}
\end{figure}

\begin{figure}[H]
\centering

\begin{subfigure}{0.48\textwidth}
    \centering
    \includegraphics[width=\linewidth]{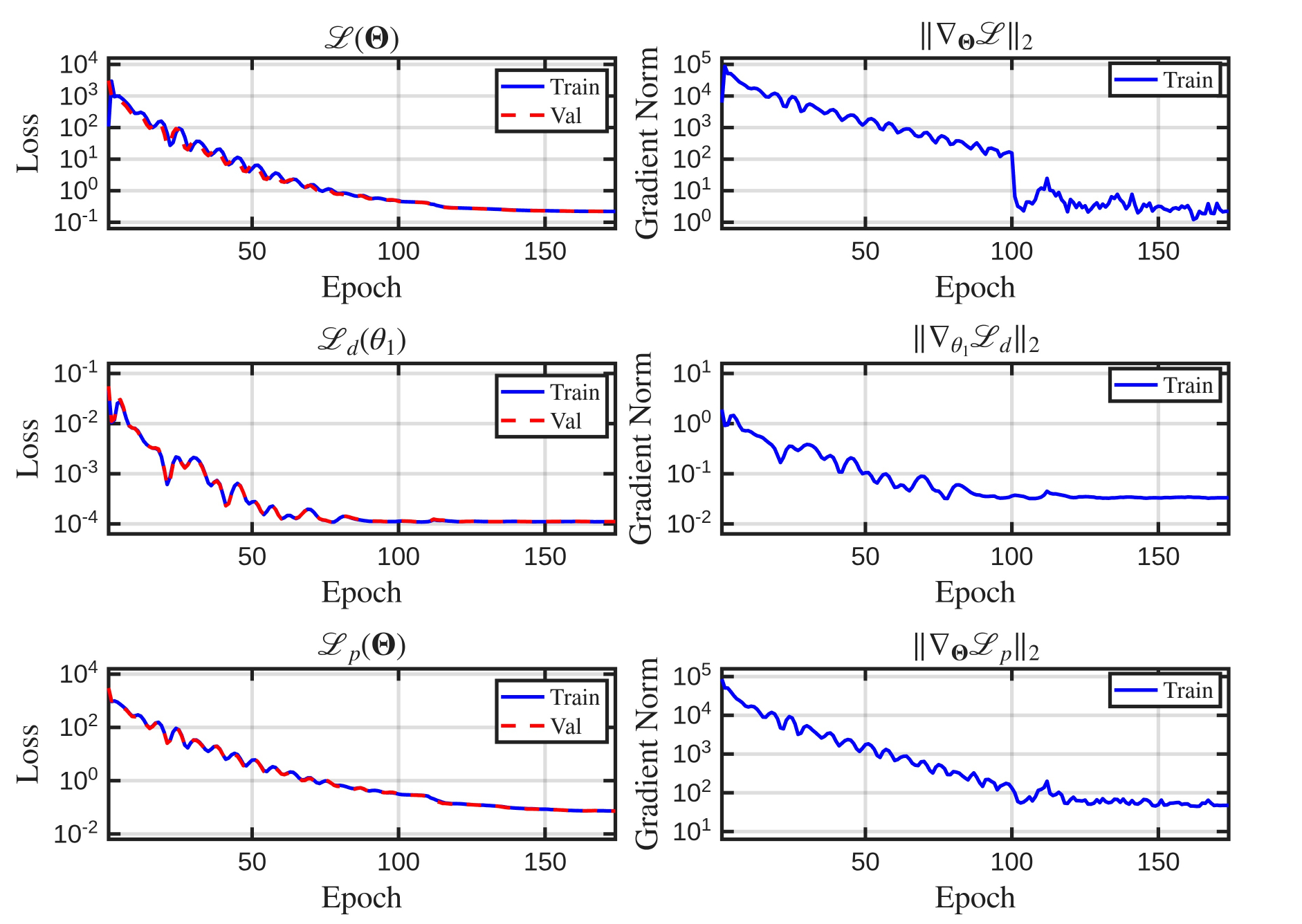}
    \caption{without Phase~1}
\end{subfigure}
\hfill
\begin{subfigure}{0.48\textwidth}
    \centering
    \includegraphics[width=\linewidth]{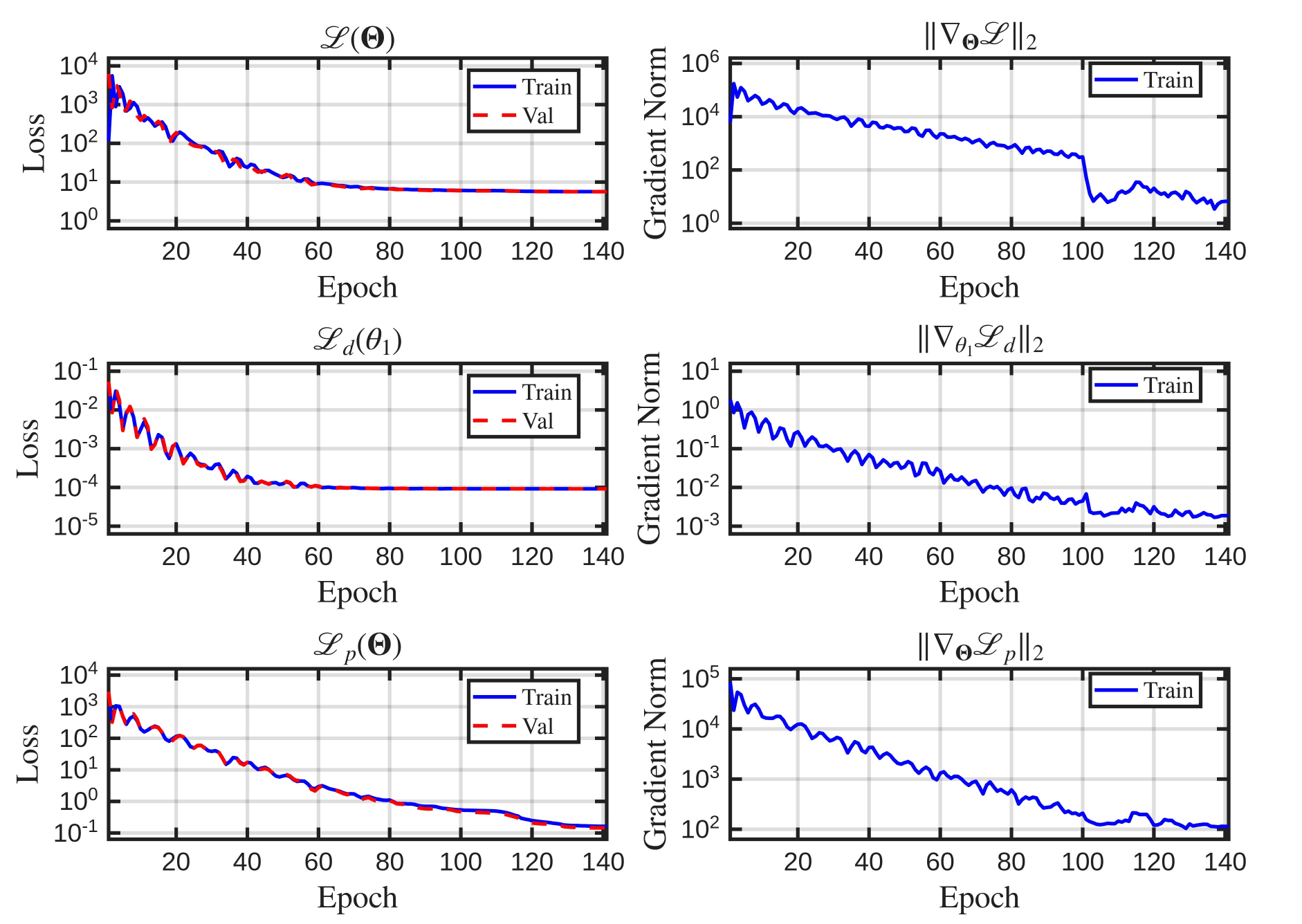}
    \caption{with Phase~1}
\end{subfigure}
\caption{\small The evolution of losses and gradients norms by \texttt{PINN2Inv} for Test Case~1.}
\label{fig.test1_lg}
\end{figure}

Figure~\ref{fig.test1_sol} shows the reconstructed solution field and unknown coefficient, at the best epoch. Based on obtained results, incorporating Phase~1 significantly enhances the reconstruction accuracy of $c(x)$ while the solution $u(x)$ is well retrieved in both scenarios. Figure~\ref{fig.test1_err} and \ref{fig.test1_L2err} illustrates the mean square and L2 errors of solution field, unknown coefficient, and spatial derivatives during the training. Additional results, including the evolution of total, data and PDE losses for training ad validation sets, and their corresponding gradients norms for training set are reported in Figure~\ref{fig.test1_lg}. Including Phase~1 yields more accurate reconstructions of both $u(x)$ and $c(x)$ with lower relative errors and fewer training epochs. Moreover, the training loss and gradient norm never decay to very small values, yet the recovered solution and coefficient fields remain sufficiently accurate.

Table~\ref{tab.test1_main} shows that incorporating Phase~1 substantially improves reconstruction accuracy, reducing $\mathcal{E}_c^{\mathrm{L2}}$ from $68.32\%$ to $22.79\%$ and $\mathcal{E}_u^{\mathrm{L2}}$ from $0.59\%$ to $0.12\%$ while requiring fewer epochs ($139$ vs.\ $171$). Notably, training without Phase~1 attains a smaller composite loss $\mathcal{L}(\Theta)$ yet yields higher errors in the predicted $u$, $c$, and $u_{xx}$, directly illustrating that %Remark~\ref{rem:S_vs_NTK}: 
minimizing the residual does not guarantee accurate coefficient recovery. In both cases, $\mathcal{E}_{u_{xx}}^{\mathrm{MSE}}$ remains several orders of magnitude larger than $\mathcal{E}_u^{\mathrm{MSE}}$, reflecting the inherent ill-conditioning of second-order differentiation. We note that $u(x)$ vanishes at some points inside the domain, showing that 
the method still recovers $c(x)$ reliably despite 
the sufficient condition~(ii) fails.
%of Corollary~\ref{cor:elliptic_PL}, fail at those points, the method still recovers $c(x)$ reliably.

\subsubsection{Test Case~2.}
\begin{figure}[H]
\centering

\begin{subfigure}{0.65\textwidth}
    \centering
    \includegraphics[width=\linewidth]{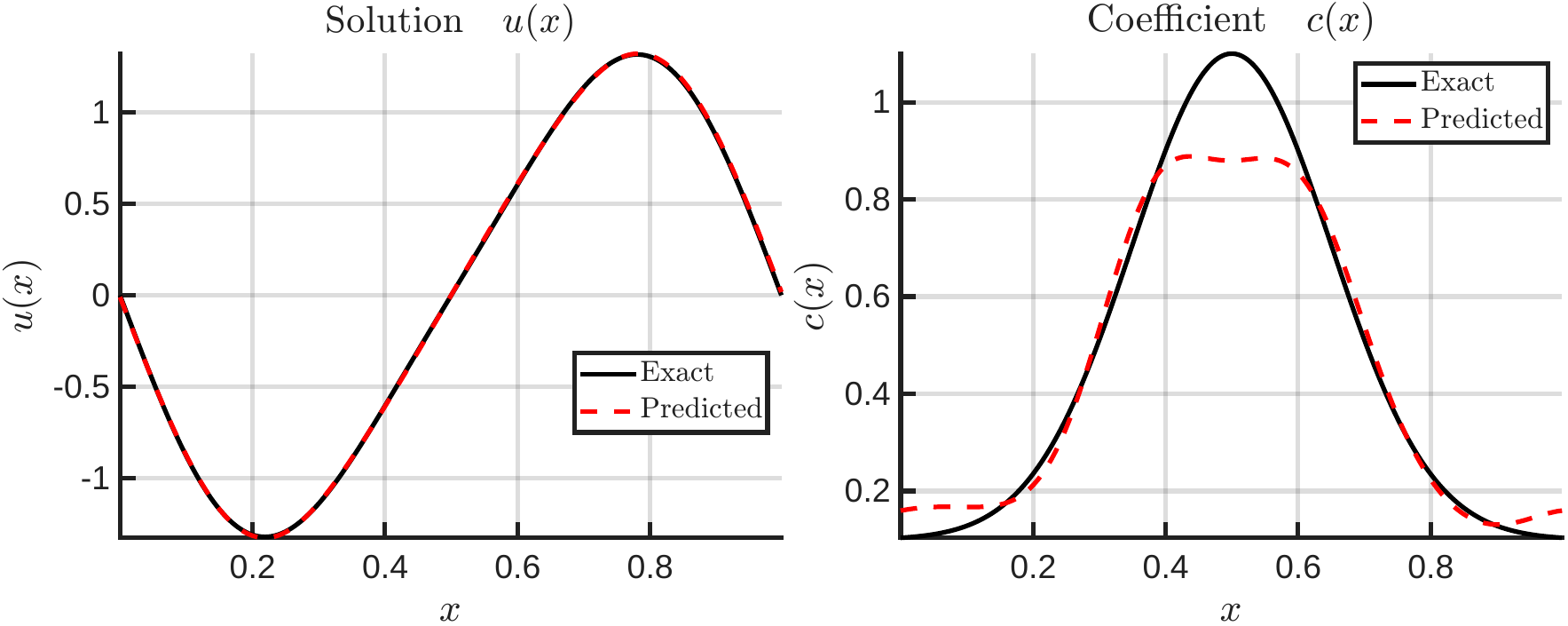}
    \caption{without Phase~1}
\end{subfigure}
\\
\begin{subfigure}{0.65\textwidth}
    \centering
    \includegraphics[width=\linewidth]{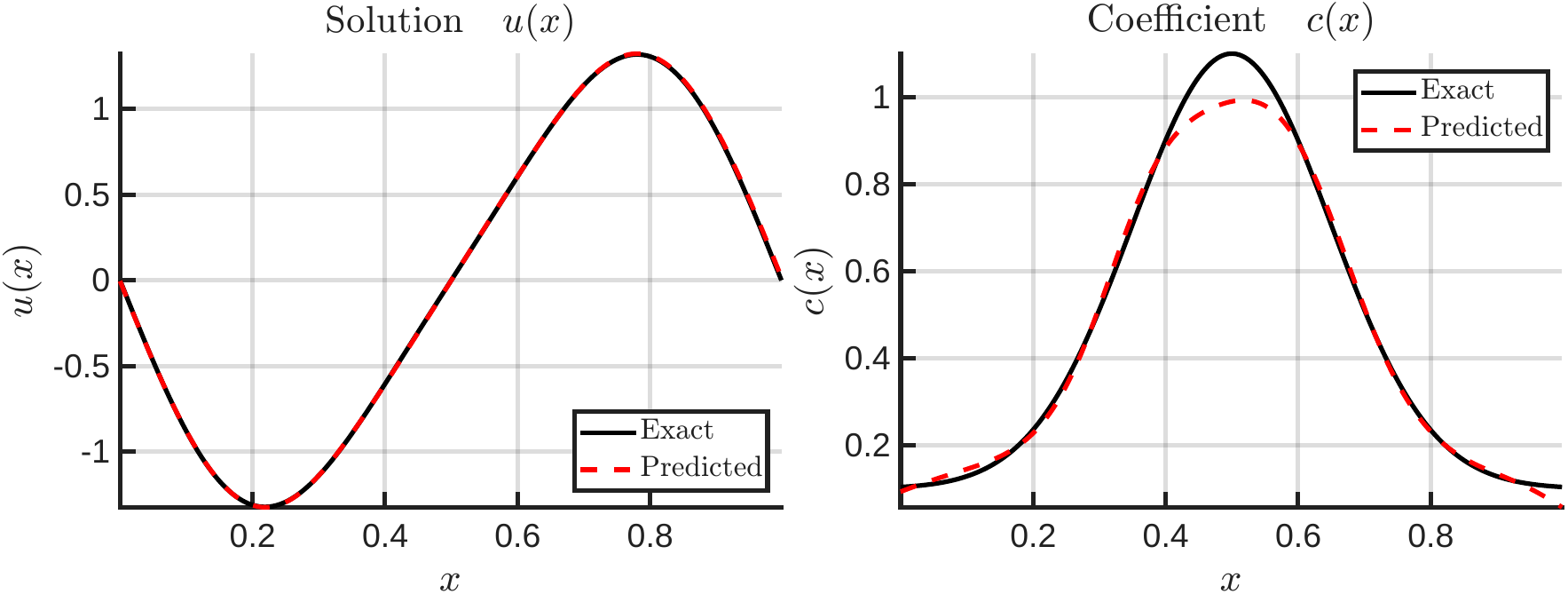}
    \caption{with Phase~1}
\end{subfigure}
\caption{\small Reconstructed solutions at the best epoch of \texttt{PINN2Inv} for Test Case~2.}
\label{fig.test2_sol}
\end{figure}

\begin{figure}[H]
\centering
\begin{subfigure}{0.8\textwidth}
    \centering
    \includegraphics[width=\linewidth]{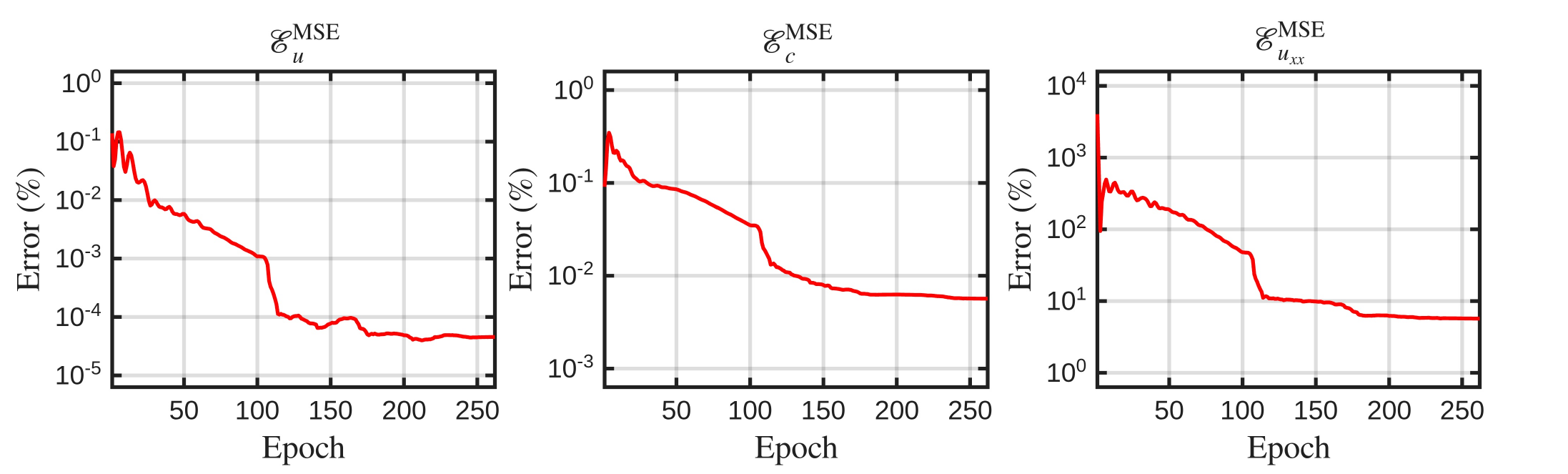}
    \caption{without Phase~1}
\end{subfigure}
\\
\begin{subfigure}{0.8\textwidth}
    \centering
    \includegraphics[width=\linewidth]{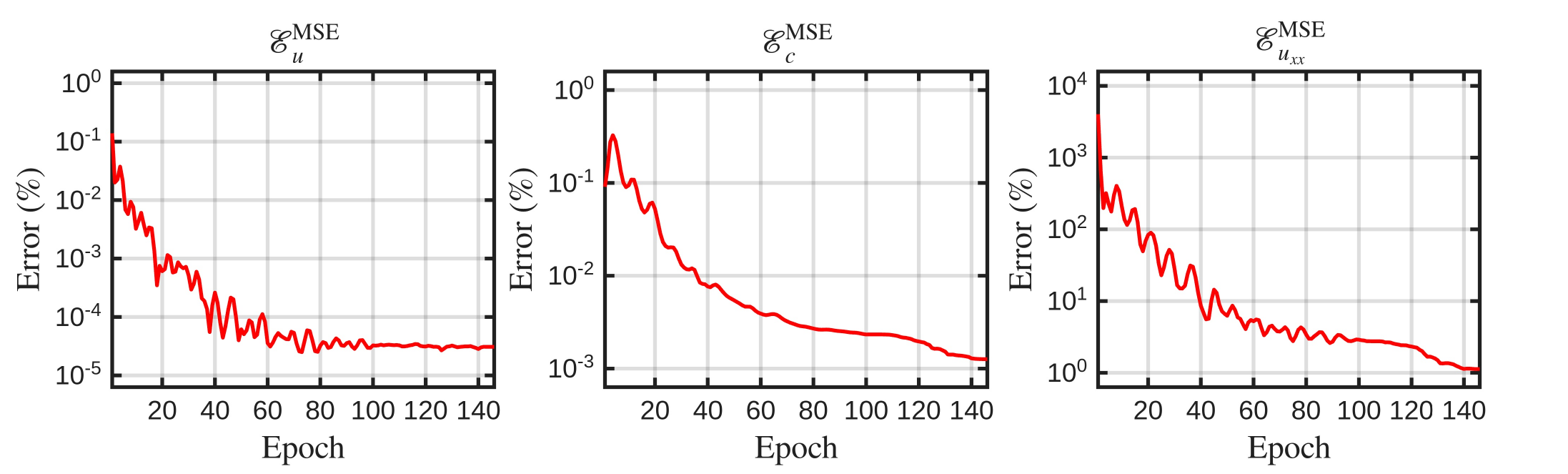}
    \caption{with Phase~1}
\end{subfigure}
\caption{\small Mean square errors during training process by \texttt{PINN2Inv} for Test Case~2.}
\label{fig.test2_err}
\end{figure}

\begin{figure}[H]
\centering
\begin{subfigure}{0.8\textwidth}
    \centering
    \includegraphics[width=\linewidth]{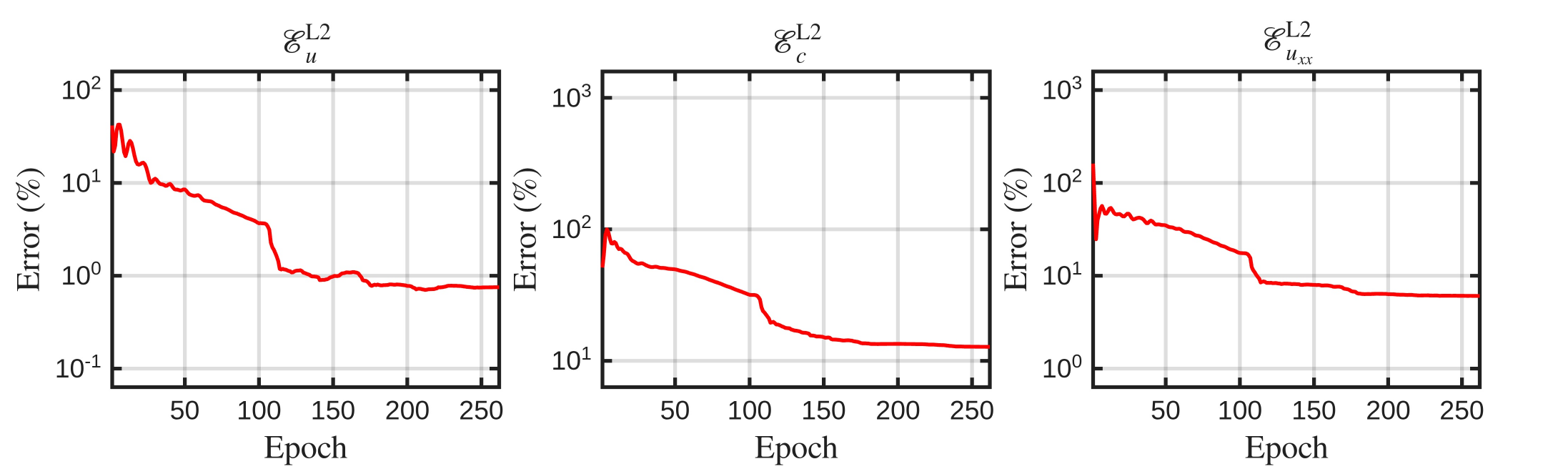}
    \caption{without Phase~1}
\end{subfigure}
\\
\begin{subfigure}{0.8\textwidth}
    \centering
    \includegraphics[width=\linewidth]{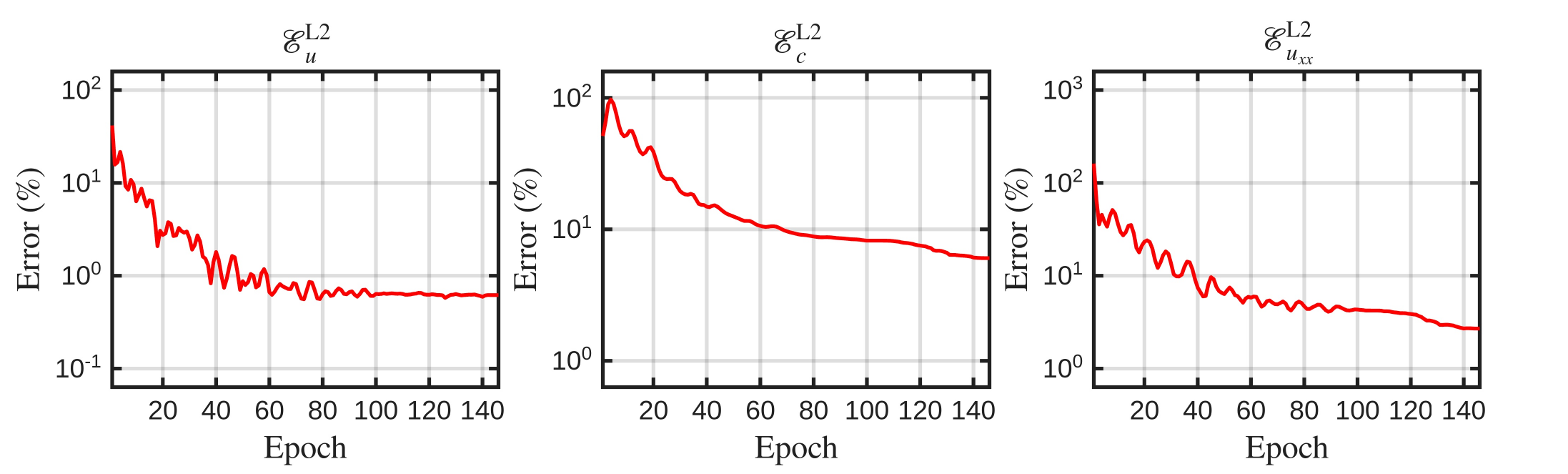}
    \caption{with Phase~1}
\end{subfigure}
\caption{\small L2 errors during training process by \texttt{PINN2Inv} for Test Case~2.}
\label{fig.test2_L2err}
\end{figure}

\begin{figure}[H]
\centering

\begin{subfigure}{0.48\textwidth}
    \centering
    \includegraphics[width=\linewidth]{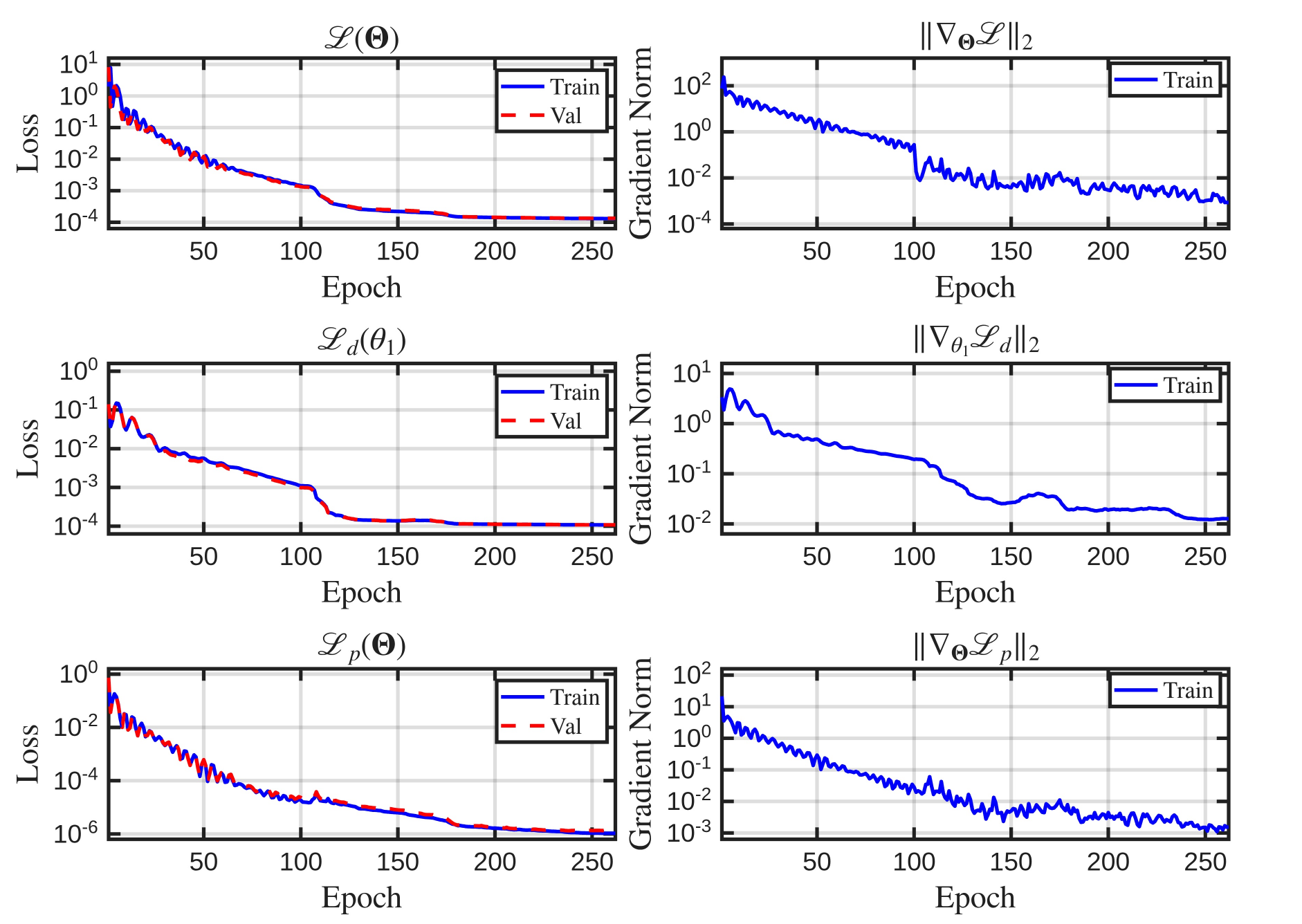}
    \caption{without Phase~1}
\end{subfigure}
\hfill
\begin{subfigure}{0.48\textwidth}
    \centering
    \includegraphics[width=\linewidth]{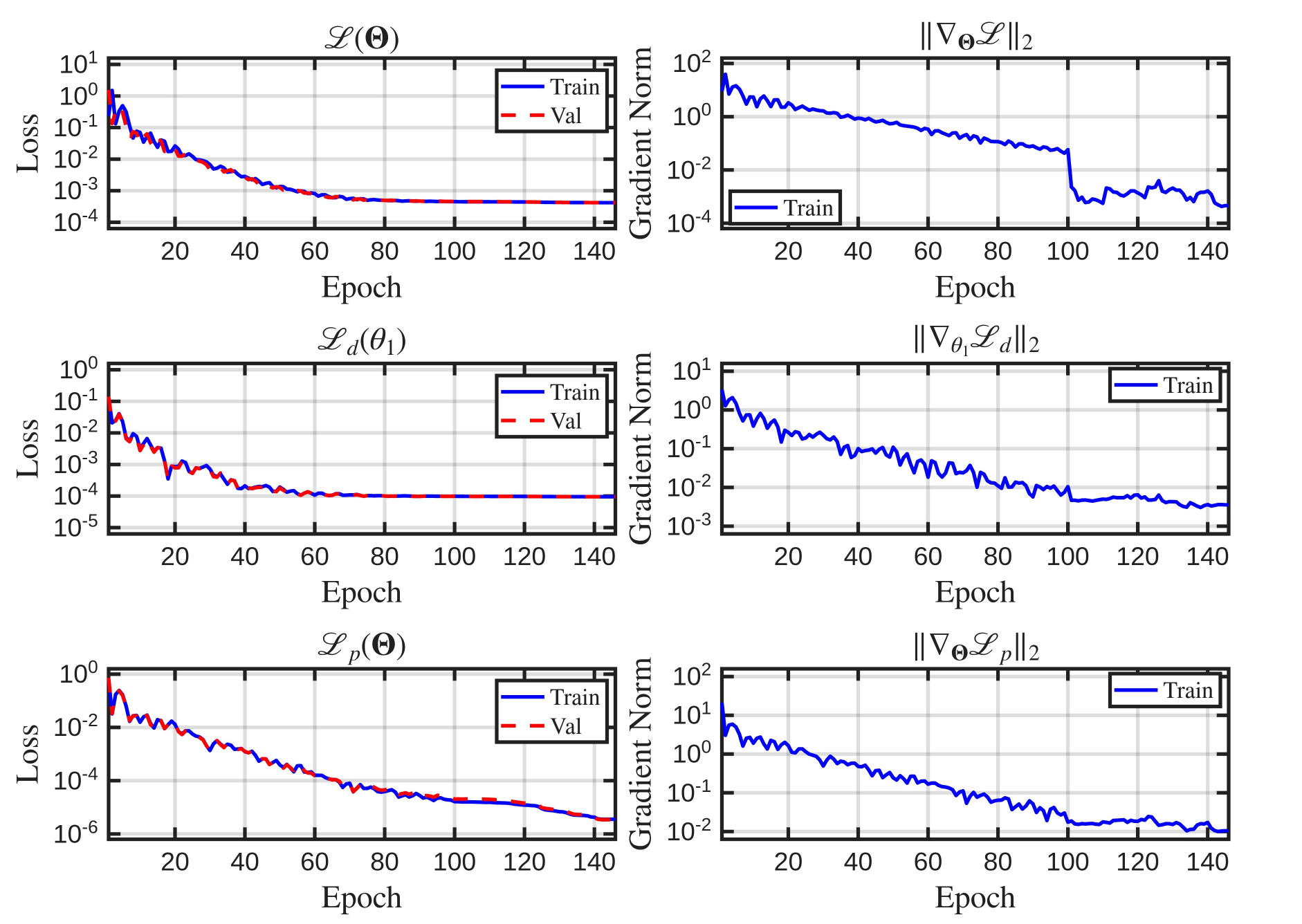}
    \caption{with Phase~1}
\end{subfigure}
\caption{\small The evolution of losses and gradients norms by \texttt{PINN2Inv} for Test Case~2.}
\label{fig.test2_lg}
\end{figure}

We also used the same hyper-parameters listed in Table~\ref{tab:hyperparams} for training \texttt{PINN2Inv} in the example.
The quantitative evaluation for Test Case~2 is presented in Table~\ref{tab.test2_main}. Together with the reconstructed fields at the best epoch (Figure~\ref{fig.test2_sol}), the evolution of solution, derivative, and parameter errors (Figures~\ref{fig.test2_err} and \ref{fig.test2_L2err}), and the loss and gradient dynamics (Figure~\ref{fig.test2_lg}), these results confirm the findings from Test Case~1: incorporating Phase~1 improves the reconstruction accuracy of $u(x)$ and $c(x)$ with fewer epochs and lower relative errors, while the composite loss and gradient norm remain noticeably above zero throughout training, primarily due to the PDE residual contribution.

Table~\ref{tab.test2_main} confirms the same benefits for Test Case~2: Phase~1 halves $\mathcal{E}_c^{\mathrm{L2}}$ (from $12.78\%$ to $6.10\%$), reduces $\mathcal{E}_{u_{xx}}^{\mathrm{L2}}$ from $6.06\%$ to $2.70\%$, and cuts the number of Phase~2 epochs from $260$ to $143$. Consistent with results obtained in Test Case~1, the run without Phase~1 reaches a slightly lower total loss $\mathcal{L}(\Theta)$ ($6.86\times 10^{-5}$ vs.\ $1.29\times 10^{-4}$) despite larger reconstruction errors. Moreover, while the exact $u(x)$ remains well behaved inside the domain, it vanishes at the boundaries ($u(0)=u(1)=0$), which violates the sufficient condition~(ii) of Corollary~1 at those points. Despite this boundary violation, the method still recovers both $u(x)$ and $c(x)$ reliably. In addition, the small coefficient $0.01$ multiplying $u_{xx}$ scales down the dominant second-derivative term in $\mathrm{TR}_{\mathrm{pde}}$ by a factor of $10^{-4}$, yielding much smaller NTK traces ($\mathrm{TR}_{\mathrm{pde}} = 6.14\times 10^{6}$ vs.\ $1.29\times 10^{11}$ in Test Case~1) and well-balanced loss weights ($\gamma_p \approx 1.30$, $\gamma_d \approx 4.35$), which mitigates the ill-conditioning induced by the second-order differential operator.

\subsubsection{Test Case~3.}
All training, validation, and testing samples are generated on the corresponding two-dimensional grids. All settings remain consistent with the implementation configuration described in Subsection~\ref{sec.ImCo}, with the exception of the network architectures. To train \texttt{PINN2Inv}, we also used the same hyper-parameters listed in Table~\ref{tab:hyperparams}.

\begin{figure}[H]
\centering

\begin{subfigure}{0.6\textwidth}
    \centering
    \includegraphics[width=\linewidth]{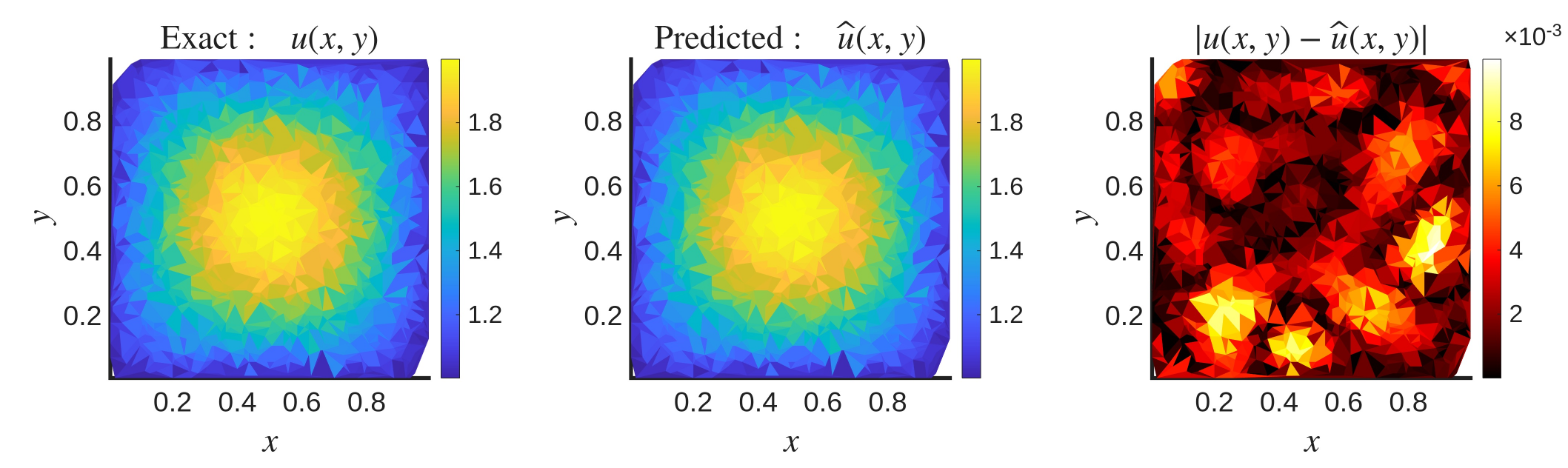}
    \includegraphics[width=\linewidth]{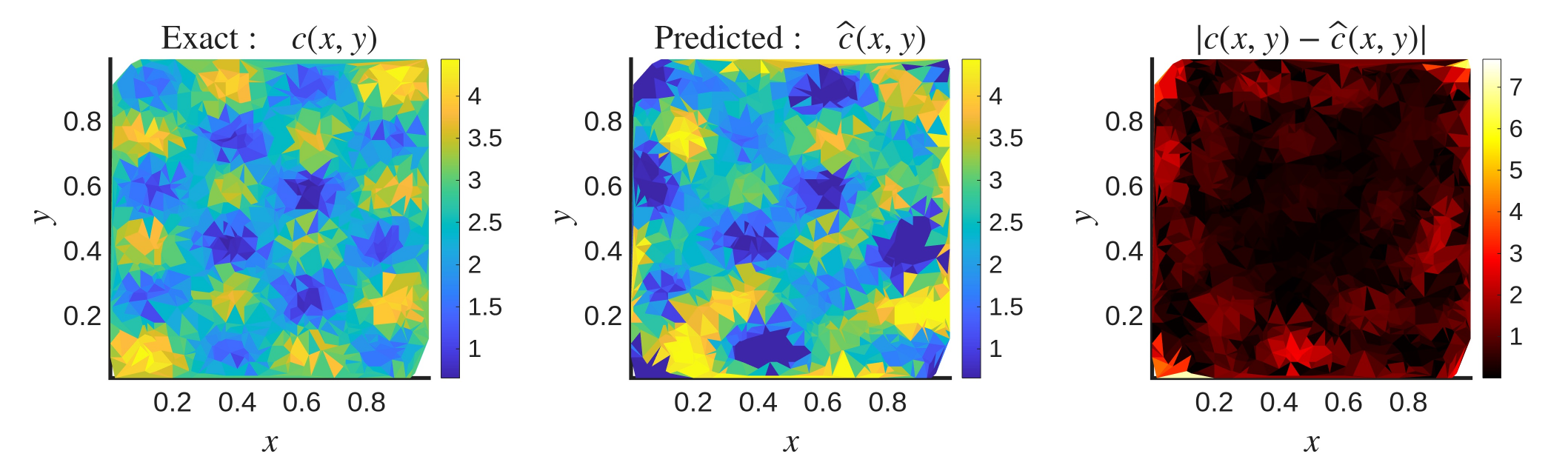}
    \caption{without Phase~1}
\end{subfigure}
%\hfill
\\
\begin{subfigure}{0.6\textwidth}
    \centering
    \includegraphics[width=\linewidth]{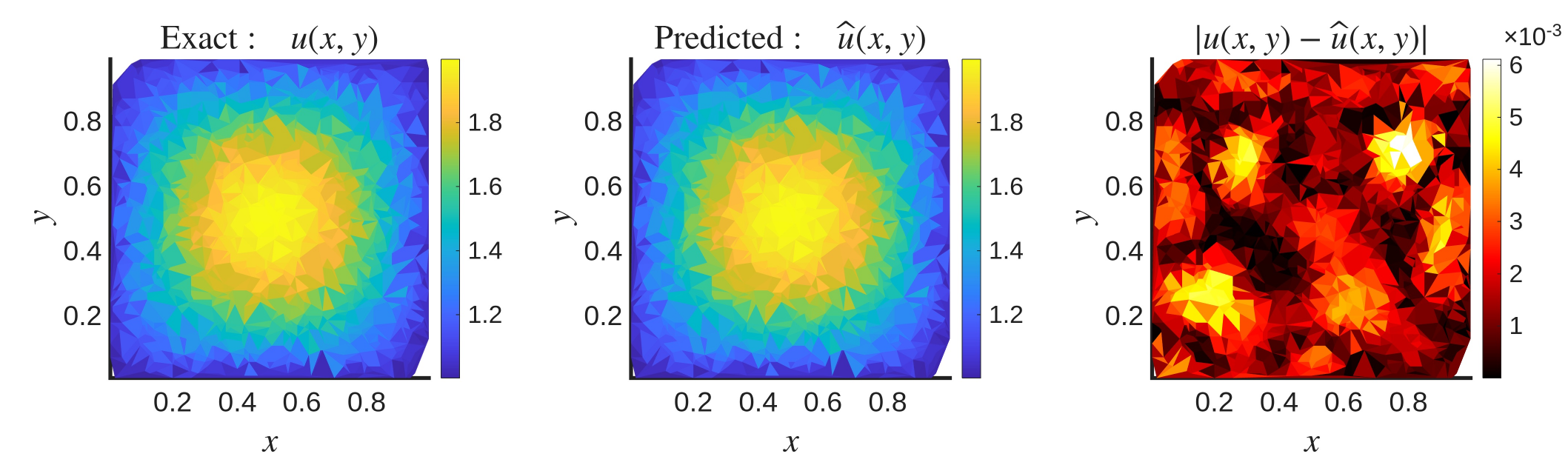}
    \includegraphics[width=\linewidth]{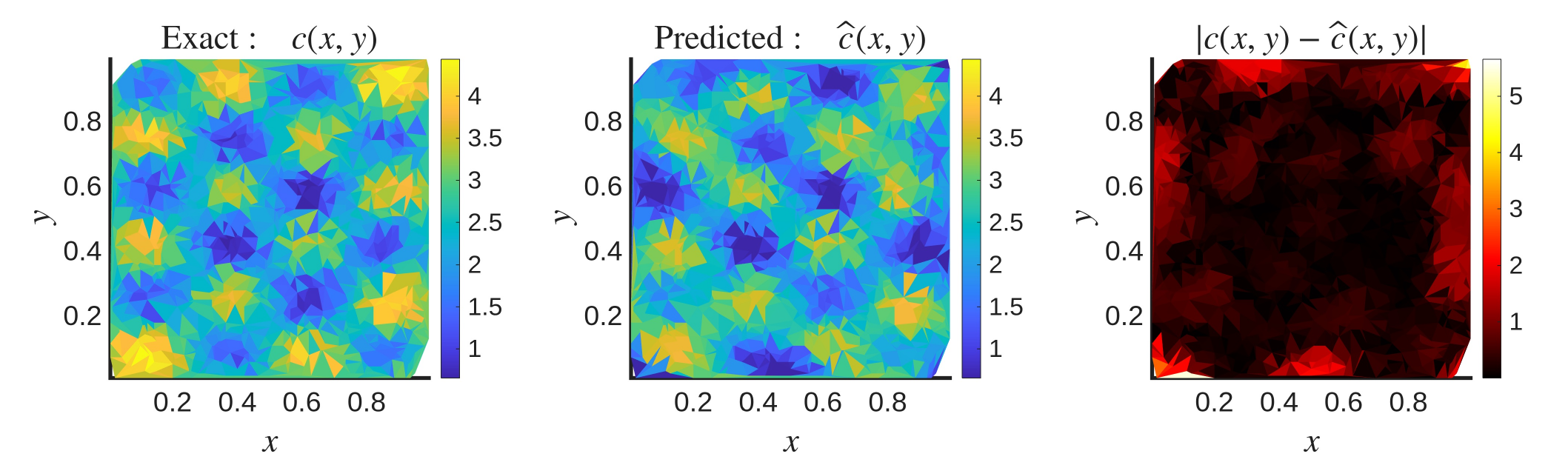}
    \caption{with Phase~1}
\end{subfigure}
\caption{\small Reconstructed solutions at the best epoch of \texttt{PINN2Inv} for Test Case~3.}
\label{fig.test3_sol}
\end{figure}

\begin{figure}[H]
\centering
\begin{subfigure}{0.8\textwidth}
    \centering
    \includegraphics[width=\linewidth]{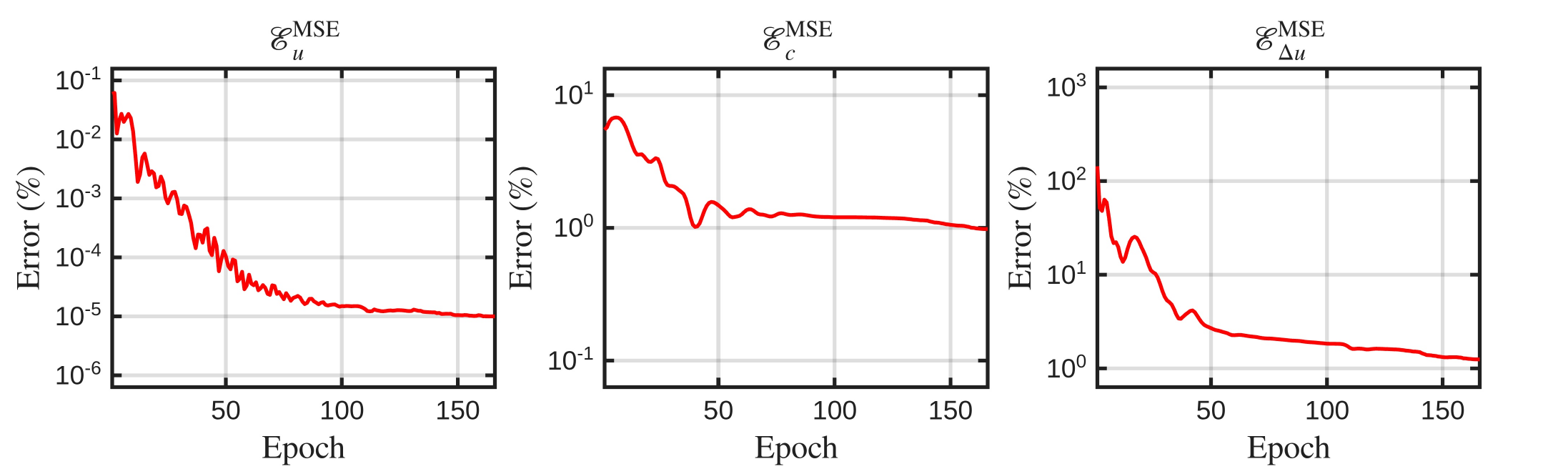}
    \caption{without Phase~1}
\end{subfigure}
\\
\begin{subfigure}{0.8\textwidth}
    \centering
    \includegraphics[width=\linewidth]{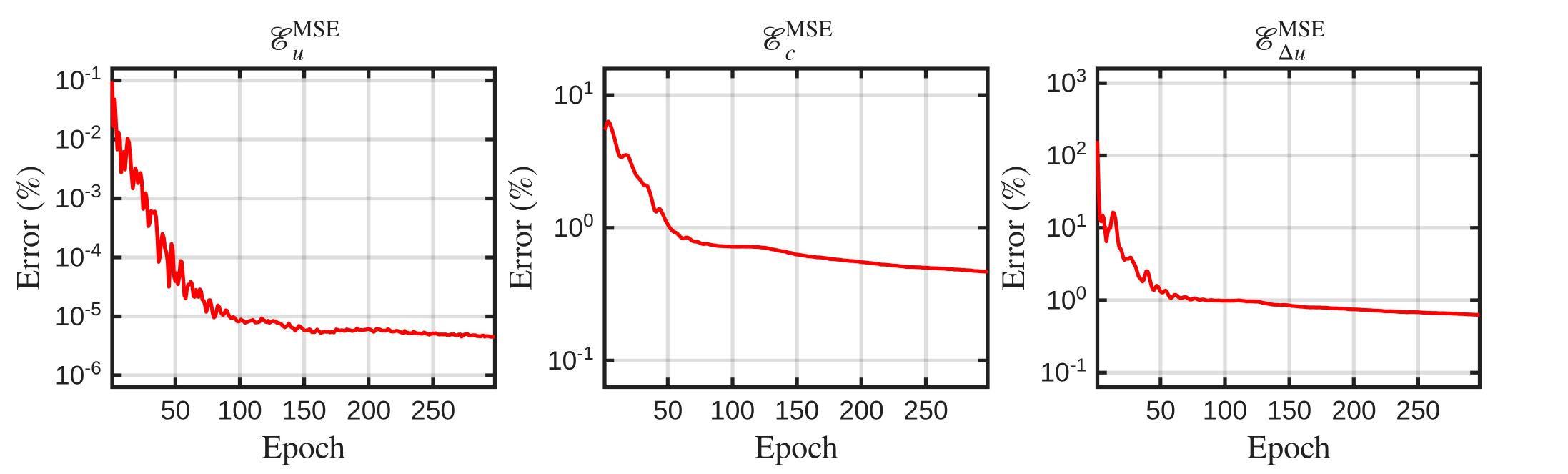}
    \caption{with Phase~1}
\end{subfigure}
\caption{\small Mean square errors during training process by \texttt{PINN2Inv} for Test Case~3.}
\label{fig.test3_err}
\end{figure}

\begin{figure}[H]
\centering
\begin{subfigure}{0.8\textwidth}
    \centering
    \includegraphics[width=\linewidth]{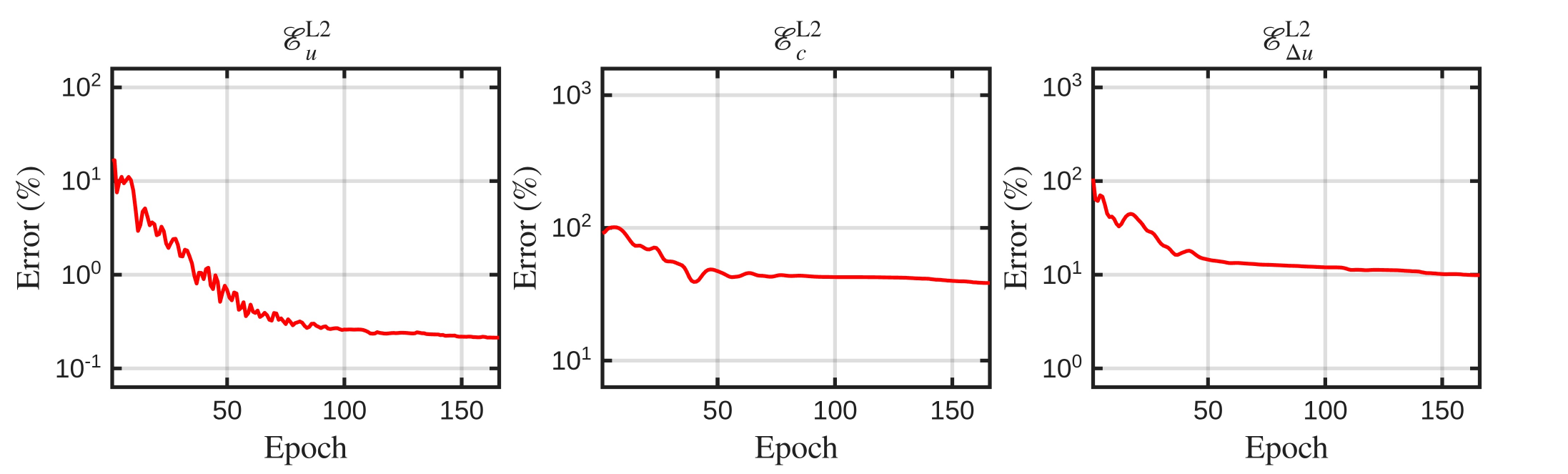}
    \caption{without Phase~1}
\end{subfigure}
\\
\begin{subfigure}{0.8\textwidth}
    \centering
    \includegraphics[width=\linewidth]{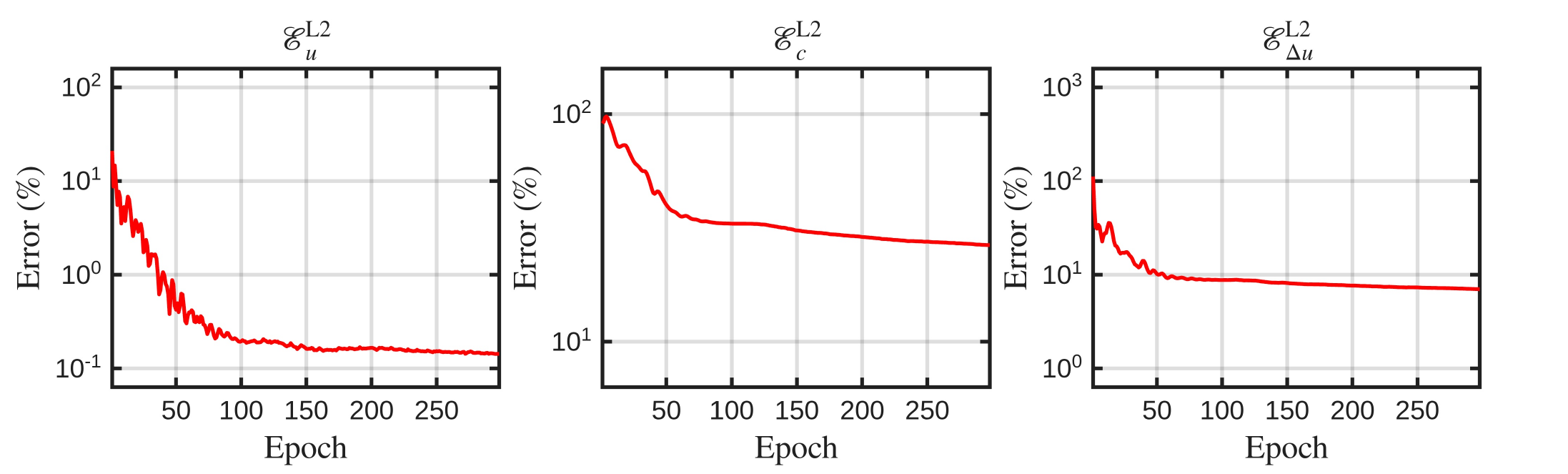}
    \caption{with Phase~1}
\end{subfigure}
\caption{\small L2 errors during training process by \texttt{PINN2Inv} for Test Case~3.}
\label{fig.test3_L2err}
\end{figure}

\begin{figure}[H]
\centering

\begin{subfigure}{0.48\textwidth}
    \centering
    \includegraphics[width=\linewidth]{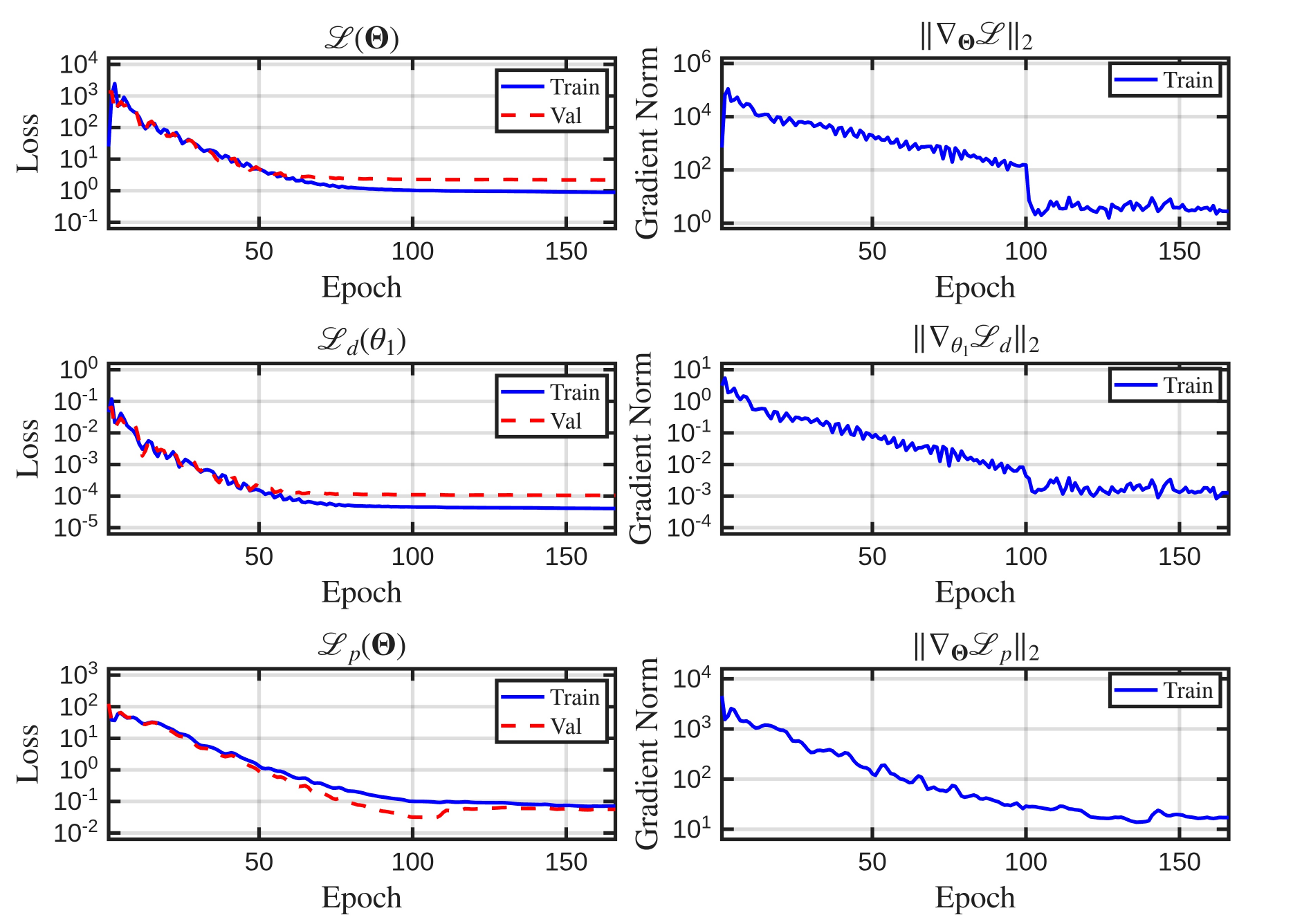}
    \caption{without Phase~1}
\end{subfigure}
\hfill
\begin{subfigure}{0.48\textwidth}
    \centering
    \includegraphics[width=\linewidth]{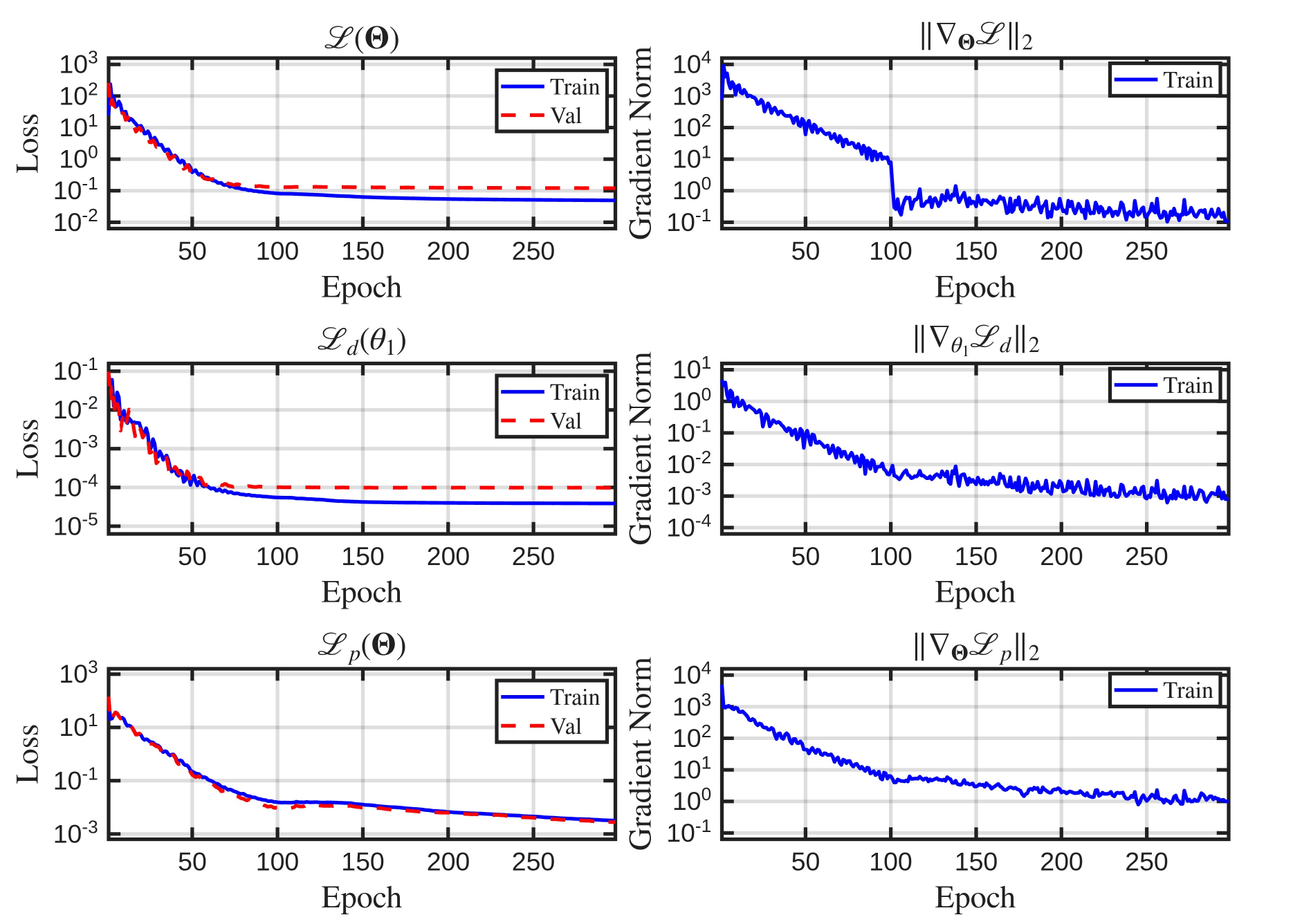}
    \caption{with Phase~1}
\end{subfigure}
\caption{\small The evolution of losses and gradients norms by \texttt{PINN2Inv} for Test Case~3.}
\label{fig.test3_lg}
\end{figure}

The numerical results reported in Figures~\ref{fig.test3_sol}, \ref{fig.test3_err}, \ref{fig.test3_L2err} and \ref{fig.test3_lg} and Table~\ref{tab.test3_main} confirm the main findings from Test Cases~1 and~2 in the two-dimensional setting. Focusing on the retrieved fields in the heat maps of Figure~\ref{fig.test3_sol}, the state solution $u(x,y)$ is recovered very accurately and the coefficient $c(x,y)$ is well captured overall, with the main reconstruction errors concentrated near the boundaries, a behavior also observed in Test Case~1.

\section{Conclusion}%<================|||=====================
\label{s.conclusion}

In this paper, we introduced \texttt{PINN2Inv}, a two-phase PINN framework for simultaneously recovering the state field and an unknown spatially varying reaction-rate function in elliptic Schr\"{o}dinger inverse problems from noisy data. The method combines data-driven pre-training (Phase~1) with physics-informed joint fine-tuning (Phase~2), bridged by a one-shot trace-balanced transition phase to mitigate gradient imbalance.

Theoretically, we established sufficient spectral conditions on the block residual Jacobian and NTK ensuring the local $\mu\text{-}\mathrm{PL}^*$ condition and local convergence of gradient-based methods in the over-parameterized regime. Numerical experiments on 1D and 2D benchmarks confirmed these insights: \texttt{PINN2Inv} using the Phase~1 pre-training consistently improved state and coefficient reconstruction accuracy, often in fewer Phase~2 epochs and even when the exact state vanished at points inside the domain or on the boundary. 

\begin{table}[H]
\centering
\caption{\small Testing losses, mean squared errors, and epochs for Test Case~1 across all $(\omega_{01}, \omega_{02})$ pairs.}
\renewcommand{\arraystretch}{1.15}
\footnotesize
\setlength{\tabcolsep}{5.5pt}
\begin{tabular}{cc|c|ccccc}
\hline
 & & \multicolumn{1}{c|}{\textbf{Phase~1}} & \multicolumn{5}{c}{\textbf{Phase~2}} \\
\cline{3-8}
$\omega_{01}$ & $\omega_{02}$ & $\mathcal{L}_d$ & $\mathcal{L}$ & $\mathcal{E}_u^{\text{MSE}}$ & $\mathcal{E}_c^{\text{MSE}}$ & $\mathcal{E}_{u_{xx}}^{\text{MSE}}$ & Epochs \\
\hline
1  & 1  & $9.59\times 10^{-5}$ & $1.494$  & $1.13\times 10^{-4}$ & $1.10\times 10^{1}$  & $4.34$  & 210 \\
1  & 2  & $9.59\times 10^{-5}$ & $0.541$  & $1.65\times 10^{-5}$ & $4.46$               & $3.25$  & 214 \\
1  & 4  & $9.59\times 10^{-5}$ & $0.560$  & $2.45\times 10^{-5}$ & $1.73\times 10^{1}$  & $5.48$  & 185 \\
1  & 5  & $9.59\times 10^{-5}$ & $0.518$  & $2.79\times 10^{-5}$ & $2.16\times 10^{1}$  & $6.18$  & 180 \\
1  & 15 & $9.59\times 10^{-5}$ & $0.379$  & $1.55\times 10^{-5}$ & $1.72\times 10^{1}$  & $5.16$  & 184 \\
\hline
2  & 1  & $1.11\times 10^{-5}$ & $0.430$  & $8.05\times 10^{-6}$ & $1.37$               & $0.501$ & 222 \\
2  & 2  & $1.11\times 10^{-5}$ & $0.284$  & $1.79\times 10^{-6}$ & $0.637$              & $0.275$ & 218 \\
2  & 4  & $1.11\times 10^{-5}$ & $0.135$  & $9.14\times 10^{-7}$ & $0.241$              & $0.175$ & 218 \\
2  & 5  & $1.11\times 10^{-5}$ & $0.199$  & $1.45\times 10^{-6}$ & $0.780$              & $0.453$ & 182 \\
2  & 15 & $1.11\times 10^{-5}$ & $0.129$  & $4.36\times 10^{-6}$ & $2.80$               & $1.42$  & 169 \\
\hline
4  & 1  & $3.66\times 10^{-6}$ & $0.576$  & $2.34\times 10^{-6}$ & $1.38$               & $0.411$ & 163 \\
4  & 2  & $3.66\times 10^{-6}$ & $0.617$  & $1.16\times 10^{-6}$ & $0.625$              & $0.450$ & 125 \\
4  & 4  & $3.66\times 10^{-6}$ & $0.160$  & $7.21\times 10^{-7}$ & $0.150$              & $0.147$ & 177 \\
4  & 5  & $3.66\times 10^{-6}$ & $0.341$  & $6.55\times 10^{-7}$ & $0.123$              & $0.324$ & 138 \\
4  & 15 & $3.66\times 10^{-6}$ & $0.287$  & $1.33\times 10^{-6}$ & $0.967$              & $0.860$ & 135 \\
\hline
5  & 1  & $4.40\times 10^{-6}$ & $0.709$  & $1.90\times 10^{-6}$ & $1.37$               & $0.514$ & 126 \\
5  & 2  & $4.40\times 10^{-6}$ & $0.469$  & $8.89\times 10^{-7}$ & $0.480$              & $0.277$ & 140 \\
\textbf{5}  & \textbf{4}  & $\mathbf{4.40\times 10^{-6}}$ & $\mathbf{0.218}$  & $\mathbf{7.57\times 10^{-7}}$ & $\mathbf{6.91\times 10^{-2}}$ & $\mathbf{0.199}$ & \textbf{156} \\
\textbf{5}  & \textbf{5}  & $\mathbf{4.40\times 10^{-6}}$ & $\mathbf{0.234}$  & $\mathbf{7.75\times 10^{-7}}$ & $\mathbf{7.80\times 10^{-2}}$ & $\mathbf{0.219}$ & \textbf{139} \\
5  & 15 & $4.40\times 10^{-6}$ & $0.361$  & $1.13\times 10^{-6}$ & $0.841$              & $0.921$ & 102 \\
\hline
15 & 1  & $9.48\times 10^{-6}$ & $12.97$  & $1.62\times 10^{-6}$ & $1.43$               & $5.49$  & 100 \\
15 & 2  & $9.48\times 10^{-6}$ & $13.26$  & $1.79\times 10^{-6}$ & $0.774$              & $5.39$  & 100 \\
15 & 4  & $9.48\times 10^{-6}$ & $12.17$  & $1.72\times 10^{-6}$ & $7.37\times 10^{-2}$ & $5.42$  & 100 \\
15 & 5  & $9.48\times 10^{-6}$ & $12.57$  & $1.92\times 10^{-6}$ & $0.262$              & $5.39$  & 100 \\
15 & 15 & $9.48\times 10^{-6}$ & $13.17$  & $2.01\times 10^{-6}$ & $0.837$              & $6.41$  & 100 \\
\hline
\end{tabular}
\label{tab:omega_mse_grid}
\end{table}

\begin{table}[H]
\centering
\caption{\small NTK traces and loss weights at the transition phase for Test Case~1 across all $(\omega_{01}, \omega_{02})$ pairs.}
\renewcommand{\arraystretch}{1.15}
\footnotesize
\setlength{\tabcolsep}{7pt}
\begin{tabular}{cc|cccc}
\hline
$\omega_{01}$ & $\omega_{02}$ & $\mathrm{TR}_{\mathrm{pde}}$ & $\mathrm{TR}_{\mathrm{data}}$ & $\gamma_p$ & $\gamma_d$ \\
\hline
1  & 1  & $8.88\times 10^{9}$  & $1.52\times 10^{5}$ & $1.00017$ & $5.84\times 10^{3}$ \\
1  & 2  & $8.87\times 10^{9}$  & $1.52\times 10^{5}$ & $1.00017$ & $5.83\times 10^{3}$ \\
1  & 4  & $8.84\times 10^{9}$  & $1.52\times 10^{5}$ & $1.00017$ & $5.82\times 10^{3}$ \\
1  & 5  & $8.83\times 10^{9}$  & $1.52\times 10^{5}$ & $1.00017$ & $5.80\times 10^{3}$ \\
1  & 15 & $8.82\times 10^{9}$  & $1.52\times 10^{5}$ & $1.00017$ & $5.80\times 10^{3}$ \\
\hline
2  & 1  & $1.94\times 10^{10}$ & $2.15\times 10^{5}$ & $1.00011$ & $9.06\times 10^{3}$ \\
2  & 2  & $1.94\times 10^{10}$ & $2.15\times 10^{5}$ & $1.00011$ & $9.05\times 10^{3}$ \\
2  & 4  & $1.94\times 10^{10}$ & $2.15\times 10^{5}$ & $1.00011$ & $9.02\times 10^{3}$ \\
2  & 5  & $1.93\times 10^{10}$ & $2.15\times 10^{5}$ & $1.00011$ & $9.01\times 10^{3}$ \\
2  & 15 & $1.93\times 10^{10}$ & $2.15\times 10^{5}$ & $1.00011$ & $9.01\times 10^{3}$ \\
\hline
4  & 1  & $7.46\times 10^{10}$ & $1.96\times 10^{5}$ & $1.00003$ & $3.82\times 10^{4}$ \\
4  & 2  & $7.45\times 10^{10}$ & $1.96\times 10^{5}$ & $1.00003$ & $3.81\times 10^{4}$ \\
4  & 4  & $7.45\times 10^{10}$ & $1.96\times 10^{5}$ & $1.00003$ & $3.81\times 10^{4}$ \\
4  & 5  & $7.44\times 10^{10}$ & $1.96\times 10^{5}$ & $1.00003$ & $3.80\times 10^{4}$ \\
4  & 15 & $7.44\times 10^{10}$ & $1.96\times 10^{5}$ & $1.00003$ & $3.80\times 10^{4}$ \\
\hline
5  & 1  & $1.26\times 10^{11}$ & $2.24\times 10^{5}$ & $1.00002$ & $5.64\times 10^{4}$ \\
5  & 2  & $1.26\times 10^{11}$ & $2.24\times 10^{5}$ & $1.00002$ & $5.63\times 10^{4}$ \\
\textbf{5}  & \textbf{4}  & $\mathbf{1.26\times 10^{11}}$ & $\mathbf{2.24\times 10^{5}}$ & $\mathbf{1.00002}$ & $\mathbf{5.63\times 10^{4}}$ \\
\textbf{5}  & \textbf{5}  & $\mathbf{1.26\times 10^{11}}$ & $\mathbf{2.24\times 10^{5}}$ & $\mathbf{1.00002}$ & $\mathbf{5.62\times 10^{4}}$ \\
5  & 15 & $1.26\times 10^{11}$ & $2.24\times 10^{5}$ & $1.00002$ & $5.62\times 10^{4}$ \\
\hline
15 & 1  & $2.12\times 10^{13}$ & $5.49\times 10^{5}$ & $1.00000$ & $3.87\times 10^{6}$ \\
15 & 2  & $2.12\times 10^{13}$ & $5.49\times 10^{5}$ & $1.00000$ & $3.87\times 10^{6}$ \\
15 & 4  & $2.12\times 10^{13}$ & $5.49\times 10^{5}$ & $1.00000$ & $3.87\times 10^{6}$ \\
15 & 5  & $2.12\times 10^{13}$ & $5.49\times 10^{5}$ & $1.00000$ & $3.87\times 10^{6}$ \\
15 & 15 & $2.12\times 10^{13}$ & $5.49\times 10^{5}$ & $1.00000$ & $3.87\times 10^{6}$ \\
\hline
\end{tabular}
\label{tab:omega_ntk_grid}
\end{table}

%%%%%%%%%%%%%%%%%%%%%%%%%%%%%%%%%%%%%%%%%%%%%%%%%%%%%%%%%
%%%%%%%%%%%%%%%%%%%%%%%%%%%%%%%%%%%%%%%%%%%%%%%%%%%%%%%%%%
%%%%%%%%%%%%%%%%%%%%%%%%%%%%%%%%%%%%%%%%%%%%%%%%%%%%%%%%%
%%%%%%%%%%%%%%%%%%%%%%%%%%%%%%%%%%
%%%%%%%%%%%%%%%%%%%%%%%%%%%%%%%%%%
%%%%%%%%%%%%%%%%%%%%%%%%%%%%%%%%%%
%%%%%%%%%%%%%%%%%%%%%%%%%%%%%%%%%%
%%%%%%%%%%%%%%%%%%%%%%%%%%%%%%%%%%
%%%%%%%%%%%%%%%%%%%%%%%%%%%%%%%%%%
%%%%%%%%%%%%%%%%%%%%%%%%%%%%%%%%%%
%%%%%%%%%%%%%%%%%%%%%%%%%%%%%%%%
%%%%%%%%%%%%%%%%%%%%%%%%%%%%%%%%
\begin{table}[H]
\centering
\caption{\small Comparison of results at best epoch for Test Case~1}
\renewcommand{\arraystretch}{1.35}
\footnotesize{\begin{tabular}{llcc}
\hline
& \textbf{Metric / Quantity} & \textbf{without Phase~1} & \textbf{with Phase~1} \\
\hline
\multirow{2}{*}{\textbf{Phase~1}} 
& Best Epoch & -- & 720 \\
& $\mathcal{E}_u^{\text{MSE}}$ & -- & 4.0851e-06 \\
\hline
\multirow{4}{*}{\shortstack[l]{\textbf{Transition Phase}}} 
& $\mathrm{TR}_{\mathrm{pde}}$ & 2.06222e+09 & 1.29044e+11 \\
& $\mathrm{TR}_{\mathrm{data}}$ & 155053 & 215691 \\
& $\gamma_{p}$ & 1.00075 & 1.00002 \\
& $\gamma_{d}$ & 1331.01 & 59828.9 \\
\hline
\multirow{9}{*}{\textbf{Phase~2}}   

& Stopping Condition & $\|\mathbf{\Te}_{k+1}-\mathbf{\Te}_k\|_2\leq\tau_2$ & $\|\mathbf{\Te}_{k+1}-\mathbf{\Te}_k\|_2\leq\tau_2$ \\
& Best Epoch & 171 & 139 \\
& $\mathcal{L}(\mathbf{\Te})$ & 1.010363e-01 & 2.217958e-01 \\ 
& $\mathcal{L}_{d}(\te_1)$ & 1.757444e-05 & 7.385379e-07 \\
& $\mathcal{L}_{p}(\mathbf{\Te})$ & 7.758629e-02 & 1.776070e-01 \\
& $\mathcal{E}_c^{\text{MSE}}$ & 7.038441e-01 & 7.829615e-02\\ 
& $\mathcal{E}_u^{\text{MSE}}$ & 1.757444e-05 & 7.385379e-07\\
& $\mathcal{E}_{u_{xx}}^{\text{MSE}}$ & 3.351759e-01 & 2.112124e-01 \\
& $\mathcal{E}_c^{\text{L2}}$ &  68.320343 $\%$ & 22.786730 $\%$\\ 
& $\mathcal{E}_u^{\text{L2}}$ & 0.586667 $\%$ & 0.120265 $\%$\\
& $\mathcal{E}_{u_{xx}}^{\text{L2}}$ & 0.513060 $\%$ & 0.407278 $\%$ \\
\hline
\end{tabular}
}
\label{tab.test1_main}
\end{table}
%%%%%%%%%%%%%%%%%%%%%%%%%%%%%%%%
\begin{table}[H]
\centering
\caption{\small Comparison of results at best epoch for Test Case~2}
\renewcommand{\arraystretch}{1.35}
\footnotesize{
\begin{tabular}{llcc}
\hline
& \textbf{Metric / Quantity} & \textbf{without Phase~1} & \textbf{with Phase~1} \\
\hline
\multirow{2}{*}{\textbf{Phase~1}} 
& Best Epoch & -- &  max\\
& $\mathcal{E}_u^{\text{MSE}}$ & -- & 3.0181e-05\\
\hline
\multirow{4}{*}{\shortstack[l]{\textbf{Transition Phase}}}  

& $\mathrm{TR}_{\mathrm{pde}}$ & 139605 &  6.14247e+06 \\  
& $\mathrm{TR}_{\mathrm{data}}$ & 139906 & 183322\\
& $\gamma_{p}$ & 11.0215 &  1.29845\\
& $\gamma_{d}$ & 1.09979 & 4.35064 \\
\hline
\multirow{9}{*}{\textbf{Phase~2}} 
& Stopping Condition & $\|\mathbf{\Te}_{k+1}-\mathbf{\Te}_k\|_2\leq\tau_2$ & $\|\mathbf{\Te}_{k+1}-\mathbf{\Te}_k\|_2\leq\tau_2$ \\
& Best Epoch & 260 &  143 \\
& $\mathcal{L}(\mathbf{\Te})$ &6.857950e-05 & 1.289657e-04\\ 
& $\mathcal{L}_{d}(\te_1)$ &   4.547256e-05 &  2.833456e-05\\
& $\mathcal{L}_{p}(\mathbf{\Te})$ &  1.684835e-06 & 4.383906e-06\\
& $\mathcal{E}_c^{\text{MSE}}$ & 5.662585e-03 &  1.287757e-03\\ 
& $\mathcal{E}_u^{\text{MSE}}$ & 4.547256e-05 &  2.833456e-05\\
& $\mathcal{E}_{u_{xx}}^{\text{MSE}}$ &  5.688042e+00 & 1.131381e+00\\
& $\mathcal{E}_c^{\text{L2}}$ &  12.784617 $\%$ &  6.096734 $\%$\\ 
& $\mathcal{E}_u^{\text{L2}}$ & 0.751520 $\%$ &  0.593231 $\%$\\
& $\mathcal{E}_{u_{xx}}^{\text{L2}}$ & 6.059206 $\%$ & 2.702332 $\%$\\
\hline
\end{tabular}
}
\label{tab.test2_main}
\end{table}
%%%%%%%%%%%%%%%%%%%%%%%%%%%%%%%%
\begin{table}[H]
\centering
\caption{\small Comparison of results at best epoch for Test Case~3}
\renewcommand{\arraystretch}{1.35}
\footnotesize{
\begin{tabular}{llcc}
\hline
& \textbf{Metric / Quantity} & \textbf{without Phase~1} & \textbf{with Phase~1} \\
\hline
\multirow{2}{*}{\textbf{Phase~1}} 
& Best Epoch & -- & max \\
& $\mathcal{E}_u^{\text{MSE}}$ & -- & 8.7586e-06\\
\hline
\multirow{4}{*}{\shortstack[l]{\textbf{Transition Phase}}} 
& $\mathrm{TR}_{\mathrm{pde}}$ & 3.40556e+10&  2.23656e+09 \\
& $\mathrm{TR}_{\mathrm{data}}$ & 167171 & 186953\\
& $\gamma_{p}$ & 1.00005 &  1.00084,\\
& $\gamma_{d}$ & 20372.7   & 1197.32 \\
\hline
\multirow{9}{*}{\textbf{Phase~2}} 
& Stopping Condition & $\|\mathbf{\Te}_{k+1}-\mathbf{\Te}_k\|_2\leq\tau_2$ & $\|\mathbf{\Te}_{k+1}-\mathbf{\Te}_k\|_2\leq\tau_2$ \\
& Best Epoch & 155  &  295\\
& $\mathcal{L}(\mathbf{\Te})$ &  2.664470e-01 &8.371657e-03\\ 
& $\mathcal{L}_{d}(\te_1)$ &  1.028516e-05 &  4.488503e-06\\
& $\mathcal{L}_{p}(\mathbf{\Te})$ & 5.690734e-02 &2.994990e-03\\
& $\mathcal{E}_c^{\text{MSE}}$ & 1.037588e+00 &  4.692343e-01 \\ 
& $\mathcal{E}_u^{\text{MSE}}$ & 1.028516e-05 & 4.488503e-06\\
& $\mathcal{E}_{\Delta u}^{\text{MSE}}$ & 1.318581e+00 & 6.297475e-01 \\
& $\mathcal{E}_c^{\text{L2}}$ & 39.548431 $\%$ &  26.595715 $\%$ \\ 
& $\mathcal{E}_u^{\text{L2}}$ & 0.215936 $\%$ & 0.142650 $\%$ \\
& $\mathcal{E}_{\Delta u}^{\text{L2}}$ &  10.162130 $\%$ & 7.022868 $\%$  \\

\hline
\end{tabular}
}
\label{tab.test3_main}
\end{table}
%%%%%%%%%%%%%%%%%%%%%%%%%%%%%%%%%%
%%%%%%%%%%%%%%%%%%%%%%%%%%%%%%%%
%%%%%%%%%%%%%%%%%%%%%%%%%%%%%%%%
%%%%%%%%%%%%%%%%%%%%%%%%%%%%%%%%

\addcontentsline{toc}{section}{Appendix}%<================|||=====================
\appendix
\section*{Appendix}
\section{On the computation of Hessian spectral density}\label{app1}

Let $H_{\mathcal L} = \nabla_{\mathbf{\Te}}^2 \mathcal{L}(\mathbf{\Te}) \in \mathbb{R}^{n \times n}$ be the exact Hessian, and let $H_k = \tilde H_k \tilde H_k^{\top}$ be the inverse Hessian approximation generated by L-BFGS \cite{nocedal1999numerical} at iteration $k$, constructed from stored memory pairs $s_i = \mathbf{\Te}_{i+1} - \mathbf{\Te}_i$ and $y_i = \nabla \mathcal{L}(\mathbf{\Te}_{i+1}) - \nabla \mathcal{L}(\mathbf{\Te}_i)$. To unify the analysis before and after preconditioning, we define the target symmetric operator $A \in \mathbb{R}^{n \times n}$, where $A = H_{\mathcal L}$ for the unpreconditioned case, and $A = \tilde{H}_k^{\top} H_{\mathcal{L}} \tilde{H}_k$ for the preconditioned case, noting that the non-zero eigenvalues of $\tilde{H}_k^{\top} H_{\mathcal{L}} \tilde{H}_k$ are identical to those of the preconditioned Hessian $H_k H_{\mathcal{L}} = \tilde{H}_k \tilde{H}_k^{\top} H_{\mathcal{L}}$. 

A continuous spectral density is constructed, with the Gaussian kernel $f(\lambda; t, \sigma) = \frac{1}{\sqrt{2\pi}\sigma} \exp\left( -\frac{(t - \lambda)^2}{2\sigma^2} \right)$, as:
\begin{equation}
    \phi_\sigma(t) = \frac{1}{n} \sum_{i=1}^{n} f(\lambda_i; t, \sigma) = \frac{1}{n} \text{Tr}\left( f(A; t, \sigma) \right),
    \label{eq:esd_trace}
\end{equation}
where $\lambda_i$ are the exact eigenvalues of $A$. Direct eigendecomposition of high-dimensional operators is computationally intractable. To bypass this, SLQ employs an outer loop sampling $N_v$ Rademacher random vectors for Monte Carlo trace estimation, and an inner Lanczos loop:
\begin{enumerate}
    \item \textit{Monte Carlo Trace Estimation:} Using Hutchinson's trace estimator, the matrix trace in \eqref{eq:esd_trace} is approximated by the expectation over normalized Rademacher random vectors $v \in \mathbb{R}^n$:
    \begin{equation}
        \phi_\sigma(t) = \frac{1}{n} \mathbb{E}_v \left[ v^{\top} f(A; t, \sigma) v \right] \approx \frac{1}{N_v n} \sum_{q=1}^{N_v} v_q^{\top} f(A; t, \sigma) v_q.
        \label{eq:hutchinson_trace}
    \end{equation}
    
    \item \textit{Lanczos Krylov Projection:} For each random vector $v_q$, an $m$-step Lanczos algorithm ($m \ll n$) projects the high-dimensional operator onto an $m$-dimensional Krylov subspace, generating a compact tridiagonal matrix $T_q \in \mathbb{R}^{m \times m}$. The Lanczos loop relies strictly on matrix-vector products, avoiding explicit matrix construction:
\begin{itemize}
    \item \textit{Unpreconditioned Case:} The Hessian-vector product (HVP) $w = H_{\mathcal{L}} v$ is computed efficiently via automatic differentiation (AD) on the directional gradient $v^{\top} \nabla \mathcal{L}(\mathbf{\Te})$, where $v$ is a normalized Rademacher vector.
    \item \textit{Preconditioned Case:} The matrix-vector product $w = (\tilde{H}_k^{\top} H_{\mathcal{L}} \tilde{H}_k)v$ is executed through a three-step sequence: applying forward factor $\tilde{H}_k v$ using stored L-BFGS memory vectors, performing an AD-based HVP with $H_{\mathcal{L}}$, and applying the adjoint transformation $\tilde{H}_k^{\top}$.
\end{itemize} 
\end{enumerate}
Eigendecomposition of the small matrix $T_q$ yields $m$ Ritz eigenvalues $\lambda_{q,i}$ and Gauss-quadrature weights $w_{q,i} = (e_1^{\top} y_{q,i})^2$, where $y_{q,i}$ is the $i$-th eigenvector of $T_q$ and $e_1 = [1, 0, \dots, 0]^{\top}$. Combining the Monte Carlo expectation in \eqref{eq:hutchinson_trace} with the Gauss-Lanczos quadrature, the final continuous spectral density $\mu(\lambda)$ is constructed as:
\begin{equation}
  \mu(\lambda) = \frac{1}{N_v} \sum_{q=1}^{N_v} \sum_{i=1}^{m} w_{k,i} \, \frac{1}{\sqrt{2\pi}\sigma} \exp\left( -\frac{(\lambda - \lambda_{q,i})^2}{2\sigma^2} \right),
  \label{eq:final_kde_slq}
\end{equation}
For more details, see \cite{9378171,rathore2024challenges} and references therein. 

\section{Derivatives and Scaling Laws in SIRENs}\label{app.deriv}

Consider an $L$-layer Sinusoidal Representation Network (SIREN) comprising $L-1$ hidden periodic layers and a linear output layer. 
For the one-dimensional spatial setting ($d=1$), let $x \in \mathbb{R}$ denote any spatial coordinate. 
The pre-activation vector $z^{(\ell)}$, post-activation vector $h^{(\ell)}$, and final network output are defined recursively as:
\begin{align}
    z^{(0)} &=   W^{(1)} x + b^{(1)}\in \mathbb{R}^{m_1}, \quad &h^{(1)} &= \sin\left(\omega_{0}z^{(0)}\right) \in \mathbb{R}^{m_1},\label{e.s1}\\
    z^{(\ell)} &=   W^{(\ell)} h^{(\ell)} + b^{(\ell)}\in \mathbb{R}^{m_\ell}, \quad &h^{(\ell)} &= \sin\left(\omega_{0}z^{(\ell-1)}\right)\in \mathbb{R}^{m_\ell}, \quad \text{for } \ell = 1, \dots, L-1, \label{e.s2}\\
    \hat{u}(x)  &= W^{(L)} h^{(L-1)} + b^{(L)} \in \mathbb{R}, \label{e.s3}
\end{align}
where $W^{(\ell)}$ and $b^{(\ell)}$ denote the weight matrices and bias vectors, respectively, and $\omega_{0}$ is the primary frequency scaling hyperparameter. Under the standard SIREN initialization scheme \cite{sitzmann2020implicit} (see Subsection~\ref{sec.ImCo}), we have for $\ell=2,\dots,L$:
\begin{equation}
    \left\| W^{(1)} \right\|_F = \mathcal{O}(1),
    \quad
    \left\| W^{(\ell)} \right\|_F
    = \mathcal{O}\left(\frac{1}{\omega_0}\right),
    \quad \text{and} \qquad
    \left\| b^{(1)} \right\|_2
    = \mathcal{O}(1),
    \quad
    \left\| b^{(\ell)} \right\|_2
    = \mathcal{O}\left(\frac{1}{\omega_0}\right).
\label{eq:0}
\end{equation}

\subsection{Second-Order Spatial Derivative Norm}\label{app.deriv1}

When propagating through a hidden layer, using \eqref{e.s1}--\eqref{e.s3} and $\tilde{W}^{(\ell)} :=\omega_{0} W^{(\ell)}$ for $2 \leq \ell \leq L-1$, the {pre-activation} and {activation derivatives} are respectively computed as:
$$\frac{\partial z^{(\ell)}}{\partial h^{(\ell-1)}} = \frac{1}{\omega_{0}} \tilde{W}^{(\ell)}, \quad \text{and} \qquad \frac{\partial h^{(\ell)}}{\partial z^{(\ell)}} = \omega_{0} \cdot \operatorname{diag}\left(\cos\left(\omega_{0} z^{(\ell)}\right)\right).$$
Combining these two components yields the {layer transition Jacobian} as:
\begin{equation}\label{eq:JacTrans}
    \frac{\partial h^{(\ell)}}{\partial h^{(\ell-1)}} = \frac{\partial h^{(\ell)}}{\partial z^{(\ell)}} \cdot \frac{\partial z^{(\ell)}}{\partial h^{(\ell-1)}} = \tilde{W}^{(\ell)} \operatorname{diag}\left(\cos\left(\omega_{0} z^{(\ell)}\right)\right), \qquad \text{with} \qquad     \left\| \frac{\partial h^{(\ell)}}{\partial h^{(\ell-1)}} \right\|_F = \mathcal{O}(1).
\end{equation}

Applying the chain rule to $\hat{u}(x)$ with respect to the input spatial coordinate $x$ yields:
\begin{equation*} 
    \frac{\partial \hat{u}(x)}{\partial x}  = \frac{\partial \hat{u}(x)(x)}{\partial h^{(L-1)}} \cdot \frac{\partial h^{(L-1)}}{\partial x} =  \frac{\partial \hat{u}(x)}{\partial h^{(L-1)}} \cdot  \prod_{k=L-1}^{1} \frac{\partial h^{(k)}}{\partial h^{(k-1)}} .
\end{equation*}
The second-order derivative of the network output is formulated as
\begin{equation*}
    \frac{\partial^2 \hat{u}(x)}{\partial x^2}
    =
    \underbrace{
    \frac{\partial \hat{u}(x)}{\partial h^{(L-1)}}
    }_{ W^{(L)}}
    \cdot
    \frac{\partial^2 h^{(L-1)}}{\partial x^2}
    =
    W^{(L)}
    \sum_{\ell=1}^{L-1}
    \left[
        \left(
            \prod_{k=L-1}^{\ell+1}
            \frac{\partial h^{(k)}}{\partial h^{(k-1)}}
        \right)
        \frac{\partial}{\partial x}
        \left(
            \frac{\partial h^{(\ell)}}{\partial h^{(\ell-1)}}
        \right)
        \left(
            \prod_{k=\ell-1}^{1}
            \frac{\partial h^{(k)}}{\partial h^{(k-1)}}
        \right)
    \right].
\end{equation*}
Using \eqref{eq:JacTrans}, since
$$ \frac{\partial}{\partial x}
    \left(
        \frac{\partial h^{(\ell)}}{\partial h^{(\ell-1)}}
    \right)
    =
    -\omega_{0}^2
    \operatorname{diag}
    \left(
        \sin\left(\omega_{0}z^{(\ell)}\right)
        \odot
        \frac{\partial z^{(\ell)}}{\partial x}
    \right)
    W^{(\ell)}.$$
and 
$$ \prod_{k=\ell-1}^{1}
    \frac{\partial h^{(k)}}{\partial h^{(k-1)}}
    =
    \frac{\partial h^{(\ell-1)}}{\partial x}, \quad \qquad \frac{\partial z^{(\ell)}}{\partial x}
    = \frac{\partial z^{(\ell)}}{\partial h^{(\ell-1)}} \cdot \frac{\partial h^{(\ell-1)}}{\partial x} =
    W^{(\ell)}
    \frac{\partial h^{(\ell-1)}}{\partial x},$$
we obtain
\begin{equation*}
    \frac{\partial^2 \hat{u}(x)}{\partial x^2}
    =
    W^{(L)}
    \sum_{\ell=1}^{L-1}
    \left[
            \prod_{k=L-1}^{\ell+1}
            \omega_{0}
            \operatorname{diag}
            \left(
                \cos\left(\omega_{0}z^{(k)}\right)
            \right)
            W^{(k)}
        \left(
            -\omega_{0}^2
            \operatorname{diag}
            \left(
                \sin\left(\omega_{0}z^{(\ell)}\right)
            \right)
        \right)
        \left(
    \frac{\partial z^{(\ell)}}{\partial x}\odot \frac{\partial z^{(\ell)}}{\partial x}\right)
    \right],
\end{equation*}
where for any layer $k \in \{1, \dots, L-1\}$,
\begin{equation}\label{eq.zx}
    \frac{\partial z^{(k)}}{\partial x}
    =
    W^{(k)}
    \prod_{i=k-1}^{1}
    \left(
        \omega_{0}
        \operatorname{diag}\left(\cos\left(\omega_{0}z^{(i)}\right)\right)
        W^{(i)}
    \right),
    \qquad \text{with} \qquad
    \left\| \frac{\partial z^{(k)}}{\partial x} \right\|_2 = \mathcal{O}(1).
\end{equation}
Therefore, we end up with
\begin{equation}\label{e.uxxAbs}
\left| \frac{\partial^2 \hat{u}(x)}{\partial x^2} \right| = \mathcal{O}\left( \omega_{0} \right).
\end{equation}

\subsection{Second-Derivative Parametric Gradient Norm}\label{app.deriv2}
Under the SIREN definition for hidden layers ($\ell = 1, \dots, L-1$) in the one-dimensional ($d=1$) solution model $\hat{u}(x; \te_1)$, we compute the squared norms for the gradients of $\hat{u}$ and $\hat{u}_{xx}$ with respect to the network parameters.

Let $\te_1 = \operatorname{vec}\left( \{W^{(\ell)}, b^{(\ell)}\}_{\ell=1}^L \right) \in \mathbb{R}^{n_1}$ denote the vector of all trainable parameters for the solution model $\hat{u}(., \te_1)$, where $\te_1$ is initialized using the frequency parameter $\omega_{01}$. Let $\{x^j\}_{j=1}^N$ denote the set of $N$ collocation/training points and 
\begin{equation}\label{e.hatu}
    \hat{u}(\te_1) = [\hat{u}(x^1; \te_1), \dots, \hat{u}(x^N; \te_1)]^{\top} \in \mathbb{R}^N,
\end{equation}
be the vector of network outputs evaluated at these $N$ points. The squared Frobenius norm of the Jacobian $\frac{\partial \hat{u}}{\partial \te_1} \in \mathbb{R}^{N \times n_1}$ is expressed as:
\begin{equation}
    \left\| \frac{\partial \hat{u}(\te_1)}{\partial \te_1} \right\|_F^2 = \sum_{j=1}^N \sum_{\ell=1}^{L} \left( \left\| \frac{\partial \hat{u}(x^j; \te_1)}{\partial W^{(\ell)}} \right\|_F^2 + \left\| \frac{\partial \hat{u}(x^j; \te_1)}{\partial b^{(\ell)}} \right\|_F^2 \right).
    \label{eq:param_norm_sum}
\end{equation}
For each $x^j$, $j = 1, \dots, N$,
\begin{align}
    \frac{\partial \hat{u}(x^j; \te_1)}{\partial W^{(\ell)}}
    &= \left[ \frac{\partial \hat{u}(x^j)}{\partial h^{(L-1)}}
    \cdot \left(
        \prod_{k=L-1}^{\ell+1}
        \frac{\partial h^{(k)}}{\partial h^{(k-1)}}
    \right)
    \cdot \frac{\partial h^{(\ell)}}{\partial z^{(\ell)}} \right]^{\top}
    \cdot \frac{\partial z^{(\ell)}}{\partial W^{(\ell)}},
    \label{eq:full_backprop_chain1}
    \\ 
    \frac{\partial \hat{u}(x^j; \te_1)}{\partial b^{(\ell)}}
    &= \frac{\partial \hat{u}(x^j)}{\partial h^{(L-1)}}
    \cdot \left(
        \prod_{k=L-1}^{\ell+1}
        \frac{\partial h^{(k)}}{\partial h^{(k-1)}}
    \right)
    \cdot \frac{\partial h^{(\ell)}}{\partial b^{(\ell)}}.
    \label{eq:full_backprop_chain2}
\end{align}
The involving derivatives in \eqref{eq:full_backprop_chain1} and \eqref{eq:full_backprop_chain2} are computed as
\begin{align}
    \frac{\partial \hat{u}(x^j)}{\partial h^{(L-1)}} &= W^{(L)} = \frac{1}{\omega_{01}} \tilde{W}^{(L)}, \quad \text{where} \quad \|\tilde{W}^{(L)}\|_F = \mathcal{O}(1),\label{e.d1}\\
    \frac{\partial h^{(\ell)}}{\partial z^{(\ell)}} &= \omega_{01} \cdot \operatorname{diag}\left(\cos\left(\omega_{01} z^{(\ell)}\right)\right), \qquad \frac{\partial z^{(\ell)}}{\partial W^{(\ell)}} = (h^{(\ell-1)})^{\top},\label{e.d2}\\
    \frac{\partial h^{(\ell)}}{\partial b^{(\ell)}} &= \frac{\partial h^{(\ell)}}{\partial z^{(\ell)}} \cdot \frac{\partial z^{(\ell)}}{\partial b^{(\ell)}} = \omega_{01} \cdot \operatorname{diag}\left(\cos\left(\omega_{01} z^{(\ell)}\right)\right).\label{e.d3}
\end{align}
Substituting these derivatives into \eqref{eq:full_backprop_chain1} and \eqref{eq:full_backprop_chain2} and  taking the Frobenius norm yields
\begin{align*}
    \left\| \frac{\partial \hat{u}(x^j; \te_1)}{\partial W^{(\ell)}} \right\|_F &\le \|\tilde{W}^{(L)}\|_F \cdot \left( \prod_{k=L-1}^{\ell+1} \left\| \frac{\partial h^{(k)}}{\partial h^{(k-1)}} \right\|_F \right) \cdot \|\bar{D}^{(\ell)}\|_2 \cdot \|(h^{(\ell-1)})^{\top}\|_F,\\
    \left\| \frac{\partial \hat{u}(x^j; \te_1)}{\partial b^{(\ell)}} \right\|_F &\le \|\tilde{W}^{(L)}\|_F \cdot \left( \prod_{k=L-1}^{\ell+1} \left\| \frac{\partial h^{(k)}}{\partial h^{(k-1)}} \right\|_F \right) \cdot \|\bar{D}^{(\ell)}\|_2,
\end{align*}
where  $\bar{D}^{(k)} = \operatorname{diag}\left(\cos\left(\omega_{01} z^{(k)}\right)\right)$. Since $\|\tilde{W}^{(L)}\|_F = \mathcal{O}(1)$, $\left\| {\partial h^{(k)}}/{\partial h^{(k-1)}} \right\|_F = \mathcal{O}(1)$ for all $k \in \{\ell, \dots, L-1\}$ (see \eqref{eq:JacTrans}), and $\|h^{(\ell-1)}\|_F^2 = \|h^{(\ell-1)}\|_2^2= \sum_{i=1}^{m_{\ell-1}} \sin^2(\omega_{01} z_i^{(\ell-1)}) \le m_{\ell-1}$ for $\ell \ge 2$,
\begin{equation}
    \left\| \frac{\partial \hat{u}(x^j; \te_1)}{\partial W^{(\ell)}} \right\|_F = \mathcal{O}(1) \quad \text{and} \quad \left\| \frac{\partial \hat{u}(x^j; \te_1)}{\partial b^{(\ell)}} \right\|_F = \mathcal{O}(1).
\end{equation}
Note that for $\ell = 1$, $h^{(0)} = x^j$, and $W^{(1)} \sim \mathcal{U}(-1, 1)$ are bounded independently of $\omega_{01}$, so the same $\mathcal{O}(1)$ bounds hold for the first layer as well, as well as for the output layer ($\ell = L$) since 
$$\frac{\partial \hat{u}(x^j; \te_1)}{\partial W^{(L)}} = (h^{(L-1)})^{\top}, \qquad \frac{\partial \hat{u}(x^j; \te_1)}{\partial b^{(L)}} = 1.$$
Substituting these $\mathcal{O}(1)$ bounds back into \eqref{eq:param_norm_sum} across the fixed number of points $N$ and layers $L$ yields
\begin{equation}\label{e.O1}
    \left\| \frac{\partial \hat{u}(\te_1)}{\partial \te_1} \right\|_F = \mathcal{O}(1).
\end{equation}
Furthermore, using $|\hat{u}(x^j; \te_1)| \le \|W^{(L)}\|_F \|h^{(L-1)}\|_2 + |b^{(L)}| = \mathcal{O}(\omega_{01}^{-1})$ via \eqref{eq:0} for each $j = 1, \dots, N$ and aggregating over the $N$ entries of $\hat{u}$ in \eqref{e.hatu} gives
\begin{equation}
    \|\hat{u}(\te_1)\|_2 = \mathcal{O}(\omega_{01}^{-1}).\label{eq:Sym1}
\end{equation}

By structural symmetry, where $\te_2$ is the vector of all trainable parameters for the coefficient model $\hat{c}(., \te_2)$ and initialized using the frequency parameter $\omega_{02}$, applying the backpropagation derivation to 
$$\hat{c}(\te_2) = [\hat{c}(x^1; \te_2), \dots, \hat{c}(x^N; \te_2)]^{\top} \in \mathbb{R}^N,$$ 
yields 
\begin{equation}
        \left\| \frac{\partial \hat{c}(\te_2)}{\partial \te_2} \right\|_F = \mathcal{O}(1), \qquad \text{and} \qquad \|\hat{c}(\te_2)\|_2 = \mathcal{O}(\omega_{02}^{-1}).\label{eq:ct2}
\end{equation}

Now, consider the vector of second-order spatial derivatives as 
$$\frac{\partial \hat{u}_{xx}(\te_1)}{\partial \te_1} = \left[\frac{\partial \hat{u}_{xx}(x^1; \te_1)}{\partial \te_1} , \cdots , \frac{\partial \hat{u}_{xx}(x^N; \te_1)}{\partial \te_1}) \right]^{\top} \in \mathbb{R}^N.$$ The squared Frobenius norm of the corresponding Jacobian is expressed as:
\begin{equation}
    \left\| \frac{\partial \hat{u}_{xx}(\te_1)}{\partial \te_1} \right\|_F^2 = \sum_{j=1}^{N} \sum_{\ell=1}^{L} \left( \left\| \frac{\partial \hat{u}_{xx}(x^j; \te_1)}{\partial W^{(\ell)}} \right\|_F^2 + \left\| \frac{\partial \hat{u}_{xx}(x^j; \te_1)}{\partial b^{(\ell)}} \right\|_F^2 \right).
    \label{eq:param_norm_sum_uxx}
\end{equation}
To establish the parametric gradient of $\hat u_{xx}(x^j; \te_1)$, we exploit the symmetry of mixed partial derivatives. For any hidden layer $\ell \in \{1, \dots, L-1\}$,
\begin{equation}
    \frac{\partial \hat u_{xx}(x^j; \te_1)}{\partial W^{(\ell)}} = \frac{\partial^2}{\partial x^2} \left( \frac{\partial \hat{u}(x^j; \te_1)}{\partial W^{(\ell)}} \right), \qquad 
    \frac{\partial \hat u_{xx}(x^j)}{\partial b^{(\ell)}} = \frac{\partial^2}{\partial x^2} \left( \frac{\partial \hat{u}(x^j; \te_1)}{\partial b^{(\ell)}} \right).
    \label{eq:spatial_param_commute}
\end{equation}

From \eqref{eq:full_backprop_chain1}, after applying \eqref{eq:JacTrans} and \eqref{e.d1}--\eqref{e.d3}, we group the terms into three components:
\begin{equation}\label{e.1g}
    \frac{\partial \hat{u}(x^j; \te_1)}{\partial W^{(\ell)}} = \left( \underbrace{\tilde{W}^{(L)} \prod_{k=L-1}^{\ell+1} \left( \tilde{W}^{(k)} \cdot \bar{D}^{(k)}(x^j) \right)}_{A_x} \cdot \underbrace{\bar{D}^{(\ell)}(x^j)}_{B_x} \right)^{\top} \cdot \underbrace{\left(h^{(\ell-1)}(x^j)\right)^{\top}}_{C_x}.
\end{equation}
To compute the first-order spatial derivative $\frac{\partial}{\partial x} \left( \frac{\partial \hat{u}(x^j; \te_1)}{\partial W^{(\ell)}} \right)$, we first differentiate the spatially dependent building blocks in \eqref{e.1g}. Using the chain rule,
\begin{align}
    \frac{\partial \bar{D}^{(k)}(x)}{\partial x} &\underset{x=x^j}{=} -\omega_{01} \cdot \bar{\bar{D}}^{(k)}(x^j) \cdot \operatorname{diag}\left( \frac{\partial z^{(k)}(x^j)}{\partial x} \right), \qquad \text{for } k = \ell, \ldots, L-1 \label{e.m1}\\
    \frac{\partial h^{(\ell-1)}(x)}{\partial x} &\underset{x=x^j}{=} \omega_{01} \cdot \bar{D}^{(\ell-1)}(x^j) \cdot \frac{\partial z^{(\ell-1)}(x^j)}{\partial x} \qquad \text{for } \ell \ge 2,\label{e.m2}
\end{align}
where $\bar{\bar{D}}^{(k)}(x^j) := \operatorname{diag}\left(\sin(\omega_{01} z^{(k)}(x^j))\right)$, and $\frac{\partial z^{(k)}(x^j)}{\partial x}$ with $\left\| \frac{\partial z^{(k)}(x^j)}{\partial x} \right\|_2 = \mathcal{O}(1)$ is as in \eqref{eq.zx}. Note that $\frac{\partial h^{(0)}(x^j)}{\partial x} = 1$. Since each spatial derivative of $\bar{D}^{(k)}$ and $h^{(\ell-1)}$ extracts exactly one factor of $\omega_{01}$ multiplied by bounded $\mathcal{O}(1)$ terms, applying the product rule to $\left(A_x B_x\right)^{\top} C_x$ allows 
\begin{align}
    \frac{\partial \hat u_{x}(x^j; \te_1)}{\partial W^{(\ell)}} = \omega_{01} \cdot \mathcal{R}_{W}^{(\ell)}(x^j), \qquad \text{where} \qquad \mathcal{R}_{W}^{(\ell)}(x^j) := \left(A_x^{0} B_x + A_x B_x^{0}\right)^{\top} C_x + \left(A_x B_x\right)^{\top} C_x^{0},
    \label{eq:gradux}
\end{align}
and
\begin{equation}
    A_x^{0} := \frac{1}{\omega_{01}} \frac{\partial A_x}{\partial x}, \qquad B_x^{0} := \frac{1}{\omega_{01}} \frac{\partial B_x}{\partial x}, \qquad C_x^{0} := \frac{1}{\omega_{01}} \frac{\partial C_x}{\partial x}.
\end{equation}
Because dividing by $\omega_{01}$ cancels the extracted frequency factor in each component, all normalized terms satisfy $\|A_x^0\|_F, \|B_x^0\|_F, \|C_x^0\|_F = \mathcal{O}(1)$, along with $\|A_x\|_F, \|B_x\|_F, \|C_x\|_F = \mathcal{O}(1)$.

Next, differentiating \eqref{e.m1} and \eqref{e.m2} a second time with respect to $x$ at $x^j$ yields:
\begin{align*}
    \frac{\partial^2 \bar{D}^{(k)}(x^j)}{\partial x^2} &= -\omega_{01}^2 \cdot \bar{D}^{(k)}(x^j) \cdot \operatorname{diag}\left( \frac{\partial z^{(k)}(x^j)}{\partial x} \right)^2 - \omega_{01} \cdot \bar{\bar{D}}^{(k)}(x^j) \cdot \operatorname{diag}\left( \frac{\partial^2 z^{(k)}(x^j)}{\partial x^2} \right), \\
    \frac{\partial^2 h^{(\ell-1)}(x^j)}{\partial x^2} &= -\omega_{01}^2 \cdot \bar{\bar{D}}^{(\ell-1)}(x^j) \cdot \operatorname{diag}\left( \frac{\partial z^{(\ell-1)}(x^j)}{\partial x} \right) \frac{\partial z^{(\ell-1)}(x^j)}{\partial x} + \omega_{01} \cdot \bar{D}^{(\ell-1)}(x^j) \cdot \frac{\partial^2 z^{(\ell-1)}(x^j)}{\partial x^2},
\end{align*}
for $\ell \ge 2$ (while $\frac{\partial^2 h^{(0)}(x^j)}{\partial x^2} = 0$). Furthermore, differentiating \eqref{eq.zx} gives:
\begin{equation*}
    \frac{\partial^2 z^{(k)}(x^j)}{\partial x^2} = -\omega_{01}^{k} \cdot \sum_{m=1}^{k-1} W^{(k)} \cdot \left( \prod_{i=k-1}^{m+1} \bar{D}^{(i)} \cdot W^{(i)} \right) \cdot \left[ \bar{\bar{D}}^{(m)} \cdot \operatorname{diag}\left( \frac{\partial z^{(m)}}{\partial x} \right) \right] \cdot W^{(m)} \cdot \left( \prod_{i=m-1}^{1} \bar{D}^{(i)} \cdot W^{(i)} \right).
\end{equation*}
Because the product of $(k-1)$ scaled weight matrices introduces an asymptotic factor of $\mathcal{O}(\omega_{01}^{-(k-1)})$, multiplying by $\omega_{01}^{k}$ yields:
\begin{equation}
    \left\| \frac{\partial^2 z^{(k)}(x^j)}{\partial x^2} \right\|_F = \mathcal{O}(\omega_{01}).
\end{equation}
Now, differentiating \eqref{eq:gradux} once more with respect to $x$ yields:
\begin{align*}
    \frac{\partial \hat u_{xx}(x^j;\te_1)}{\partial W^{(\ell)}} &= \left(\frac{\partial^2 A_x}{\partial x^2} B_x + 2 \frac{\partial A_x}{\partial x} \frac{\partial B_x}{\partial x} + A_x \frac{\partial^2 B_x}{\partial x^2}\right)^{\top} C_x \\
    & + 2\left(\frac{\partial A_x}{\partial x} B_x + A_x \frac{\partial B_x}{\partial x}\right)^{\top} \frac{\partial C_x}{\partial x} + \left(A_x B_x\right)^{\top} \frac{\partial^2 C_x}{\partial x^2} \\
    &= \omega_{01}^2 \cdot \mathcal{S}_{W}^{(\ell)}(x^j),
\end{align*}
where the normalized second-order operator is defined as:
\begin{equation*}
    \mathcal{S}_{W}^{(\ell)}(x^j) = \left(A_x^{00} B_x + 2 A_x^0 B_x^0 + A_x B_x^{00}\right)^{\top} C_x + 2\left(A_x^0 B_x + A_x B_x^0\right)^{\top} C_x^0 + \left(A_x B_x\right)^{\top} C_x^{00},
\end{equation*}
with $A_x^{00} := \frac{1}{\omega_{01}^2} \frac{\partial^2 A_x}{\partial x^2}$, $B_x^{00} := \frac{1}{\omega_{01}^2} \frac{\partial^2 B_x}{\partial x^2}$, and $C_x^{00} := \frac{1}{\omega_{01}^2} \frac{\partial^2 C_x}{\partial x^2}$. Since all normalized first- and second-order terms are $\mathcal{O}(1)$, it follows that $\left\| \mathcal{S}_W^{(\ell)}(x^j) \right\|_F = \mathcal{O}(1)$. Thus:
\begin{equation}
    \left\| \frac{\partial u_{xx}(x^j)}{\partial W^{(\ell)}} \right\|_F^2 = \omega_{01}^4 \cdot \left\| \mathcal{S}_{W}^{(\ell)}(x^j) \right\|_F^2 = \mathcal{O}(\omega_{01}^4).
    \label{eq:W_second_derivative_norm_final}
\end{equation}

% --- Bias Vector Component ---
Similarly, for the bias parameters $b^{(\ell)}$ ($\ell \in \{1, \dots, L-1\}$), the parameter gradient at $x^j$ consists of two spatially dependent factors, $\frac{\partial \hat{u}(x^j)}{\partial b^{(\ell)}} = A_x(x^j) B_x(x^j)$. Applying the second-order spatial derivative operator via the product rule yields:
\begin{align*}
    \frac{\partial \hat u_{xx}(x^j; \te_1)}{\partial b^{(\ell)}} = \frac{\partial^2}{\partial x^2} \left( \frac{\partial \hat{u}(x^j)}{\partial b^{(\ell)}} \right) &= \frac{\partial^2 A_x}{\partial x^2} B_x + 2 \frac{\partial A_x}{\partial x} \frac{\partial B_x}{\partial x} + A_x \frac{\partial^2 B_x}{\partial x^2} \\
    &= \omega_{01}^2 \cdot \mathcal{S}_b^{(\ell)}(x^j),
\end{align*}
where $\mathcal{S}_b^{(\ell)}(x^j) = A_x^{00} B_x + 2 A_x^0 B_x^0 + A_x B_x^{00}$ satisfies $\left\| \mathcal{S}_b^{(\ell)}(x^j) \right\|_F = \mathcal{O}(1)$. Taking the squared Frobenius norm gives:
\begin{equation}
    \left\| \frac{\partial \hat u_{xx}(x^j;\te_1)}{\partial b^{(\ell)}} \right\|_F^2 = \omega_{01}^4 \cdot \left\| \mathcal{S}_b^{(\ell)}(x^j) \right\|_F^2 = \mathcal{O}(\omega_{01}^4).
    \label{eq:b_second_derivative_norm_final}
\end{equation}

Note that for the linear output layer, $\frac{\partial \hat{u}(x^j; \te_1)}{\partial W^{(L)}} = (h^{(L-1)}(x^j))^{\top}$ and $\frac{\partial \hat{u}(x^j; \te_1)}{\partial b^{(L)}} = 1$, which yield $\left\| \frac{\partial \hat u_{xx}(x^j; \te_1)}{\partial W^{(L)}} \right\|_F^2 = \mathcal{O}(\omega_{01}^4)$ (via \eqref{e.m2} for $\ell=L$) and $\frac{\partial \hat u_{xx}(x^j; \te_1)}{\partial b^{(L)}} = 0$.

% --- Aggregation ---
Substituting the layer-wise bounds from \eqref{eq:W_second_derivative_norm_final} and \eqref{eq:b_second_derivative_norm_final} into \eqref{eq:param_norm_sum_uxx} and summing over the fixed number of collocation points $N$ and layers $L$ yields:
\begin{align}
    \left\| \frac{\partial \hat u_{xx}(\te_1)}{\partial \te_1} \right\|_F^2 
    &=  \sum_{j=1}^{N} \sum_{\ell=1}^{L} \left( \left\| \frac{\partial \hat u_{xx}(x^j; \te_1)}{\partial W^{(\ell)}} \right\|_F^2 + \left\| \frac{\partial \hat u_{xx}(x^j; \te_1)}{\partial b^{(\ell)}} \right\|_F^2 \right) \nonumber \\
    &= \sum_{j=1}^{N} \sum_{\ell=1}^{L-1} \omega_{01}^4 \left( \left\| \mathcal{S}_W^{(\ell)}(x^j) \right\|_F^2 + \left\| \mathcal{S}_b^{(\ell)}(x^j) \right\|_F^2 \right) + \sum_{j=1}^{N} \left\| \frac{\partial^2 h^{(L-1)}(x^j)}{\partial x^2} \right\|_F^2 = \mathcal{O}(\omega_{01}^4).    \label{eq:final_global_asymptotic_bound}
\end{align}

 \bibliographystyle{elsarticle-num} 
 \bibliography{Main_Reference}
\addcontentsline{toc}{section}{Reference}
\end{document}